\documentclass[11pt,a4paper]{article}

\usepackage{amssymb,amsmath,amsthm, booktabs}
\usepackage{mathrsfs}

\numberwithin{equation}{section}

\newtheorem{thm}{Theorem}[section]
\newtheorem{prop}[thm]{Proposition}
\newtheorem{lemma}[thm]{Lemma}
\newtheorem{corollary}[thm]{Corollary}

\theoremstyle{definition}
\newtheorem{definition}[thm]{Definition}

\begin{document}

\title{Determinants and the regularity of Diophantine quadruples}

\date{December 19, 2026}

\author{A. Dujella, M. Kazalicki, and S. Slijep\v{c}evi\'{c}}

\maketitle

\begin{abstract}
Let $a<b<c<d$ be a Diophantine quadruple. We prove the regularity conjecture, by reducing it to two finite verifications, which we carry out by computer. An irregular extension requires $c<10^{12}$ if the initial triple is Euler and $c<10^{86}$ otherwise. In the latter case three rules generate the triples to be tested, with at most eight comparisons of Pell terms per triple. The pairwise sums of the three numbers $\sqrt{d+1/p}$, $p=a,b,c$, give two ratios whose logarithms occur in the Pell equations. Together with three quadratic units they yield a bound for $d$ by interpolation before the Pell indices are chosen. A second interpolation determinant treats Euler triples with large $b/a$. We estimate both determinants by successive polynomial approximations of their rows. In the remaining large Euler case the same three square roots give rational moments of an algebraic function with branch points $2/c$ apart. Our proofs do not rely on any results published by Anthropic (Claude) or OpenAI, and are self-contained in this respect.
\end{abstract}

\tableofcontents

\section{Introduction} \label{sec:intro}

Diophantus found four positive rationals, $\frac1{16}$, $\frac{33}{16}$, $\frac{17}4$ and $\frac{105}{16}$, such that the product of any two of them increased by $1$ is the square of a rational, and Fermat found the integral example $\{1,3,8,120\}$ (see \cite{locbib:Dujella2024Book}). A set of $m$ distinct positive integers with this property is called a \emph{Diophantine $m$-tuple}.

The construction that gives $120$ from $\{1,3,8\}$ works for every Diophantine triple. For a Diophantine triple $a<b<c$ write $ab+1=r^2$, $ac+1=s^2$ and $bc+1=t^2$ with $r,s,t$ positive, and put
\[
 d_\pm=d_\pm(a,b,c)=a+b+c+2abc\pm2rst .
\]
The identity $cd_\pm+1=(cr\pm st)^2$ and its analogues for $a$ and $b$ show that $\{a,b,c,d_+\}$ is a Diophantine quadruple \cite{locbib:ArkinHoggattStraus1979}. An integer $d>c$ such that $\{a,b,c,d\}$ is a Diophantine quadruple is an \emph{extension} of the triple; the extension, and the quadruple, are \emph{regular} if $d=d_+$ and \emph{irregular} otherwise. It has been conjectured that every Diophantine quadruple is regular \cite[Conjecture~1.4.3]{locbib:Dujella2024Book}; this is Problem~4.6 of \cite{locbib:DujellaOpenProblems}.

For $\{1,3,8\}$ the two values are $d_-=0$ and $d_+=120$, and Baker and Davenport proved that $120$ is the only extension \cite{locbib:BakerDavenport1969}. For $\{1,3,120\}$ the lower value recovers $8$ and the upper one is $1680$. In general
\[
 d_+d_-=(c-a-b)^2-4r^2
\]
(Lemma~\ref{lem:reg_ext_dio}), so $d_-=0$ exactly for the \emph{Euler triples}, those with $c=a+b+2r$; for them $s=a+r$, $t=b+r$ and $d_+=4rst$. For every other triple $d_-$ is a positive integer and $c>4ab$ (Lemma~\ref{lem:ht2_lem_gap}); then $\{a,b,d_-\}$ is again a Diophantine triple, and its regular extension is $c$. Iterating this descent ends at an Euler triple \cite{bib:he2016h}.

The conjecture implies that there is no Diophantine quintuple: the two largest members of a quintuple would both extend the triple of its three smallest members, and at most one of them is regular. The first author proved that there are only finitely many Diophantine quintuples \cite{locbib:Dujella2004Quintuples}, and He, Togb\'e and Ziegler proved that there are none \cite{bib:he2016h}. A Diophantine triple has at most eight extensions \cite{locbib:CipuFujitaMiyazaki2018}. Recently He and Togb\'e proved that there are only finitely many irregular Diophantine quadruples \cite{locbib:HeTogbe2026Finite}; their bound for the third element is $c<10^{338}$ (see \cite{locbib:DujellaOpenProblems}). This bound was reduced to $c<10^{99}$ in \cite{locbib:DujellaSlijepcevic2026NonEuler}, using the bound $c<4\cdot10^{48}$ for Euler triples of \cite{locbib:DujellaSlijepcevic2026Euler}.

In this paper we prove the conjecture.

\begin{thm}
There is no irregular Diophantine quadruple: every Diophantine quadruple $\{a,b,c,d\}$ of positive integers with $a<b<c<d$ is regular, that is,
\[
d=a+b+c+2abc+2\sqrt{(ab+1)(ac+1)(bc+1)} .
\]
\label{thm:p2_regular}
\end{thm}

\begin{proof}
By Theorem~\ref{thm:e3_reduce} with $U=2^{32}$, the assertion holds if the two tests $\mathcal E(2^{32})$ and $\mathcal N(2^{32})$ of Definition~\ref{def:e3_tests} pass. Both pass by the computation described in Appendix~\ref{sec:numerics}: no comparison gives a congruence, and the one target that the program left undecided at its working precision is decided there by a separate calculation in rational arithmetic.
\end{proof}

The proof rests on a finite computation, the two tests of Section~\ref{sec:tests}, which is described in Appendix~\ref{sec:numerics}. Its source code, the records of all blocks and an independent verifier are deposited at Zenodo under the DOI \texttt{10.5281/zenodo.25428913}.

\subsection{Bounds for the triples} \label{subsec:intro_bounds}

For a fixed triple the search for extensions is a search for common terms of two Pell sequences. Writing $ad+1=x^2$, $bd+1=y^2$ and $cd+1=z^2$ with $x,y,z$ positive and eliminating $d$ gives
\[
 az^2-cx^2=a-c,\qquad bz^2-cy^2=b-c .
\]
As the triple varies, so do the quadratic fields, the units and the initial solutions, and every triple already has the common term $z=cr+st$ of its regular extension. A restriction on the indices distinguishes a further extension: a coincidence $V_m=W_n$ of the two Pell sequences of a seed comes from an irregular extension exactly when $0<n<m<2n$ (Lemma~\ref{lem:e3_coinc}). An irregular extension also forces $b>4000$ (Lemma~\ref{lem:ht2_lem_irr}). Under this condition we bound $d$ directly, without first bounding the Pell indices. The bound holds for every extension, regular or irregular, and for Euler triples as well. All logarithms are natural.

\medskip

\noindent\textbf{The fourth element} (special case of Proposition~\ref{prop:e3_height}). \emph{Let $a<b<c<d$ be a Diophantine quadruple with $b>4000$, put $T=\log(2\sqrt d)$, and let $\Xi=\max(60,\log c)$ if $c>4ab$ and $\Xi=\max(60,2\log c)$ in general. Then}
\[
 T<170000\,\Xi^{5/2}w^2,\qquad w=1+\frac1{12}\max\Bigl(0,\log\frac T{10^9\,\Xi}\Bigr).
\]

\medskip

In particular $\log d\ll(\log c)^{5/2}(\log\log c)^2$. For an irregular extension the indices satisfy $m\log(4ac)<T+2\log c$ (Lemma~\ref{lem:e3_coinc}), so this bounds $m$ by a power of $\log c$. For a triple that is not Euler, the descent bounds $c$ in the opposite direction, $c<10^8m^{12}(\log c)^4$ (Proposition~\ref{prop:e3_ancestor}). Together these give $\log c<290$ (Theorem~\ref{thm:e3_ncap}), and two roundings on the conic of regular extensions sharpen this as follows.

\medskip

\noindent\textbf{Triples that are not Euler} (Theorem~\ref{thm:e3_c86}, Corollary~\ref{cor:e3_prune}). \emph{If $a<b<c<d$ is an irregular Diophantine quadruple and $\{a,b,c\}$ is not Euler, then $c<10^{86}$, and $\{a,b,c\}$ is, by one of three explicit rules, a child of a triple whose smaller pair has root below $2\cdot10^8$ or a grandchild of a triple whose smaller pair has root below $10^6$.}

\medskip

For Euler triples the descent stops, and $c>4ab$ fails: $a+b\le ab+1=r^2$ and $r\ge2$ give $c=a+b+2r\le r^2+2r\le4ab$, and in the family $\{r-1,r+1,4r\}$ even $c/(ab)$ tends to zero. Here we compare two estimates for the shape of the triple.

\medskip

\noindent\textbf{Euler triples} (Theorem~\ref{thm:e3_euler}). \emph{If the Euler triple $a<b<c=a+b+2r$ has an irregular extension, then $r<10^{10}$ and $c<10^{12}$.}

\medskip

Put $q=\sqrt{b/a}$ and $u=s/c$. Since $s+t=c$ and $st=cr-1$,
\[
 \mathcal R=\frac{c^2}{cr-1}=\frac1{u(1-u)}<\frac{q+2+1/q}{1-1/(cr)}
\]
(Lemma~\ref{lem:e3_balance}). An irregular extension forces $q<800$ by an interpolation determinant when $c\ge10^{12}$ (Proposition~\ref{prop:e3_ratio}), and $\mathcal R>803$ by a determinant of moments when $c\ge10^{12}$ or $r\ge10^{10}$ (Proposition~\ref{prop:e3_moment}). But for $q<800$ the right side above is below $803$, and $q<800$ holds also when $r\ge10^{10}$ and $c<10^{12}$, since $c>b>q(r-1)$.

These results leave two finite lists of triples, $\mathcal E$ and $\mathcal N$ (Definition~\ref{def:e3_cases}): the Euler triples with $r<10^{10}$ and $c<10^{12}$, and the triples given by the three rules. For every integer $5\cdot10^8\le U\le2^{32}$, the conjecture is equivalent to the statement that no two Pell terms $V_m$, $W_n$ with $0<n<m<2n$ and $m<U$ coincide for a triple on either list (Theorem~\ref{thm:e3_reduce}). A rational approximation confines the possible index pairs of each seed to one line, and the separation of the traces of two units leaves at most two of them to compare (Lemma~\ref{lem:e3_strip}): at most four comparisons for each triple of $\mathcal E$ and eight for each triple of $\mathcal N$, decided by one common modulus below $2^{128}$. This is the computation described in Appendix~\ref{sec:numerics}. Apart from it, the proof uses only finitely many explicit numerical inequalities, each stated in the text together with the bounds that verify it.

\subsection{The three square roots} \label{subsec:intro_roots}

To see how the estimates are related, put the three square roots associated with $d$ on a common scale. Write
\[
 X_p=\sqrt{d+1/p}\quad(p=a,b,c),\qquad S_{pq}=X_p+X_q .
\]
Thus $X_a=x/\sqrt a$, $X_b=y/\sqrt b$ and $X_c=z/\sqrt c$, and the leading terms of the Pell expressions for $z$ and for $x$ are
\[
 z+x\sqrt{c/a}=\sqrt c\,S_{ac},\quad z+y\sqrt{c/b}=\sqrt c\,S_{bc},\quad x+y\sqrt{a/b}=\sqrt a\,S_{ab},\quad x+z\sqrt{a/c}=\sqrt a\,S_{ac}.
\]
Comparing the two expressions for $z$, and those for $x$, gives the two logarithmic forms
\[
 \log\frac{S_{ac}}{S_{bc}}\qquad\text{and}\qquad\log\frac{S_{ab}}{S_{ac}} .
\]
Both are positive and $O(1/(ad))$, since $(X_p-X_q)S_{pq}=1/p-1/q$. Writing each leading term as a power of a unit times an initial value turns them into linear forms in logarithms: the first is the form of Lemma~\ref{lem:e3_coinc} for the coincidence that represents the extension, and for an Euler triple with an index system of the extension the second is the form $\Lambda$ of Lemma~\ref{lem:e3_pell}.

For the bound on the fourth element we use the two ratios $S_{ab}/S_{ac}$ and $S_{bc}/S_{ac}$ themselves as multiplicative generators. With the units $u_1,u_2,u_3$ of the pairs $\{a,b\}$, $\{b,c\}$, $\{a,c\}$ they are multiplicatively independent elements of the real biquadratic field $K=\mathbb Q(\sqrt{ab},\sqrt{ac})$ (Lemma~\ref{lem:e3_units}). At the given embedding the products
\[
 U=u_1^{k_1}u_2^{k_2}u_3^{k_3}\Bigl(\frac{S_{ab}}{S_{ac}}\Bigr)^{\nu_1}\Bigl(\frac{S_{bc}}{S_{ac}}\Bigr)^{\nu_2}\qquad(k_i,\nu_j\in\mathbb Z)
\]
satisfy
\[
 \log U=\sum_{i=1}^3k_i\log u_i+O\Bigl(\frac{|\nu_1|+|\nu_2|}{ad}\Bigr),
\]
while at the other embeddings the logarithm of a ratio can be of order $T$. For a nonzero determinant $\Delta$ with entries in $K$ the product formula reads
\[
 -\log|\Delta|_{\sigma_0}=\sum_{\sigma\ne\sigma_0}\log|\Delta|_\sigma+\sum_{\mathfrak p}\log|\Delta|_{\mathfrak p},\qquad |v|_{\mathfrak p}=(N\mathfrak p)^{-\operatorname{ord}_{\mathfrak p}v},
\]
where $\sigma_0$ is the given embedding and each real embedding occurs once. If $\Delta$ is small at $\sigma_0$, the other places must account for the whole of $-\log|\Delta|_{\sigma_0}$. We therefore need enough products to force a nonzero minor, while keeping their conjugates and denominators under control.

Under the four embeddings of $K$ each unit is sent to itself or to its inverse, according to one of the three nontrivial characters of the Galois group. The two ratio exponents leave $\log U$ almost unchanged at $\sigma_0$, so they enlarge the supply of columns without entering the rows: all five exponents count towards the number of columns, of order $H^5/\Xi^5$, whereas the polynomial rows see only the three unit exponents. Under the injectivity hypotheses of Lemma~\ref{lem:n2_rank}, more than $4H^3D$ lattice points suffice to produce a nonzero minor after a slight enlargement of the body. Balancing $H^5/\Xi^5$ against $H^3D$ gives the power $\Xi^{5/2}$.

At $\sigma_0$ the rows of a minor are, up to small errors, polynomial multiples of powers of a single exponential. We expand each row in Chebyshev polynomials on a Bernstein ellipse, as in Lombardo \cite{bib:lombardo2026a}, and in powers of the small error, and charge each term the factor by which it is small. The terms of low cost span a space of small dimension, so a nonzero term of the determinant must use many costly rows (Lemma~\ref{lem:n2_layers}). The same count can be phrased through singular values: a matrix within $\epsilon$ in operator norm of a matrix of rank at most $r$ has $(r+1)$st singular value at most $\epsilon$, and the product of the singular values of a square matrix is the absolute value of its determinant. This is Laurent's method of interpolation determinants \cite{locbib:Laurent2008}.

\subsection{Descent and the moment determinant} \label{subsec:intro_descent}

For a triple that is not Euler, the first logarithmic form compares the two Pell indices. To recover information about the triple from them we keep the integer quotients of the two Pell congruences of Lemma~\ref{lem:e3_coinc}. Near infinity the conic of regular extensions is close to an asymptote, and substituting the asymptote gives a quadratic integer of nonzero norm whose conjugate we can bound (Lemma~\ref{lem:n2_slope}); this bounds the root of the smaller pair of the parent. In one exceptional case the term in $c$ disappears from the congruence; the remaining identity involves the preceding triple, and the same argument applies one step earlier in the descent. This is why grandparents occur besides parents in Proposition~\ref{prop:e3_ancestor} and in the rules of Corollary~\ref{cor:e3_prune}.

For Euler triples there is no preceding triple. Here we use $X_a$, $X_b$, $X_c$ individually as weights in a sum of residues at $0$, $1$ and $\infty$. Since $X_a=x/\sqrt a$, the contribution at $0$ is rational if the residue there is a rational multiple of $\sqrt a$, and similarly at $1$ and $\infty$. For a differential containing $G(X)^{1/2}$ this suggests prescribing $G(0)=a$, $G(1)=b$ and the leading coefficient $c$. For any triple these conditions give
\[
 G(X)=cX^2+(b-a-c)X+a,\qquad \operatorname{disc}G=(c-a-b)^2-4ab=4+d_+d_- .
\]
On the segment $\Gamma$ between the two roots, $|G|$ is largest at the midpoint, where it equals $(4+d_+d_-)/(4c)$. For a triple that is not Euler this exceeds $ab$, since $d_-\ge1$ and $d_+>4abc$. For an Euler triple $d_-=0$, so $G(X)=cX^2-2sX+a$, the segment has length $2/c$, and $|G|\le1/c$ on it.

We exploit this by taking moments of a differential containing $G^{k+1/2}$ (Definition~\ref{def:e3_moment}). With the common weight $X_c$ the three residues would add up to an integral along $\Gamma$; the two corrections $X_a-X_c$ and $X_b-X_c$ are small and multiply integrals over two circles. The weights cancel the square roots in the local expansions of $G^{1/2}$, so the moments are rational with controlled denominators. Passing from single moments to a Hankel determinant gives a second gain from the short segment: if $h$ integration variables lie on $\Gamma$, the corresponding factor of the squared Vandermonde determinant is at most $(2/c)^{h(h-1)}$. This is the determinantal approach to irrationality of Zudilin \cite{bib:zudilin2015a}.

The segment is centred at $u=s/c$. As $q=\sqrt{b/a}$ grows, it approaches the pole at $0$ and the integral estimate deteriorates. In this range the units $r+\sqrt{ab}$ and $s+\sqrt{ac}$ have logarithms differing by less than $1/q$ (Lemma~\ref{lem:e3_pell}), and the second logarithmic form is extremely small compared with the heights of the numbers involved. A second interpolation determinant, on a grid adapted to this near-relation, gives $q<800$ (Proposition~\ref{prop:e3_ratio}).

\emph{Plan of the paper.} Section~\ref{sec:algebraic} recalls Diophantine triples and their Pell equations, the index systems of an extension of an Euler triple, and the five algebraic numbers. Sections~\ref{sec:minor} to~\ref{sec:fourthel} bound the fourth element: Section~\ref{sec:minor} chooses a nonzero minor, Section~\ref{sec:approx} bounds a minor at all places, and Section~\ref{sec:fourthel} applies this to the five numbers. Section~\ref{sec:descent} treats the triples that are not Euler, and Sections~\ref{sec:close} and~\ref{sec:moments} the Euler triples, with one determinant each; Section~\ref{sec:descent} can be read independently of Sections~\ref{sec:close} and~\ref{sec:moments}. Section~\ref{sec:tests} defines the two finite lists and proves the finite criterion, and Appendix~\ref{sec:numerics} describes the computation. The arguments that treat one triple at a time are those of Sections~\ref{sec:minor} to~\ref{sec:fourthel}, Lemma~\ref{lem:e3_coinc} and Lemma~\ref{lem:e3_strip}; Sections~\ref{sec:descent} to~\ref{sec:moments} restrict the set of triples that have to be tested.

\section{Diophantine triples and five algebraic numbers} \label{sec:algebraic}

This section collects the arithmetic used throughout: the regular extension maps and the descent, the Pell sequences of a triple, the index systems of an extension of an Euler triple, and the five algebraic numbers of the introduction. The independence of the five numbers uses an index system when the norms of the two ratios agree, which is why the Euler triples appear already here.

\subsection{Triples and their extensions} \label{subsec:alg_triples}

We recall the basic definitions in the form used below.

\begin{definition}
A \textbf{Diophantine tuple} is a finite set $E$ of distinct positive integers such that $xy+1$ is a perfect square for every pair of distinct elements $x,y\in E$. A positive integer $a<\min E$ is a \textbf{smaller extension} of $E$ if $E\cup\{a\}$ is a Diophantine tuple.
\label{def:dio_tup_and}
\end{definition}

\begin{definition}
For positive integers $A<B$ with $AB+1$ a perfect square, the \textbf{regular extension maps} are the real functions
\[
d_\pm(A,B,X)=A+B+(2AB+1)X\pm2\sqrt{AB+1}\sqrt{AX+1}\sqrt{BX+1}\qquad(X\ge0).
\]
An ordered Diophantine quadruple $\{A,B,C,D\}$ with $A<B<C<D$ is \textbf{regular} if $D=d_+(A,B,C)$, and \textbf{irregular} otherwise.
\label{def:reg_ext_map}
\end{definition}

\begin{definition}
A Diophantine tuple (Definition~\ref{def:dio_tup_and}) with three elements is a \textbf{Diophantine triple}, and one with four elements is a \textbf{Diophantine quadruple}. Let $\{a,b,c\}$ be a Diophantine triple with $a<b<c$. An \textbf{extension} of $\{a,b,c\}$ is an integer $d>c$ such that $\{a,b,c,d\}$ is a Diophantine quadruple. The extension is \textbf{regular} or \textbf{irregular} according as the quadruple $\{a,b,c,d\}$ is regular or irregular (Definition~\ref{def:reg_ext_map}), that is, according as $d=d_+(a,b,c)$ or $d\ne d_+(a,b,c)$.
\label{def:ext_dio_tri}
\end{definition}

\begin{definition}
For real numbers $x_1,x_2,x_3,x_4$, their \textbf{symmetric regularity defect} is
\[
\mathcal R(x_1,x_2,x_3,x_4)=\sum_{i=1}^4x_i^2-2\sum_{1\le i<j\le4}x_ix_j-4x_1x_2x_3x_4-4.
\]
\label{def:sym_reg_def}
\end{definition}

\begin{lemma}
Let $p\ne q$ be positive integers with $pq+1=\varrho^2$ for a positive integer $\varrho$, and for real $X\ge0$ write $d_\pm(p,q,X)=d_\pm(\min\{p,q\},\max\{p,q\},X)$, the regular extension maps of the pair $\{p,q\}$.
\begin{enumerate}
\item For real $X\ge0$, the numbers $d_+(p,q,X)\ge d_-(p,q,X)$ are the two roots of
\[
Y^2-2(p+q+X+2pqX)\,Y+(p+q-X)^2-4\varrho^2=0,
\]
and this equation is equivalent to $\mathcal R(p,q,X,Y)=0$, where the symmetric regularity defect $\mathcal R$ is symmetric in its four arguments. In particular
\[
d_+(p,q,X)+d_-(p,q,X)=2(p+q+X+2pqX),
\]
\[
d_+(p,q,X)\,d_-(p,q,X)=(X-p-q)^2-4\varrho^2 .
\]
\item For real $X\ge0$,
\[
p\,d_\pm(p,q,X)+1=\bigl(p\sqrt{qX+1}\pm\varrho\sqrt{pX+1}\bigr)^2,
\]
\[
q\,d_\pm(p,q,X)+1=\bigl(q\sqrt{pX+1}\pm\varrho\sqrt{qX+1}\bigr)^2,
\]
\[
X\,d_\pm(p,q,X)+1=\bigl(\varrho X\pm\sqrt{pX+1}\sqrt{qX+1}\bigr)^2 .
\]
\item The function $X\mapsto d_+(p,q,X)$ is strictly increasing on $X\ge0$, and $d_+(p,q,X)>p+q+X+4pqX$. For real $X>p+q+2\varrho$,
\[
0<d_-(p,q,X)<\frac X{4pq}\qquad\text{and}\qquad d_+\bigl(p,q,d_-(p,q,X)\bigr)=X .
\]
\item A Diophantine triple $p'<q'<w$ is Euler if and only if $d_-(p',q',w)=0$. If it is not Euler, then $w>p'+q'+2\sqrt{p'q'+1}$ and $d_-(p',q',w)$ is a positive integer.
\item For $\sigma\in\{-1,1\}$ and $w_\sigma=p+q-2\sigma\varrho$,
\[
pw_\sigma+1=(\varrho-\sigma p)^2,\qquad qw_\sigma+1=(\varrho-\sigma q)^2,\qquad d_+(p,q,w_{-1})=4\varrho(\varrho+p)(\varrho+q).
\]
\end{enumerate}
\label{lem:reg_ext_dio}
\end{lemma}

\begin{proof}
These are the classical identities of regular extensions; see Dujella \cite[Section~1.4]{locbib:Dujella2024Book}. The squares of item 2 are due to Arkin, Hoggatt and Straus \cite{locbib:ArkinHoggattStraus1979}, and item 5 is Euler's construction. They are used below for real $X\ge0$, so we include the short proofs. Throughout, $\varphi_p=\sqrt{pX+1}$ and $\varphi_q=\sqrt{qX+1}$, so that $d_\pm(p,q,X)=p+q+X+2pqX\pm2\varrho\varphi_p\varphi_q$ by Definition~\ref{def:reg_ext_map}; this expression is symmetric in $p$ and $q$.

\emph{Item 1.} The reduced discriminant of the quadratic equation is
\[
(p+q+X+2pqX)^2-(p+q-X)^2+4\varrho^2=4\varrho^2\varphi_p^2\varphi_q^2,
\]

so its roots are $p+q+X+2pqX\pm2\varrho\varphi_p\varphi_q=d_\pm(p,q,X)$. Expanding the definition, $\mathcal R(p,q,X,Y)=(p+q-X-Y)^2-4(pq+1)(XY+1)$, and this is the left side of the equation because $2(p+q-X)+4\varrho^2X=2(p+q+X+2pqX)$. The symmetry of $\mathcal R$ is visible in Definition~\ref{def:sym_reg_def}. The sum and the product of the roots are read off the equation.

\emph{Item 2.} Since $\varrho^2=pq+1$,
\begin{align*}
\bigl(p\varphi_q\pm\varrho\varphi_p\bigr)^2&=p^2(qX+1)+(pq+1)(pX+1)\pm2p\varrho\varphi_p\varphi_q\\
&=p\bigl(p+q+X+2pqX\pm2\varrho\varphi_p\varphi_q\bigr)+1=p\,d_\pm(p,q,X)+1 .
\end{align*}
The second identity is the first with $p$ and $q$ exchanged. For the third,
\[
\bigl(\varrho X\pm\varphi_p\varphi_q\bigr)^2=(pq+1)X^2+(pX+1)(qX+1)\pm2\varrho X\varphi_p\varphi_q=X\bigl(p+q+X+2pqX\pm2\varrho\varphi_p\varphi_q\bigr)+1 .
\]

\emph{Item 3.} Both $(2pq+1)X$ and $\varphi_p\varphi_q$ increase strictly with $X$, so $d_+(p,q,X)$ does. As $\varrho>\sqrt{pq}$ and $\varphi_p\varphi_q>\sqrt{pq}\,X$, we have $\varrho\varphi_p\varphi_q>pqX$ (for $X=0$ the left side is $\varrho>0$), hence $d_+(p,q,X)>p+q+X+4pqX$. Now let $X>p+q+2\varrho$. Then $(X-p-q)^2-4\varrho^2>0$, so by item 1 and $d_+(p,q,X)>0$ we get $d_-(p,q,X)>0$; moreover $0<X-p-q<X$ gives $(X-p-q)^2-4\varrho^2<X^2$, and $d_+(p,q,X)>4pqX$, so $d_-(p,q,X)<X^2/(4pqX)=X/(4pq)$. Finally, $d_+(p,q,\cdot)$ is continuous and strictly increasing, with value $p+q+2\varrho$ at $0$ and unbounded, so there is $Y_0>0$ with $d_+(p,q,Y_0)=X$. By item 1, $\mathcal R(p,q,Y_0,X)=0$, hence by symmetry $\mathcal R(p,q,X,Y_0)=0$, and $Y_0$ is one of $d_\pm(p,q,X)$. Since $Y_0<d_+(p,q,Y_0)=X<d_+(p,q,X)$, we get $Y_0=d_-(p,q,X)$, that is, $d_+(p,q,d_-(p,q,X))=X$.

\emph{Item 4.} Put $\varrho'=\sqrt{p'q'+1}$. By item 1 for the pair $\{p',q'\}$ at $X=w$,
\[
d_+(p',q',w)\,d_-(p',q',w)=(w-p'-q'-2\varrho')(w-p'-q'+2\varrho'),
\]
and the second factor is $(w-q')+(2\varrho'-p')>0$ because $w>q'$ and $\varrho'^2>p'^2$. As $d_+(p',q',w)>0$, $d_-(p',q',w)=0$ exactly when $w=p'+q'+2\varrho'$, that is, when the triple is Euler. If it is not Euler, then $w>4p'q'$ by Lemma~\ref{lem:ht2_lem_gap}, and $4p'q'\ge p'+q'+2\varrho'$, because $p'+q'\le p'q'+1$, $2\varrho'\le p'q'+2$ and $p'q'\ge3$. So $w>p'+q'+2\varrho'$, and $d_-(p',q',w)>0$ by item 3. It is an integer, because $\varrho'$, $\sqrt{p'w+1}$ and $\sqrt{q'w+1}$ are integers.

\emph{Item 5.} With $\varrho^2=pq+1$, $pw_\sigma+1=p^2+pq+1-2\sigma p\varrho=(\varrho-\sigma p)^2$, and likewise $qw_\sigma+1=(\varrho-\sigma q)^2$. For $\sigma=-1$ both roots $\varrho+p$, $\varrho+q$ are positive, so with $w=w_{-1}=p+q+2\varrho$,
\[
d_+(p,q,w)=p+q+w+2pqw+2\varrho(\varrho+p)(\varrho+q)=4\varrho(\varrho+p)(\varrho+q).\qedhere
\]

\end{proof}

\begin{lemma}
Let $a<b<c$ be a Diophantine triple and $r=\sqrt{ab+1}$. Then $c=a+b+2r$ or $c>4ab$. Moreover
\[
4abc+c<d_+(a,b,c)<4abc+4c .
\]
\label{lem:ht2_lem_gap}
\end{lemma}

\begin{proof}
This is \cite[Lemmas~1 and~2]{bib:he2016h}. The dichotomy is a consequence of Jones \cite[Lemma~4]{locbib:Jones1978Second}.
\end{proof}

For a Diophantine quadruple we use the following notation; it fixes the Pell sequences of the pairs $\{a,c\}$ and $\{b,c\}$ and the two parity types of a common term.

\textbf{Pell notation.} Let $0<a<b<c<d$ be a Diophantine quadruple (Definition~\ref{def:ext_dio_tri}), with positive integers
\[
ab+1=r^2,\quad ac+1=s^2,\quad bc+1=t^2,\quad ad+1=x^2,\quad bd+1=y^2,\quad cd+1=z^2,
\]
and units $\alpha=r+\sqrt{ab}$, $\beta=s+\sqrt{ac}$, $\gamma=t+\sqrt{bc}$.

\textbf{Euler triple, descent, degree.} A Diophantine triple $p<q<w$ is \textbf{Euler} if $w=p+q+2\sqrt{pq+1}$. If it is not Euler, its \textbf{descent} is the triple $\{p,q,d_-(p,q,w)\}$, reordered increasingly. The \textbf{degree} $\deg T$ of a Diophantine triple $T$ is the least $j\ge0$ such that the $j$-fold descent of $T$ is Euler. For $\deg\{a,b,c\}\ge1$ put $e=d_-(a,b,c)$; for $\deg\{a,b,c\}\ge2$ let $f=d_-(p,q,w)$, where $p<q<w$ are the elements of the descent $\{a,b,e\}$.

\textbf{Pell sequences.} For integers $(x_1,z_1)$ with $az_1^2-cx_1^2=a-c$ and $(y_2,z_2)$ with $bz_2^2-cy_2^2=b-c$, define $z^{(a,c)}_j,x^{(a,c)}_j$ and $z^{(b,c)}_j,y^{(b,c)}_j$ ($j\ge0$) by
\[
z^{(a,c)}_j\sqrt a+x^{(a,c)}_j\sqrt c=(z_1\sqrt a+x_1\sqrt c)\beta^j,\qquad
z^{(b,c)}_j\sqrt b+y^{(b,c)}_j\sqrt c=(z_2\sqrt b+y_2\sqrt c)\gamma^j .
\]

\textbf{Types.} A \textbf{representation} of $z$ consists of a sign $\lambda\in\{-1,1\}$ and integers $m,n\ge0$ such that one of the following holds:
\begin{itemize}
\item \textbf{type I} (even--even): $(x_1,z_1)=(1,\lambda)$, $(y_2,z_2)=(1,\lambda)$ and $z=z^{(a,c)}_{2m}=z^{(b,c)}_{2n}$; then $m'=2m$, $n'=2n$;
\item \textbf{type II} (odd--odd): $(x_1,z_1)=(r,\lambda t)$, $(y_2,z_2)=(r,\lambda s)$ and $z=z^{(a,c)}_{2m+1}=z^{(b,c)}_{2n+1}$; then $m'=2m+1$, $n'=2n+1$.
\end{itemize}
In both types $\Delta=m-n$.

\subsection{Euler triples} \label{subsec:alg_euler}

For an Euler triple the roots and the units take a simple form, and He and Togb\'e described an extension by its indices in the three Pell equations simultaneously \cite{locbib:HeTogbe2026Finite}. These indices are used in the proof of Lemma~\ref{lem:e3_units} and in Sections~\ref{sec:close} and~\ref{sec:moments}.

\begin{definition}
An \textbf{Euler triple} is a set $\{a,b,c\}$ of positive integers $a<b<c$ such that $ab+1=r^2$ for a positive integer $r$ and
\[
c=a+b+2r.
\]
Its \textbf{roots} are $r$, $s=a+r$ and $t=b+r$. Its \textbf{units} are
\[
\alpha=r+\sqrt{ab},\qquad \beta=s+\sqrt{ac},\qquad \gamma=t+\sqrt{bc},
\]
and its \textbf{multiplication matrices} are
\[
\mathbf A=\begin{pmatrix}r&b\\a&r\end{pmatrix},\qquad
\mathbf B=\begin{pmatrix}s&c\\a&s\end{pmatrix},\qquad
\mathbf C=\begin{pmatrix}t&c\\b&t\end{pmatrix}.
\]
\label{def:eul_tri_its}
\end{definition}

\begin{lemma}
For an Euler triple $a<b<c=a+b+2r$, where $r^2=ab+1$, put $s=a+r$, $t=b+r$. Then
\[
 s+t=c,\qquad st=cr-1,\qquad s^2=ac+1,\qquad t^2=bc+1,\qquad d_+=4rst.
\]
Also $4a<c\le2(a+b)<4b$, $\sqrt c>\sqrt a+\sqrt b$, and $\sqrt c<\alpha<\beta<c$.

\label{lem:e3_id}
\end{lemma}

\begin{proof}
Substitution gives the first four identities. Thus $rst=cr^2-r=abc+c-r$ and $2rst=a+b+c+2abc$, giving the fifth. We have $r>\sqrt{ab}$, while $a(a+1)+1$ lies strictly between $a^2$ and $(a+1)^2$, so $b-a\ge2$ and $(a+b)^2\ge4r^2$. These observations give all the bounds on $c$. Finally $\alpha>2\sqrt{ab}\ge2\sqrt b>\sqrt c$, and $\alpha<\beta<2s<c$.
\end{proof}

\begin{definition}
Let $d$ be an extension (Definition~\ref{def:ext_dio_tri}) of an Euler triple $\{a,b,c\}$ with units $\alpha,\beta,\gamma$ (Definition~\ref{def:eul_tri_its}), and let $x,y,z$ be the positive integers with
\[
ad+1=x^2,\qquad bd+1=y^2,\qquad cd+1=z^2.
\]
An \textbf{index system} of $d$ is a quadruple $(\lambda,l,m,n)$, where $\lambda\in\{-1,1\}$ and $l,m,n\ge0$ are integers, such that
\[
\begin{aligned}
y\sqrt a+x\sqrt b&=(\sqrt a+\sqrt b)\,\alpha^{2l},\\
z\sqrt a+x\sqrt c&=(\lambda\sqrt a+\sqrt c)\,\beta^{2m},\\
z\sqrt b+y\sqrt c&=(\lambda\sqrt b+\sqrt c)\,\gamma^{2n}.
\end{aligned}
\]
The integer $m$ is the \textbf{index} of the index system. The \textbf{Pell equation of the pair} $\{a,b\}$ is the equation $ay^2-bx^2=a-b$ in the unknowns $x,y$; likewise the Pell equation of $\{a,c\}$ is $az^2-cx^2=a-c$, and that of $\{b,c\}$ is $bz^2-cy^2=b-c$.
\label{def:e3_indices}
\end{definition}

\begin{lemma}
For an irregular extension $d$ of an Euler triple $a<b<c$, there is an index system $(\lambda,l,m,n)$ in the sense of Definition~\ref{def:e3_indices} with
\[
 n\le m<l<2n,\qquad l\log\alpha<m\log\beta<n\log\gamma,\qquad
 m>(l-m)\sqrt{b/a}\log\alpha .
\]
If $c\ge10^7$, then $32m^5>c\log c$.

\label{lem:e3_ht}
\end{lemma}

\begin{proof}
This is \cite[Lemmas~5.1 and 5.2, (20)--(23), and Proposition~5.3]{locbib:HeTogbe2026Finite}, arXiv:2610.18912v1. The indices are their $l,m,n$ after reindexing into the three even powers, with the common sign in (21) and (22). The additional lower bound on $c$ is used only for Proposition~5.3.
\end{proof}

\subsection{Five algebraic numbers} \label{subsec:alg_five}

The numbers $X_p=\sqrt{d+1/p}$ and $S_{pq}=X_p+X_q$ of the introduction give two ratios $S_{ab}/S_{ac}$ and $S_{bc}/S_{ac}$ in $K=\mathbb Q(\sqrt{ab},\sqrt{ac})$. Under the four real embeddings of $K$ each of the units $u_1,u_2,u_3$ of the three pairs is sent to itself or to its inverse, according to one of the three nontrivial characters of the Galois group of $K$. The next lemma shows that the five numbers are multiplicatively independent. When the norms of the two ratios differ, this follows from the norms; when they agree, a prime at which $a$, $b$ and $c$ have the same nonzero residue separates the two ratios.

\begin{lemma}
Let $a<b<c<d$ be a Diophantine quadruple and $K=\mathbb Q(\sqrt{ab},\sqrt{ac})$. For $(p_i,q_i)=(a,b),(b,c),(a,c)$ put
\[
 u_i=\sqrt{p_iq_i+1}+\sqrt{p_iq_i},\quad
 X_p=\sqrt{d+1/p},\quad S_{p_iq_i}=X_{p_i}+X_{q_i}.
\]
The five numbers $u_1,u_2,u_3,S_{ab}/S_{ac},S_{bc}/S_{ac}$ belong to $K$ and are multiplicatively independent. The absolute norms of the last two are $\rho_1^2,\rho_2^2$, respectively, where
\[
 \rho_1=\frac{c(b-a)}{b(c-a)},\qquad \rho_2=\frac{a(c-b)}{b(c-a)} .
\]

\label{lem:e3_units}
\end{lemma}

\begin{proof}
Each of $ab,ac,bc$ is one less than a square, with distinct nontrivial square classes whose product is trivial. Thus $K$ is real biquadratic. The logarithms of the conjugates of the units $u_i$ are positive multiples of the three different nontrivial sign characters, proving independence by orthogonality. Write $x_p=\sqrt{pd+1}$. The three quantities
\[
 Y_p=\sqrt a\,X_p,\qquad
 (Y_a,Y_b,Y_c)=(x_a,x_b\sqrt{ab}/b,x_c\sqrt{ac}/c)
\]
lie in $K$. At an embedding, the modulus of $\sqrt a\,S_{p_iq_i}$ is $\sqrt a$ times either $S_{p_iq_i}$ or $(1/p_i-1/q_i)/S_{p_iq_i}$, by subtraction of squares. Each choice occurs twice, giving the norms.

In any relation let $h_1,h_2$ be the exponents of the ratios. Since $\rho_1+\rho_2=1$ the two fractions have a common reduced denominator greater than one. Taking valuations of the norms at a prime of this denominator gives $h_1+h_2=0$. Unless $\rho_1=\rho_2$, the norms now give $h_1=h_2=0$.

In the exceptional case $c=ab/(2a-b)\le ab$, the triple is Euler by Lemma~\ref{lem:ht2_lem_gap}. We prove that $S_{ab}/S_{bc}$ cannot be a unit. Put $D_b=b-a$. Since $c(a-D_b)=a(a+D_b)$ and $c>4a$ by Lemma~\ref{lem:e3_id}, $a/2<D_b<a$. Thus $D_b\nmid a$. Choose a prime $p$ with $v_p(D_b)>v_p(a)$. The displayed identity yields $v_p(a)=v_p(b)=v_p(c)$. This is impossible for $p=2$. Indeed three odd entries contradict $c=a+b+2r$, while equal positive orders give $4\mid a+b$, $r$ odd and $c\equiv2\bmod4$, forcing $a,b\equiv2\bmod4$ and $r^2\equiv5\bmod8$. Nor can an odd prime divide all three entries, since then $p\mid r$ but $r^2\equiv1\bmod p$. Consequently
\[
 a\equiv b\equiv c\equiv-2r\not\equiv0\pmod p .
\]
The $x_a,x_b,x_c$ have the same square modulo $p$, and it is nonzero. Indeed for an irregular extension, by \cite[Lemma~5.1]{locbib:HeTogbe2026Finite} the pair $(x_c,x_a)$ is obtained from $(\lambda,1)$ by a power of the matrix with rows $(s,c),(a,s)$, of determinant one. For a regular extension $x_c=cr+st$ by Lemma~\ref{lem:reg_ext_dio}, and this is $-r^2\bmod p$.

At any prime of $K$ above $p$, the $Y_a,Y_b,Y_c$ are integral and have equal nonzero squares in the residue field. Conjugate independently in $\sqrt{ab},\sqrt{ac}$ so that $Y_b\equiv Y_a$ and $Y_c\equiv-Y_a$. Then the conjugate of
\[
 S_{ab}/S_{bc}=(Y_a+Y_b)/(Y_b+Y_c)
\]
has negative valuation. No nonzero power of this quotient is a unit. This again forces $h_1=h_2=0$, completing the proof.
\end{proof}

\section{Choosing a nonzero minor} \label{sec:minor}

An interpolation matrix has one column for each exponent vector $v\in\mathbb Z^5$ of a product of the five numbers, and its rows are polynomials in the three unit exponents, multiplied by powers of the product. We need a nonsingular square submatrix with many columns. The available exponent vectors fill a convex body, but their images may concentrate on an affine plane of lower dimension in the space of the three unit exponents. If, for instance, all of them have the same third unit exponent, the rows involving that exponent are multiples of other rows, and the rank must be counted with polynomials in two variables. The next lemma, which is purely combinatorial, finds a plane of dimension $h\in\{1,2,3\}$ and a projection on which the polynomial rows have full rank.

\begin{lemma}
Let $\pi:\mathbb Z^5\to\mathbb Z^3$ be additive, and $u:\mathbb Z^5\to\mathbb R_{>0}$ an injective homomorphism to the multiplicative group. Write $\Gamma=B\cap\mathbb Z^5$ for a compact convex body $B=-B$ in $\mathbb R^5$. Suppose $\pi$ is injective on $\Gamma$ and for integers $H>32^5$, $D\ge1$ one has
\[
 |\Gamma|>4H^3D .
\]
Then there exist $1\le h\le3$, a real affine $h$-plane $W$ in $\mathbb R^3$, and a projection $p$ onto $h$ coordinates identifying $W$ with $\mathbb R^h$ such that the matrix
\[
 \left(\binom{p\pi(v)}{\alpha}u(v)^l\right)_{
 \substack{\alpha\in\mathbb Z_{\ge0}^h,\ |\alpha|\le H,\ 0\le l\le D\\
 v\in(5B/4)\cap\mathbb Z^5,\ \pi(v)\in W}}
\]
has full row rank. The binomial coefficient is the product over coordinates.
\label{lem:n2_rank}
\end{lemma}

\begin{proof}
Put $K_0=1$, $K_i=(i+1)H^iD$ for $i>0$. Choose $W$ of least dimension $h$ for which $\Gamma_W=\Gamma\cap\pi^{-1}W$ has more than $K_h$ points. Such a plane exists since $|\Gamma|>K_3$, and $h\ge1$ since $\pi$ is injective on $\Gamma$ and $K_0=1$. Choose $p$ as stated. Every affine $i$-plane with $i<h$ contains at most $K_i$ projected points, also over $\mathbb C$ by taking the real affine span. Take a largest residue class of $\Gamma_W$ modulo $32$, subtract one of its members and divide by $32$. The resulting set $S$ contains $0$, inherits these caps under $p\pi$, and
\[
 |S|>K_h/H,\qquad T=S-S\subset B/16 .
\]
Use the group $G=\mathbb C^h\times\mathbb C^\times$, writing its operation additively and $g(v)=(p\pi(v),u(v))$.

For irreducible $C\subseteq G$ of dimension $r$ let $h_C(m)$ be the dimension of restrictions of polynomials of bidegrees at most $(mH,mD)$ and put
\[
 w(C)=r!\liminf_{m\to\infty}m^{-r}h_C(m).
\]
Thus $h_G(m)=\binom{mH+h}{h}(mD+1)$ and $w(G)=K_h$. A proper cut by a polynomial of bidegrees at most $(H,D)$ gives components $C_j$ of dimension $r-1$ by the hypersurface dimension theorem, with total weight at most $w(C)$. Indeed multiplication by the cutting polynomial is injective on restrictions, so
\[
 h_C(m)-h_C(m-1)\ \ge\ h_{\cup C_j}(m)\ \ge\ \sum_j h_{C_j}(m-b).
\]
For the last inequality multiply on each component by a fixed polynomial separating it from all the others, with $b$ large enough for these multipliers. Sum up to $m=n$ and take lower limits after scaling by $r!/n^r$. Empty cuts cost zero. View successive cuts as a tree rooted at $G$, with a branch for each component of a cut. At any stage the sum of component weights is therefore at most $K_h$. This holds also for inclusion-maximal members of any selection of components across stages. Stop cutting each such member once it occurs. Each later selected maximal member still occurs on a continuing branch, as it is a component of that stage contained in no stopped member.

Suppose a nonzero polynomial $F$ of bidegrees at most $(H,D)$ vanishes on the indicated points in $G$ (the binomials form a basis). For $0\le i\le h+1$ put
\[
 Z_i=\{y:F(y+g(t))=0\text{ for every }t\in(h+1-i)T\},
\]
using sumsets, $0T=\{0\}$. These sets increase. For $x\in g(\Gamma_W)$ we have $x\in Z_0$, since $(h+1)T\subseteq B/4$ and $\pi(T)$ lies in the direction of $W$. Write $r_i$ for the largest dimension of a component of $Z_i$ meeting $x+g(S)$. The integers $r_i$ increase weakly from at least zero to at most $h$. Thus $r_i=r_{i+1}=r$ for some $i$. Take such a component $C$ of $Z_i$ through $x+g(t)$, $t\in S$. For every $z\in S$,
\[
 C+g(z-t)\ \subseteq Z_{i+1}
\]
is a whole component, since it contains $x+g(z)$ and has dimension $r$.

If $r>0$ these components must be vertical affine cylinders. Indeed a nonvertical irreducible variety (one not of the form $Y\times\mathbb C^\times$) has $r$ algebraically independent additive coordinates by the fibre dimension theorem, hence weight at least $H^r$. Its translates here are distinct. Otherwise it is invariant under a translation $(v,\eta)$ with $\eta>0$. Here $\eta\ne1$, since the translation is $g$ of a nonzero element of $S-S$ and $u$ is injective. For any polynomial vanishing on it and any of its points $(y,\zeta)$, substitution of $(y+nv,\zeta\eta^n)$ gives an identity $\sum_l P_l(n)\eta^{ln}=0$ for all positive integers $n$. Successive division by the largest exponential shows every $P_l$ is zero, so the vertical fibre through every point lies in the variety, contrary to nonverticality. Distinct translates cost at least $|S|H>K_h$.

A cylinder has weight at least $rH^{r-1}D$ by using $r-1$ independent additive coordinates and the last coordinate. If $Y$ is not affine linear, then $r\ge2$ and every class of equal translates has size at most $K_{r-2}$. Indeed their additive differences preserve $Y$, hence so does their complex span by polynomial continuation from integer multiples. Its dimension is at most $r-2$, since a translate of a space of dimension $r-1$ would exhaust $Y$. Thus the total cost is at least $|S|rH^{r-1}D/K_{r-2}>K_h$, again impossible.

Taking $z=0$ now covers each $x$ by a point or a vertical affine cylinder among components of the nested sets. Each covers at most its weight in points of $g(\Gamma_W)$ by the plane caps. Taking inclusion-maximal members gives $|\Gamma_W|\le K_h$, a contradiction.
\end{proof}

\section{Successive approximations and an interpolation inequality} \label{sec:approx}

This section bounds a nonsingular minor of an interpolation matrix at all places, in a form that does not refer to Diophantine quadruples (Lemma~\ref{lem:n2_layers}). At the distinguished real place each entry is expanded in Chebyshev polynomials on a Bernstein ellipse, as in \cite{bib:lombardo2026a}, and in powers of the small error $E$; each term of the expansion is small by a factor, its cost. Suppose that all row terms of cost less than $x$ lie in a common space of dimension $r(x)$. In a nonzero term of the multilinear expansion of a determinant with $n$ rows the chosen row terms are linearly independent, so at most $r(x)$ of them cost less than $x$, and the term is small by the factor
\[
 \exp\Bigl(-\int_0^\infty\bigl(n-r(x)\bigr)_+\,\mathrm dx\Bigr).
\]
For each transverse monomial the dimension of the terms of Taylor degree zero grows by one with each Chebyshev degree, while a positive Taylor degree costs at least $W$; summing gives the left side of the inequality below. The same count can be phrased through singular values, as indicated in the introduction. At the other places the product formula gives the right side.

\begin{lemma}
Let $K$ be a totally real quartic field with a distinguished embedding. Use the product formula with the real absolute values counted once and $|x|_{\mathfrak p}=(N\mathfrak p)^{-\operatorname{ord}_{\mathfrak p}x}$. For integers $H\ge1$, $L\ge3$ odd, $1\le h\le3$, put $D=L-1$, $t=\binom{H+h}{h}$, $J=Lt$. Suppose $J$ columns with data $z(v)\in\mathbb Z^h$, $u(v)\in K$ positive at the distinguished place give a nonsingular matrix
\[
 \left(\binom{z(v)}{\alpha}u(v)^l\right)_{|\alpha|\le H,\ -D/2\le l\le D/2\ ;\ v}.
\]
Here $\alpha$ ranges over nonnegative multi-indices and binomials multiply coordinatewise. Write $\|x\|_2^2=J^{-1}\sum_v|x(v)|^2$ and let
\[
 R=\sum_{\omega\ \mathrm{other}}\|\log|u|_\omega\|_2 ,
\]
where the sum includes the finite places. Let $Z$ be obtained from $z$ by a unit triangular real linear change, $|Z_i(v)|\le U_i$ with $U_i>0$, and put
\[
 B=\frac H{h+1}\log\left[\left(\frac{(h+1)\mathrm e}{H}\right)^h\prod_{i=1}^h U_i\right].
\]
At the distinguished place suppose $\log u(v)=s(v)+E(v)$ with $s$ affine in $z$, $|s(v)|\le S$, $(D/2)|E(v)|\le\exp(-W)$ and $S,W>0$. For any $\rho,\kappa>0$, writing $x_+=\max(0,x)$,
\[
\begin{aligned}
 &\frac{\rho D^2(H+1)}{L(h+1)}
 \left[1-\left(1-\frac{W}{\rho D(H+1)}\right)_+^{h+1}\right]\\
 &\quad\le 4(\log J+B)+H\log\sqrt h
 +\sqrt{\frac{L^2-1}{12}}R+\frac L4 S\cosh(\rho+\kappa)
 +\log\frac{2\mathrm e}{1-\exp(-\kappa)} .
\end{aligned}
\]
\label{lem:n2_layers}
\end{lemma}

\begin{proof}
Apply the product formula to the determinant and divide logarithms by $J$. At places other than the distinguished one, for each permutation of the columns the mean logarithm of the exponential factors is at most
\[
 \sqrt{(L^2-1)/12}\,\|\log|u|_\omega\|_2
\]
by Cauchy--Schwarz, since each $l$ occurs $t$ times. At finite places this suffices by integrality of all binomials and the ultrametric inequality.

At each real place change polynomial rows in every block to $Z^\alpha/\alpha!$. The leading terms of the binomials and the triangular substitution give determinant one. Factor out $\prod_i U_i^{\alpha_i}/\alpha!$ per row, leaving monomials in $Z_i/U_i$. The mean logarithm of the factors removed is at most $B$, by $\log(n!)\ge n\log n-n$, convexity, and the mean $H/(h+1)$ of each $\alpha_i$ by symmetry with the slack coordinate. A permutation expansion costs at most $\log J$ per row.

At the distinguished place rotate the scaled variables orthogonally to coordinates $Y$ with $s$ affine in $Y_1$ alone. The substitution on each homogeneous degree has determinant of modulus one, since the eigenvalues on symmetric powers are products of eigenvalues of the rotation. Now $|Y_i|\le\sqrt h$, costing at most $H\log\sqrt h$ per row.

Expand $\exp(ls)$ in Chebyshev polynomials of $s/S$. The coefficient of index $p\ge0$ is bounded by
\[
 2\exp\big(|l|S\cosh(\rho+\kappa)-(\rho+\kappa)p\big).
\]
Indeed use the Laurent series on replacing $s/S$ by $(w+w^{-1})/2$, pairing opposite powers and estimating on $|w|=\exp(\rho+\kappa)$. The Chebyshev factors have modulus at most one on the interval. The Taylor terms of $\exp(lE)$ in degree $b$ have modulus at most $\exp(-Wb)/b!$. Both series converge absolutely on the column set. Expand the determinant by multilinearity, choosing one pair $(p,b)$ in each row. After setting aside the saving $\rho p+Wb$, the remaining factors in one row sum to at most
\[
 2e^{|l|S\cosh(\rho+\kappa)}\sum_{p\ge0}e^{-\kappa p}\sum_{b\ge0}\frac1{b!}
 =\frac{2\mathrm e}{1-e^{-\kappa}}e^{|l|S\cosh(\rho+\kappa)}.
\]
Thus the cost per row, apart from the exponential term with mean $|l|=(L^2-1)/(4L)$, is at most $\log(2\mathrm e/(1-\exp(-\kappa)))$.

Fix a transverse monomial indexed by $\beta=(\alpha_2,\ldots,\alpha_h)$ and put $m=H+1-|\beta|$. Of its $Lm$ rows, the terms with $b=0$ and $p\le P$ span dimension at most $m+P$, since after the common transverse factor they are polynomials in $Y_1$ of degree at most $m-1+P$. Thus in a nonzero determinant term, if $k$ rows have $b=0$, their ordered indices $p_i$ satisfy $p_i\ge(i-m)_+$ for $1\le i\le k$, since the first $i$ of these rows are independent and lie in a space of dimension at most $m+p_i$. The other rows save at least $W$ each. The total saving for this monomial is therefore at least
\[
 \sum_{j=1}^{Dm}\min(W,\rho j)
 \ \ge\int_0^{Dm}\min(W,\rho y)\,dy
 =\rho D\int_0^{W/\rho}(m-x/D)_+\,dx .
\]
For an integer $0\le n\le H$,
\[
 \frac1t\sum_\beta(m-n)_+
 =\frac{\binom{H+h-n}{h}}{\binom{H+h}{h}}
 \ge\left(1-\frac n{H+1}\right)_+^h.
\]
Both sides vanish for integers $n>H$. Linear interpolation of the left side dominates the convex right side for all real $n\ge0$. Use $n=x/D$, integrate and divide by $J$. The resulting saving is the left side of the assertion, proving the inequality.
\end{proof}

\section{The fourth element} \label{sec:fourthel}

We apply the two lemmas to the five numbers of Lemma~\ref{lem:e3_units}. The columns are the lattice points of a body in a centred lattice of exponent vectors: in the coordinates $(s,y,\nu)$ of Lemma~\ref{lem:e3_ball} it is an interval times a four-dimensional ellipsoid, rounded to the lattice. The finite places contribute through the denominators of the two ratios, and we bound their contributions jointly rather than one at a time; this is the source of the numerical gain over a direct application of the method (Lemma~\ref{lem:e3_ball}). The parameters $H$ and $D$ then balance the supply of columns against the demand of Lemma~\ref{lem:n2_rank}, which gives the power $\Xi^{5/2}$ (Proposition~\ref{prop:e3_height}).

\begin{lemma}
Let $a<b<c<d$ be a Diophantine quadruple with $b>4000$. Set $T=\log(2\sqrt d)$ and take $\Xi\ge60$ with
\[
 e^\Xi\ge\max\left\{c,4ab,\frac{b(c-a)}{a(c-b)}\right\}.
\]
For integers $H$ and positive even $D$ with
\[
 H\ge1600\Xi^{5/2},\qquad 4D<0.00018\,H^2/\Xi^5,\qquad T\ge90H,\qquad D<H,
\]
there are data satisfying the hypotheses of Lemma~\ref{lem:n2_layers} with $L=D+1$, some $1\le h\le3$,
\[
 S=0.018H,\qquad W=1.99T,\qquad R\le0.626\sqrt6\,H .
\]
Take $U_i=0.03TH/\Xi$ except that $U_3=0.004 H$ when $h=3$.

\label{lem:e3_ball}
\end{lemma}

\begin{proof}
For $(p_i,q_i)=(a,b),(b,c),(a,c)$ put
\[
 u_i=\sqrt{p_iq_i+1}+\sqrt{p_iq_i},\quad A_i=\log u_i,\quad
 S_{p_iq_i}=\sqrt{d+1/p_i}+\sqrt{d+1/q_i},\quad B_i=\log(1/p_i-1/q_i).
\]
Use lattice coordinates $(k_1,k_2,k_3,\nu_1,\nu_2)$ with $\nu_3=-\nu_1-\nu_2$ and projection onto $k$. Our multiplicative coordinate is
\[
 u(k,\nu)=\prod_i u_i^{k_i}S_{p_iq_i}^{\nu_i},\qquad
 \log u=s+E,\quad s=A\cdot k,\quad E=\sum_i\nu_i(\log S_{p_iq_i}-T).
\]
We have $0<\log S_{p_iq_i}-T<1/(2ad)$ and $-2\Xi\le B_i<0$.

By Lemma~\ref{lem:e3_units}, $u$ takes values in $K=\mathbb Q(\sqrt{ab},\sqrt{ac})$ and is injective. For a conjugation changing the sign of $\sqrt{p_iq_i}$, the modulus of the corresponding sum changes from $S_{p_iq_i}$ to $\exp(B_i)/S_{p_iq_i}$ by subtraction of squares. This rule on ratios is unambiguous since $\sum\nu_i=0$.

Let $F=\sum_i B_i\nu_i$. The two ratios $\exp(B_i-B_3)$ for $i=1,2$ are the fractions in Lemma~\ref{lem:e3_units}. Both lie in $[e^{-\Xi},1]$ since the first exceeds $1/b$ and the second is covered by hypothesis, so $|B_i-B_3+\Xi/2|\le\Xi/2$. As the three $\nu_i$ sum to zero,
\[
 |F|=\left|\sum_i(B_i-B_3+\Xi/2)\nu_i\right|\le(\Xi/2)\sum_i|\nu_i|=\Xi\max_i|\nu_i|.
\] The three remaining real logarithms, indexed by the pair whose sign is fixed, are
\[
 z_i^*=2A_i k_i+(2\log S_{p_iq_i}-B_i)\nu_i+F-s-E,\qquad
 \sum_i z_i^*=2F-s-E .
\]
Let $y_i=z_i^*-(2F-s-E)/3$. Extend the forms linearly to real coordinates and take
\[
 \mathcal B:\quad |s|\le0.018H,\qquad \sum_i y_i^2+13.5\Xi^2\sum_i\nu_i^2\le(0.625H)^2 .
\]
Here $2\sqrt{4000}<u_i<2c+1$, giving $4.8<A_i<1.02\Xi$. Also $u_1<\sqrt{e^\Xi+4}$ and $u_2u_3<4c\sqrt{ab}(1+1/16000)^2<2.01e^{1.5\Xi}$. Thus $A_1<0.501\Xi$, $A_2+A_3<1.5\Xi+0.70$, so $A_1A_2A_3<0.29\Xi^3$ by the arithmetic-geometric mean inequality. The $\nu$ coordinates are unchanged. After factoring $A_i$ out of column $i$, the $k$-parts of $s,y_1,y_2$ have rows $(1,1,1)$, $(4,-2,-2)/3$, $(-2,4,-2)/3$ of determinant $4$. Thus the absolute Jacobian of $(s,y_1,y_2,\nu_1,\nu_2)$ is $4A_1A_2A_3$. Each zero sum turns a sum of three squares into the form with matrix $\left(\begin{smallmatrix}2&1\\1&2\end{smallmatrix}\right)$ of determinant $3$. Hence the quadratic form in the last four coordinates has determinant $3^2(13.5\Xi^2)^2=(40.5\Xi^2)^2$. The four-ball volume gives
\[
 \operatorname{vol}(\mathcal B)\ge\frac{\pi^2\,0.018\,(0.625)^4}{162\cdot0.29}H^5/\Xi^5>0.00056H^5/\Xi^5 .
\]

Round first $\nu_1,\nu_2$ to nearest integers. For the resulting error $\Delta_0\nu$, choose integers rounding each $k_i$ with a shift, so that
\[
 |2A_i\Delta_0 k_i+(2\log S_{p_iq_i}-B_i)\Delta_0\nu_i|\le A_i .
\]
The three errors inside the absolute values, centred by subtracting their mean, are exactly $\Delta_0 y_i$. Their sum before centring is $2\Delta_0 s+2\Delta_0 E-\Delta_0 F$. Since $|\Delta_0 F|\le\Xi$, $|\Delta_0 E|<1$ and $\sum_i A_i<2.001\Xi+0.70$, we get $|\Delta_0 s|<4\Xi$ and the quadratic norm of the error is $<7\Xi$, since $\sum(\Delta_0\nu_i)^2\le1.5$. The error lies in $0.001 \mathcal B$ by $H/\Xi>700000$. Each rounding cell has volume one by integration first in $k$. Rounding $0.799 \mathcal B$ therefore gives more than $0.00018 H^5/\Xi^5>4H^3D$ lattice points in $0.8 \mathcal B$.

On $\mathcal B$ we have $|\nu_i|\le0.139H/\Xi$, $(D/2)|E|<T^2\exp(-2T)<\exp(-1.99T)$ and
\[
 \sum_i(z_i^*)^2+12\Xi^2\sum_i\nu_i^2\le (0.626H)^2
\]
since
\[
 (2F-s-E)^2/3\le2F^2+(s+E)^2,\qquad
 2F^2\le2\Xi^2\max_i|\nu_i|^2\le\tfrac43\Xi^2\sum_i\nu_i^2,
\]
and $13.5-4/3>12$, $|s+E|<0.019H$, $0.625^2+0.019^2<0.626^2$. Hence
\[
 |2A_i k_i+(2\log S_{p_iq_i}-B_i)\nu_i|<0.79 H .
\]
This gives injectivity of projection onto $k$ on the lattice points of $\mathcal B$, since $2\log S_{p_iq_i}-B_i>2T$. Also $|k_i|\le0.144TH/(A_i\Xi)$ since $T>1000\Xi$.

Apply Lemma~\ref{lem:n2_rank} to the body $0.8\mathcal B$ and take a nonsingular maximal minor, centring the exponents by column factors $u^{-D/2}$. The selected coordinates express $s$ affinely. For $h=3$ use the unit triangular change to $(k_1,k_2,s/A_3)$. For $h\le2$ use the chosen coordinates unchanged. Since $A_i>4.8$, this gives the stated widths.

Finally let $g_i$ be the unused member of $\{a,b,c\}$ and $x_p=\sqrt{pd+1}$. The three numbers
\[
 L_i=\sqrt{abc}\,S_{p_iq_i}=x_{p_i}\sqrt{g_iq_i}+x_{q_i}\sqrt{g_ip_i}
\]
are algebraic integers in $K$. Their two conjugate moduli occur twice each and have product $g_i(q_i-p_i)$. Thus the finite sum of absolute logarithms of $L_i$ equals $2\log(g_i(q_i-p_i))$ by the product formula. For $x=\log a/\Xi$, $y=\log b/\Xi$ we have $0<x+y<1$ and $0\le x<y$. The sum of squares of the three finite weights is at most
\[
 4\Xi^2(2(1+y)^2+(1+x)^2)\le36\Xi^2
\]
since $2(2-x)^2+(1+x)^2=9-6x+3x^2\le9$. Since $u(k,\nu)$ is a unit times $\prod L_i^{\nu_i}$, the triangle inequality for root mean squares over the columns and Cauchy--Schwarz with $1^2+1^2+1^2+6^2/12=6$ give
\[
 R\le\sum_i\|z_i^*\|_2+6\Xi\left(\sum_i\|\nu_i\|_2^2\right)^{1/2}
 \le\sqrt6\left(\sum_i\|z_i^*\|_2^2+12\Xi^2\sum_i\|\nu_i\|_2^2\right)^{1/2}
 \le0.626\sqrt6\,H .
\]
\end{proof}

\begin{prop}
Let $a<b<c<d$ be a Diophantine quadruple with $b>4000$. Set $T=\log(2\sqrt d)$ and take $\Xi\ge60$ with
\[
 e^\Xi\ge\max\left\{c,4ab,\frac{b(c-a)}{a(c-b)}\right\}.
\]
With $w=1+\max(0,\log(T/(10^9\Xi)))/12$ one has
\[
 T<170000\,\Xi^{5/2} w^2.
\]
In particular $\Xi=\max(60,\log c)$ suffices for $c>4ab$, and $\Xi=\max(60,2\log c)$ always suffices.

\label{prop:e3_height}
\end{prop}

\begin{proof}
For $c>4ab$ we have $b(c-a)/(a(c-b))<4b/(3a)<c$. The ratio is always below $c^2$ since $b<c$, $c-a<c$ and $a(c-b)\ge1$. To check $4ab\le c^2$ for the remaining triples, use Lemma~\ref{lem:ht2_lem_gap} and $c=a+b+2r>2\sqrt{ab}$.

Suppose the asserted bound on $T$ fails and take
\[
 H=\lceil1600\Xi^{5/2}w\rceil,\qquad D=2\lceil54w\rceil,\qquad L=D+1 .
\]
Thus $H>4\cdot10^7$, $H+1<1601\Xi^{5/2}w$, $108w\le D<110w$, and $4D<440w<0.00018H^2/\Xi^5$. Apply Lemma~\ref{lem:e3_ball}, then Lemma~\ref{lem:n2_layers} with $\rho=4.2$, $\kappa=0.001$. Since $1.99\cdot170000>1.9\cdot110\cdot1601$, we have $W=1.99T>1.9D(H+1)$. Dividing by $LH$ gives on the left at least
\[
 4.2(108/109)^2\frac{1-(1-1.9/4.2)^{h+1}}{h+1},
\]
exceeding $1.443,1.148,0.938$ for $h=1,2,3$ respectively.

The $R,S$ terms on the right after division cost at most
\[
 0.626/\sqrt2+0.0045\cosh(4.201)<0.593.
\]
By definition $T/\Xi\le10^9\exp(12(w-1))$. Substitution in the widths gives
\[
 4B/H\le38w,52w,36.1w,
\]
respectively. Indeed, $j=\min(h,2)$ widths are $0.03TH/\Xi\le3\cdot10^7 e^{12(w-1)}H$ and the remaining width, if $h=3$, is $0.004H$. Thus
\[
 \frac{4B}H\le\frac4{h+1}\log\Bigl[\bigl((h+1)\mathrm e\bigr)^h(3\cdot10^7)^j\,0.004^{h-j}\Bigr]+\frac{48j}{h+1}(w-1).
\]
The constant terms are below $37.83$, $51.52$, $36.08$, and the slopes are $24$, $32$, $24$. Since $J<L(H+3)^3$, $L<H$, the remaining terms before division, including $H\log\sqrt h$, cost less than $0.56H$. Since $L>108w$ and $w\ge1$, the right side after division is at most
\[
 0.593+(38.56,52.56,36.66)/108,
\]
which is below $0.951$, $1.080$, $0.933$, respectively. Each contradicts the corresponding lower bound.
\end{proof}

\section{Pell indices and descent} \label{sec:descent}

The first subsection applies to every triple with $b>4000$. From the second on, $\{a,b,c\}$ is a triple that is not Euler, and we locate it in the descent tree of He, Togb\'e and Ziegler \cite{bib:he2016h}: we prove $c<10^{86}$ and give an explicit list of candidates (Theorem~\ref{thm:e3_c86}, Corollary~\ref{cor:e3_prune}).

\subsection{The seeds and their coincidences} \label{subsec:des_seeds}

We use two known facts about an irregular extension: it lies above the regular one and forces $b>4000$, and a common term of the two Pell sequences has one of two parity types.

\begin{lemma}
Every irregular Diophantine quadruple $0<a<b<c<d$ satisfies $d>d_+(a,b,c)$ and $b>4000$.
\label{lem:ht2_lem_irr}
\end{lemma}

\begin{proof}
This is \cite[Lemma~2.5]{locbib:HeTogbe2026Finite}. The inequality $d>d_+(a,b,c)$ is \cite[Proposition~1]{locbib:Dujella2004Quintuples} (see \cite[p.~3804]{locbib:FujitaMiyazaki2018}), and, given it, $b>4000$ is \cite[Lemma~2.1]{locbib:FujitaMiyazaki2018}, from \cite[Lemma~3.4]{locbib:CipuFilipinFujita2016}.
\end{proof}

\begin{lemma}
If $d>d_+(a,b,c)$ then $z$ has a representation of type I or of type II.
\label{lem:two_typ_nor:1}
\end{lemma}

\begin{proof}
This is \cite[Lemma~3.2]{locbib:HeTogbe2026Finite}, after \cite[Theorem~1.3]{locbib:FujitaMiyazaki2018} and \cite[Lemma~2.3]{locbib:CipuFujitaMiyazaki2018}. The positive seeds $x_1$, $y_2$ are fixed by $az_1^2-cx_1^2=a-c$ and $bz_2^2-cy_2^2=b-c$, which give $x_1=y_2=1$ for $z_1=z_2=\lambda$ and $x_1=y_2=r$ for $(z_1,z_2)=(\lambda t,\lambda s)$.
\end{proof}

\begin{definition}
Let $a<b<c$ be a Diophantine triple with $b>4000$. With the roots and units of the Pell notation, put $B_a=\log\beta$ and $B_b=\log\gamma$. For each sign $\lambda=\pm1$ the allowed \textbf{seeds} are
\[
\begin{array}{c|c|c|cc}
 \text{type}&\text{condition}&\epsilon&(z_1,x_1)&(z_2,y_2)\\ \hline
 \mathrm I&\text{all triples}&0&(\lambda,1)&(\lambda,1)\\
 \mathrm {II}&c>4ab&1&(\lambda t,r)&(\lambda s,r).
\end{array}
\]
For $m,n\ge0$ write $V_m,W_n$ for the first coordinates of
\[
 \begin{pmatrix}s&c\\a&s\end{pmatrix}^{j}\binom{z_1}{x_1},\qquad
 \begin{pmatrix}t&c\\b&t\end{pmatrix}^{k}\binom{z_2}{y_2},
 \qquad j=2m+\epsilon,\quad k=2n+\epsilon.
\]
Set $H_a=z_1+x_1\sqrt{c/a}$, $H_b=z_2+y_2\sqrt{c/b}$ and $\omega_0=H_a/H_b$.
\label{def:e3_seed}
\end{definition}

Each type comes with two signs $\lambda$, which gives two seeds for every triple and four when $c>4ab$. The next lemma is the common input of the paper. A coincidence of Pell terms in the range of an irregular extension bounds the indices in terms of $d$, and it gives a very small linear form in $\log\beta$, $\log\gamma$ and the logarithm of a seed ratio $\omega_0$, and a congruence modulo $4c$ or $c$ between the indices. There is a reason for the strict inequality $n<m$: for an Euler triple the negative seed of type I gives $V_1=W_1=2cr-1$, which is the regular extension, and from the second step on the two sequences separate at equal indices.

\begin{lemma}
Let $a<b<c$ be a Diophantine triple with $b>4000$. For each seed of Definition~\ref{def:e3_seed} we have $\omega_0>0$. For a coincidence $V_m=W_n$ with $m,n\ge0$, the number $d=(V_m^2-1)/c$ is an irregular extension if and only if
\[
 0<n<m<2n .
\]
For every coincidence in this range, writing $T=\log(2\sqrt d)$, we have
\[
 m\log(4ac),\quad n\log(4bc)<T+2\log c ,
\]
\[
 0<jB_a-kB_b+\log\omega_0<\beta^{2-2j}.
\]
For a type I seed one may replace the upper bound by $\kappa_\lambda\beta^{-2j}$, where
\[
 \kappa_\lambda=\frac{2c(b-a)}{b(\sqrt c+\lambda\sqrt a)^2}.
\]
Moreover, with $e=d_-(a,b,c)$ and $\Delta=m-n$,
\begin{align*}
 \mathrm{I}:\quad &4c\mid bn^2-am^2+\lambda(tn-sm),\\
 \mathrm{II}:\quad &c\mid bN-aM+\lambda e\Delta,\qquad
 N=2n(n+1)-\lambda\Delta,\quad M=2m(m+1)+\lambda\Delta.
\end{align*}

\label{lem:e3_coinc}
\end{lemma}

\begin{proof}
By Lemma~\ref{lem:reg_ext_dio}, $c\ge a+b+2r$, so $c>4a$ and $cr>st$ by squaring. Also $s+t\le c$ with equality only in the Euler case, since $(s+t)/c$ decreases with $c$ and equals one at $a+b+2r$. Thus $t-s=c(b-a)/(s+t)\ge b-a$.

The traces of the squared matrices give
\[
 V_{i+1}-2V_i+V_{i-1}=4acV_i
\]
and similarly for $W$ with $b$. Direct multiplication gives
\[
 \begin{array}{c|cc}
 & V_0=W_0 & V_1\\ \hline
 \mathrm I &\lambda&\lambda(2ac+1)+2cs\\
 \mathrm {II}&cr+\lambda st &(4ac+1)V_0+2cr .
 \end{array}
\]
Interchange $a,s$ with $b,t$ for $W_1$. Both sequences increase strictly and are positive from index one. We have $V_1\le W_1<V_2$. For the second inequality use $V_1\ge2c(s-a)-1\ge2cr-1$, $W_1<4c^2+1$ in type I and $(4ac+2)(4ac+1)>4bc+2$ in type II. The recurrence coefficients for $V_i,W_i,V_{2i}$ are strictly increasing, the last being $(4ac+2)^2-2$. Comparing first differences gives $V_i<W_i<V_{2i}$ for $i\ge2$. Equality $V_1=W_1$ occurs only for an Euler triple with the type I seed $\lambda=-1$, and there the common value is $2cr-1=cr+st$ by Lemma~\ref{lem:e3_id}. This gives $d_+$, as does the type II seed with $\lambda=1$ at index zero. The other zero-index values give no extension above $c$ by Lemma~\ref{lem:reg_ext_dio}. Thus an irregular extension requires the indicated range.

Conversely, in this range $m\ge3$ and $z=V_m>2cr>cr+st$ by the initial values and the recurrence. Since $V_i\equiv V_0\bmod c$ and $V_0^2\equiv1\bmod c$, the integer $d=(z^2-1)/c$ exceeds $d_+$ by Lemma~\ref{lem:reg_ext_dio}. The matrices preserve the forms $az^2-cx^2$ and $bz^2-cy^2$, so the second coordinates give the remaining squares.

For $p=a,b$ the initial factors satisfy $\sqrt p\,H_p>3/8$. Indeed $\sqrt c>\sqrt a+\sqrt b$ in type I. In type II rationalize the smaller choice using $cr^2-at^2=c-a$, $cr^2-bs^2=c-b$ and $c>4ab$, obtaining $\sqrt p\,H_p>3\sqrt c/(8r)>3/8$. More precisely
\[
 \sqrt a H_a>\begin{cases}
 \sqrt c/2&\mathrm I,\\
 3\sqrt c/(8r)&\mathrm {II},
 \end{cases}
 \qquad \frac{2c}{aH_a^2}<\beta^2
\]
since $c>4a$ and in type II $128r^2/9<4ac$. Set $P=H_a\beta^j$, $Q=H_b\gamma^k$. The conjugate expressions for $z$ give
\[
 2z=P-(c/a-1)/P=Q-(c/b-1)/Q,\quad
 P=z+\sqrt{z^2+c/a-1},\quad Q=z+\sqrt{z^2+c/b-1}.
\]
Here $P,Q<3\sqrt{cd}$ since $z^2=cd+1$ and $z^2+c/p-1=cd+c/p$. Hence $\beta^j,\gamma^k<8c\sqrt d<2c^2\sqrt d$, proving both index bounds as $\beta^2>4ac$ and $\gamma^2>4bc$.

Since $j\ge6$ and $\beta>120$, we have $2z>P/\sqrt2$. Subtracting the roots yields
\[
 0<\log(P/Q)<\frac{P-Q}Q<\frac{c/a-c/b}{4z^2}
 <\frac{2(c/a-c/b)}{H_a^2}\beta^{-2j}<\beta^{2-2j}.
\]
For even exponents the coefficient of $\beta^{-2j}$ is $\kappa_\lambda$.

Finally the second difference equations give
\[
 V_i\equiv\begin{cases}
 \lambda+2c(\lambda ai^2+si)\pmod{8c^2}&\mathrm I,\\
 V_0+2c(\lambda st\,a i(i+1)+ri)\pmod{c^2}&\mathrm {II}.
 \end{cases}
\]
Indeed in type I $V_i\equiv\lambda\bmod 2c$, and in type II $V_i\equiv\lambda st\bmod c$. Compare with $W_n$. In type II multiply the congruence after cancelling $c$ by $st$ and use $s^2t^2\equiv1\bmod c$ and $2rst=(2ab+1)c+a+b-e$. This yields
\[
 2\lambda\bigl(am(m+1)-bn(n+1)\bigr)+(a+b-e)\Delta\equiv0\pmod c .
\]
Multiply by $-\lambda$ to get the stated divisibility without dividing by two modulo $c$ (compare \cite[Section~7.2]{locbib:HeTogbe2026Finite}).
\end{proof}

\subsection{The descent tree and the conic of regular extensions} \label{subsec:des_conic}

The regular extension maps of a pair and the descent organise the Diophantine triples into a tree.

\begin{thm}
Let $p<q<w$ be a Diophantine triple which is not Euler, that is, $w\ne p+q+2\sqrt{pq+1}$. Then $d_-(p,q,w)$ is a positive integer distinct from $p$ and $q$, $\{p,q,d_-(p,q,w)\}$ is a Diophantine triple, $d_+\bigl(p,q,d_-(p,q,w)\bigr)=w$, and $pq\,d_-(p,q,w)<pqw/12$. Iterating this replacement of the largest element reaches an Euler triple after fewer than $\log(pqw)/\log12$ steps.
\label{thm:can_des_tog}
\end{thm}

\begin{proof}
This is \cite[Section~2 and Proposition~2.2]{locbib:HeTogbe2026Finite}, after \cite[Propositions~1--3]{bib:he2016h}: the descent replaces the largest element $w$ by $d_-(p,q,w)$ and inverts the regular extension $d_+$.
\end{proof}

\begin{definition}
Let $T=\{a,b,c\}$ with $a<b<c$ be a Diophantine triple (Definition~\ref{def:dio_tup_and}) which is not an Euler triple.

\textbf{Descent partner.} The \textbf{descent partner} of $T$ is
\[
e(T)=d_-(a,b,c)
\]
(Definition~\ref{def:reg_ext_map}). We write $e=e(T)$; it is the number $e$ of the Pell notation. The descent of $T$ is written $\partial T$; it is the set $\{a,b,e\}$.

\textbf{Iterated descents.} Let $\deg T$ be the degree of $T$. Put $\partial^0T=T$ and, for $1\le i\le\deg T$, let $\partial^iT=\partial(\partial^{i-1}T)$ be the descent of $\partial^{i-1}T$. Thus $\partial^iT$ is the $i$-fold descent of $T$; by the definition of the degree, $\partial^0T,\dots,\partial^{\deg T-1}T$ are not Euler and $\partial^{\deg T}T$ is an Euler triple. If $\deg T\ge2$, the descent partner of the descent is
\[
f=e(\partial T);
\]
it is the number $f$ of the Pell notation.

\textbf{Position.} The \textbf{position} of the descent partner of $T$, briefly the position of $T$, is
\begin{itemize}
\item \textbf{high} if $b<e<c$;
\item \textbf{middle} if $a<e<b$;
\item \textbf{low} if $e<a$.
\end{itemize}
The triple $T$ is called \textbf{high}, \textbf{middle} or \textbf{low} accordingly.

The descent and the degree are those of He, Togb\'e and Ziegler \cite{bib:he2016h}.
\label{def:des_par_ite}
\end{definition}

Descent ends at an Euler triple; read upwards, it is a tree.

\begin{definition}
Let $T=\{a,b,c\}$ with $a<b<c$ be a Diophantine triple (Definition~\ref{def:dio_tup_and}), and put $X=d_+(a,b,c)$ (Definition~\ref{def:reg_ext_map}).

\textbf{Children.} The \textbf{high child}, the \textbf{middle child} and the \textbf{low child} of $T$ are the sets
\[
T^{\rm h}=\{a,b,X\},\qquad T^{\rm m}=\{a,c,X\},\qquad T^{\rm l}=\{b,c,X\};
\]
together they are the \textbf{children} of $T$. A set $Y$ is \textbf{reached from $T$ by $j\ge1$ child steps} if there are Diophantine triples $T=Y_0,Y_1,\dots,Y_j=Y$ such that $Y_i$ is a child of $Y_{i-1}$ for $1\le i\le j$.

\textbf{Root of the smaller pair.} Put $r(T)=\sqrt{ab+1}$, the root of the pair of the two smaller elements of $T$; thus $r(T)=r$.

\textbf{Euler roots.} The \textbf{Euler root} of an Euler triple $E$ is $r(E)$. If $\deg T\ge1$, the Euler root of $T$ is the Euler root of the Euler triple $\partial^{\deg T}T$ (Definition~\ref{def:des_par_ite}).

The children and the descent tree they form are those of He, Togb\'e and Ziegler \cite[Section~4]{bib:he2016h}.
\label{def:chi_and_eul}
\end{definition}

The regular extensions of a pair lie on a conic. Near infinity the conic is close to its asymptote: by Lemma~\ref{lem:n2_slope}, $x$ and $\sqrt{xy+1}$ lie within $1$ and $u$ of $\tau^2y$ and $\tau y$. Substituting the asymptote turns a combination $Ax+C\sqrt{xy+1}-By$ with small integer coefficients into $y$ times the quadratic number $A\tau^2+C\tau-B$, whose norm is a nonzero integer when $2uA+C\ne0$ and whose conjugate is not large. So such a combination bounds $y$ unless it is itself large.

\begin{lemma}
Let $\{p,q,x\}$ be a Diophantine triple in any order, $y=d_+(p,q,x)$, $P=pq$, $u=\sqrt{P+1}$. With $\tau=u-\sqrt P$ we have
\[
 4Px<y<8Px,\qquad 0<\tau^2 y-x<1,\qquad |\sqrt{xy+1}-\tau y|<u .
\]
Suppose $m\ge3$ is an integer and $A,B,C$ are integers with $0<|A|\le3m^2$, $|B|\le4m^2$, $|C|\le m$ and $2uA+C\ne0$. Then
\[
 y\le 15m^2u^2\left(|Ax+C\sqrt{xy+1}-By|+3m^2+mu\right).
\]

\label{lem:n2_slope}
\end{lemma}

\begin{proof}
Write $S=p+q\le P+1$, $P\ge3$. The bounds on $y$ follow from Lemma~\ref{lem:reg_ext_dio}, since $d_-\ge0$ by symmetry and $(4P+2)x+2S<8Px$. Put $\tau=u-\sqrt P$. The regular extension formula gives
\[
 0<y-\tau^{-2}x=S+\frac{2u(Sx+1)}{\sqrt{Px^2+Sx+1}+\sqrt P\,x}<3S .
\]
Here $u(S+1)/\sqrt P<2S$ since $P\ge3$, $S\ge4$. Multiplying by $\tau^2<1/(4P)$ gives $0<\tau^2 y-x<3S/(4P)\le1$. Also $2u\sqrt{xy+1}=x+y-S$ by the same formula, so
\[
 |\sqrt{xy+1}-\tau y|=|x-\tau^2 y-S|/(2u)<u.
\]
Now $\eta=A\tau^2+C\tau-B=(2uA+C)\tau-A-B$ is a nonzero algebraic integer, since $P=u^2-1$ is nonsquare. Replacing $\tau$ by $u+\sqrt P<2u$ bounds the absolute value of the conjugate by $12m^2u^2+2mu+4m^2<15m^2u^2$. The integer norm and the two approximations give
\[
 \frac{y}{15m^2u^2}<y|\eta|\le|Ax+C\sqrt{xy+1}-By|+3m^2+mu .
\]
\end{proof}

\subsection{The first two ancestors} \label{subsec:des_ancestors}

We now combine the bound for the fourth element with the arithmetic of the Pell equations. The congruences of Lemma~\ref{lem:e3_coinc} have integer quotients. Viewing $c$ as the regular extension of its parent, Lemma~\ref{lem:n2_slope} turns them into a bound for the root of the smaller pair of the parent or, in one case, of the grandparent (Proposition~\ref{prop:e3_ancestor}). The grandparent is needed only in type II with $\lambda=-1$ and $J=0$, where the term in $c$ disappears and the remaining identity involves the parent. Together with Proposition~\ref{prop:e3_height} this bounds $c$ and the indices (Theorem~\ref{thm:e3_ncap}).

\begin{prop}
Let $a<b<c<d$ be an irregular Diophantine quadruple with $b>4000$ and non-Euler $Y=\{a,b,c\}$. In any representation,
\[
 c<10^8 m^{12}(\log c)^4 .
\]
Write $\rho$ for the square root of one plus the product of the two smallest members of a triple, and $\partial$ for descent. Then either (i) $\rho(\partial Y)\le m$ or (ii) $e>b$, $\partial Y$ is non-Euler and $\rho(\partial^2 Y)^2\le1+4m\log c$.
The second alternative is needed only for type II with $\lambda=-1$, $J=0$ and a non-Euler parent, where $J=(bN-aM+\lambda e\Delta)/c$ with $N,M$ as in Lemma~\ref{lem:e3_coinc}. More precisely:
\begin{enumerate}
\item In type I, $c\le9bm^2$. In type II with $J\ne0$, $c<100m^8$.
\item In type II with $J=0$ and an Euler parent, $c<32m^3$.
\item In type II with $J=0$ and a non-Euler parent we have $e>b$, $e>4abf$, $c<2e^2$. For $\lambda=1$ we have $bf\le m$ and $e<4a(m+1)$. For $\lambda=-1$ we have
\[
 af<4m\log c,\qquad
 2\Delta\log c>\bigl(0.4(2m+1)-2\bigr)\log(b/a).
\]
\end{enumerate}

\label{prop:e3_ancestor}
\end{prop}

\begin{proof}
By Theorem~\ref{thm:can_des_tog} we have $\partial Y=\{a,b,e\}$, $c=d_+(a,b,e)$. Use Lemma~\ref{lem:n2_slope} with $x=\max(b,e)$, $y=c$ and the remaining pair $a,\min(b,e)$, so $u=\rho(\partial Y)$ and
\[
 4(u^2-1)x<c<8(u^2-1)x.
\]
Since $c>4abe\ge4ab$, we can use the index inequalities and first congruences of Lemma~\ref{lem:e3_coinc}, in particular $m\ge3$ and $1\le\Delta<m/2$.

\textbf{Even indices.} Write $A=bn^2-am^2$, $B'=tn-sm$ and $J=(A+\lambda B')/c\in4\mathbb Z$. If $c>4bm^2$, then $|A|+|B'|<4c$ by $t<\sqrt{bc}+1$, so $J=0$ and
\[
 A(c+\lambda(tn+sm))=m^2-n^2 .
\]
In this case both factors are nonzero integers since $m\ne n$, so $|c+\lambda(tn+sm)|<m^2$. Consequently $c\le9bm^2$, since otherwise $c-2mt>c/3-2m>m^2$. Also $u\le m$. Indeed if $u>m$ then $b>m$ and $c>4bm^2$, whence
\[
 c-(tn+sm)>c-(2m-1)(\sqrt{bc}+1)>c/(2m)-2m>m^2 ,
\]
again impossible.

If $e>b$, then $b\le m^2$ and we are done. Otherwise use Lemma~\ref{lem:n2_slope} with coefficients $(n^2,J,\lambda n)$, since $|J|<4m^2$ by $t<c$ and the form is $\lambda sm+am^2$. As $a\le m^2$ and $s<2\sqrt{ac}$, this gives
\[
 c\le15m^4(m^4+2m^2\sqrt c+4m^2),
\]
hence $\sqrt c<40m^6$.

\textbf{Odd indices.} Put $J=(bN-aM+\lambda e\Delta)/c\in\mathbb Z$. We have $0<N<2m^2$, $N<M<3m^2$ and $N-\Delta\ge2n^2$. If $J\ne0$, then $c\le x(M+\Delta)\le3m^2 x$, hence $u\le m$. The coefficient of $x$ is $N$ or $\lambda\Delta$. With this coefficient, $B=J$, $C=0$, the residual in Lemma~\ref{lem:n2_slope} has modulus at most $4m^2u^2$, so $c<100m^4u^4$.

Suppose $J=0$. For an Euler parent, $e=a+b\pm2r$ by parts 1 and 4 of Lemma~\ref{lem:reg_ext_dio}. Thus $bn(n+1)-am(m+1)=\mp\lambda\Delta r$. Squaring gives
\[
 (am^2-bn^2)(a(m+1)^2-b(n+1)^2)=\Delta^2 .
\]
The integral factors have the same sign and moduli at most $\Delta^2$. Solving for $b$ gives $b\le (m+1)^2\Delta/(2mn+m+n)\le2\Delta<m$. Thus $u\le m$ and $c<8abe\le32m^3$.

Otherwise let $f$ be $d_-$ of the parent. If $e<b$ then $b>4aef\ge12a$, since $ef\ge3$. Yet $bN-aM=-\lambda e\Delta\le b\Delta$, so $2bn^2\le b(N-\Delta)\le aM<3am^2$. Since $m<2n$ this would give $b<6a$. Thus $e>b$, $e=d_+(a,f,b)>4abf$ and $c<8abe<2e^2$. For $\lambda=1$ we have $e\Delta=aM-bN<a(M-N)\le4a(m+1)\Delta$, so $bf\le m$, $u\le b\le m$ and $c<2e^2<32m^2(m+1)^2$.

For $\lambda=-1$ put $X=b/a$. Then, by $e>4abf$, $M>N$ and $1-1/X<\log X$,
\[
 4af\Delta<e\Delta/b=N-M/X<N\log X .
\]
Here $B_b-B_a>(2/5)\log X$ in the notation of Definition~\ref{def:e3_seed}, by differentiating $\operatorname{arsinh}\sqrt{vc}$ with respect to $\log v$ for $a\le v\le b$. Also $\omega_0<X(c-a)/(c-b)<X^2$ by rationalizing both minus signs and using $r\sqrt{c/a}+t>r\sqrt{c/b}+s$. Since $\gamma<c$ by $c>4b$, positivity of the logarithmic form gives
\begin{align*}
 2\Delta\log c>2\Delta B_b&>(2m+1)(B_b-B_a)-\log\omega_0\\
 &>\bigl(0.4(2m+1)-2\bigr)\log X .
\end{align*}
Since $0.4(2m+1)-2>m/4$ for $m\ge3$, this gives $m\log X<8\Delta\log c$, and with $N<2m^2$
\[
 4af\Delta<N\log X<16m\Delta\log c ,
\]
that is, $af<4m\log c$. Thus $\rho(\partial^2Y)^2\le af+1$. Apply Lemma~\ref{lem:n2_slope} once more, now to $(p,q,x,y)=(a,f,b,e)$ with coefficients $(N,\Delta,0)$ and residual $aM$. This gives
\[
 e<100m^4(af+1)^2\le2500m^6(\log c)^2 ,
\]
and $c<2e^2$ finishes the proof.
\end{proof}

\begin{thm}
Let $a<b<c<d$ be an irregular Diophantine quadruple with non-Euler initial triple $Y$. Write $\ell=\log c$, $\Xi=\max(60,\ell)$ and
\[
 P=170000\Xi^{5/2}+2\ell,\qquad M_*=\frac{P}{\log(4ac)},\quad N_*=\frac{P}{\log(4bc)}.
\]
Then $b>4000$, $4ab<c$, $\ell<290$. A representation exists and in every representation
\[
 0<n<m<2n,\qquad n<N_*<M_*<840\,000\,000,\qquad m<M_* .
\]

\label{thm:e3_ncap}
\end{thm}

\begin{proof}
By Lemma~\ref{lem:ht2_lem_irr} we have $b>4000$ and $d>d_+(a,b,c)$. Use Lemma~\ref{lem:two_typ_nor:1} for existence, Theorem~\ref{thm:can_des_tog} and Lemma~\ref{lem:n2_slope} for $c>4ab$, and Lemma~\ref{lem:e3_coinc} for the index inequalities. Put $T,w$ as in Proposition~\ref{prop:e3_height} with $\Xi=\max(60,\ell)$, which is admissible since $c>4ab$. By the same coincidence lemma,
\[
 m\log(4ac),\quad n\log(4bc)< T+2\ell.
\]

We claim $\ell<290w$. For $\ell\ge60$, $m<2+10^9\exp(12(w-1))$ by the definition of $w$. Thus Proposition~\ref{prop:e3_ancestor} implies
\[
 \ell-4\log\ell<\log(10^8)+12\log(10^9+2)+144(w-1)<290w-4\log(290w)
\]
by checking at $w=1$ and comparing derivatives. Use monotonicity on $[60,\infty)$. Now Proposition~\ref{prop:e3_height} gives
\[
 T/\Xi<170000\cdot290^{3/2} w^{7/2}<10^9\exp(12(w-1)).
\]
Consequently $w=1$. The index bounds follow since $170000\max(290^{3/2},60^{5/2}/\log16000)+2<840\,000\,000$.
\end{proof}

\subsection{The height bound} \label{subsec:des_height}

We now have $\log c<290$ and $m<840\,000\,000$, and with Proposition~\ref{prop:e3_ancestor} only finitely many triples remain. The rest of this section sharpens these bounds, and with them the list of triples to be tested. To reach $c<10^{86}$ we use the conic of regular extensions a second time, rounding twice: the first rounding produces an integral identity, and this identity makes the second rounding possible. With it, the case analysis closes and gives $c<10^{86}$ and $m<490\,000\,000$.

\begin{lemma}
Let $a<b<c<d$ be irregular with non-Euler initial triple and a type I representation. Suppose $e<b$ and set $u=\sqrt{ae+1}$. Then
\[
 c\le10^4a u^2n^4\qquad\text{or}\qquad
 \bigl(u<100\ \text{or}\ u^5<n^3\bigr)\ \text{and}\ c<225u^6n^6 .
\]

\label{lem:e3_round}
\end{lemma}

\begin{proof}
Use Theorem~\ref{thm:e3_ncap} and Lemma~\ref{lem:e3_coinc}. Put $\tau=u-\sqrt{u^2-1}$, $x=\lambda n\tau$ and
\[
 J=(bn^2-am^2+\lambda(tn-sm))/c\in4\mathbb Z,\qquad
 G=x^2+x-J .
\]
Assume $c>10^4 a u^2 n^4$. Then $b>c/(8u^2)$ by Theorem~\ref{thm:can_des_tog} and Lemma~\ref{lem:n2_slope}. If $J=0$ we have $(bn^2-am^2)(c+\lambda(tn+sm))=m^2-n^2$, impossible since $b>1250an^4$ and $m<2n$ give $bn^2-am^2>m^2$. By the definition of $J$,
\[
 cG=n^2(\tau^2c-b)+\lambda n(\tau c-t)+am^2+\lambda sm .
\]
The estimates $|b-\tau^2c|<1$, $|t-\tau c|<u$ of Lemma~\ref{lem:n2_slope} with $(p,q,x,y)=(a,e,b,c)$ give
\[
 0<|G|\le(am^2+ms+n^2+nu)/c<3n\sqrt{a/c}<0.03/(un).
\]
Indeed $m<2n$, $s<\sqrt{ac}+1$, and the coefficient $2un^2+\lambda n$ of $\tau$ is nonzero. Since $\tau\le0.54/u$ and $|J|\ge4$ we have $n>2u$, whence $|J|<0.6 n^2/u^2$. The conjugate of $G$ is bounded in modulus by $5u^2 n^2$. Its integer norm gives $c<225a u^4 n^6<225u^6n^6$.

Suppose now $u\ge100$, $n^3\le u^5$. Since $\tau\le0.51/u$, $n\le3u$ would give $|J|\le1.53^2+1.53+0.03/(un)<4$. Hence $n>3u$ and $|J|<0.44n^2/u^2$. Multiply $G$ by $\tau^{-2}$ to bring both powers of $\tau$ close to integers. Indeed, $\tau^{-1}=2u-\tau$ and $\tau^{-2}=4u^2-2-\tau^2$, so $\tau^{-2}G=I-x+J\tau^2$ with the integer
\[
 I=n^2+2\lambda un-(4u^2-2)J .
\]
Hence
\[
 |I-x|=|\tau^{-2}G-J\tau^2|
 <0.12u/n+0.115n^2/u^4<0.24u/n .
\]
Consequently $|I(I+1)-J|\le |I-x|(2|x|+1+|I-x|)+|G|<1$. Thus $J=I(I+1)$, so the first rounding makes $G$ factor as $G=(x-I)(x+I+1)$. The second factor has modulus greater than one since $|x|>1.5$ and $|I-x|<0.08$. Hence $|x-I|\le |G|$, and
\[
 |\lambda n-2uI|\le2u|G|+\tau|I|<1
\]
using $|I|<0.55 n/u$ and $n<u^2$. Substitution of $\lambda n=2uI$ in the definition of $I$ gives $I=2J$, inconsistent with $J=I(I+1)\ne0$.
\end{proof}

\begin{thm}
For every irregular Diophantine quadruple $a<b<c<d$ with non-Euler initial triple,
\[
 c<10^{86},\qquad m<490\,000\,000
\]
in every representation.

\label{thm:e3_c86}
\end{thm}

\begin{proof}
By Theorem~\ref{thm:e3_ncap} take a representation and write $m<840\cdot10^6$, $\ell=\log c<290$. Suppose $c\ge10^{86}$.

In type I Proposition~\ref{prop:e3_ancestor} gives $c\le9bm^2$, $u^2=a\min(b,e)+1\le m^2$. If $e>b$ then $b<m^2$, already impossible. Thus $b>c/(8u^2)$ by Lemma~\ref{lem:n2_slope} and Theorem~\ref{thm:can_des_tog}. We have $\log(4bc)>2\ell-\log(2m^2)>1.78\ell$. Hence Theorem~\ref{thm:e3_ncap} gives $n<480\cdot10^6$. By Lemma~\ref{lem:e3_round},
\[
 c\le \max(10^4m^8,225\cdot100^6 n^6,225n^{48/5})<10^{86}.
\]

In type II put $J=(bN-aM+\lambda e\Delta)/c$ as in Proposition~\ref{prop:e3_ancestor}. By that proposition $J\ne0$ gives $c<100m^8$, an Euler parent with $J=0$ gives $c\le32m^3$, and for a non-Euler parent with $J=0$ we have $e>b$, $e>4abf$, $c<2e^2$. In the latter case $\lambda=1$ gives $b\le m$, $e<4a(m+1)$, again impossible. Thus $\lambda=-1$ and
\[
 e\Delta=bN-aM,\qquad af<4m\ell .
\]
Set $X=b/a$. Since $\Delta\ge1$ and $e\Delta=bN-aM<bN<2bm^2$, we have $e<2bm^2$. With $a\le af<4m\ell$ this gives
\[
 c<2e^2<8X^2a^2m^4<128X^2m^6\ell^2 .
\]
Now $128(840\cdot10^6)^6\cdot290^2<10^{65}<c^{0.76}$, so $X^2>c^{0.24}$ and $X>c^{0.12}$. Also $m\ge20$, since $10^{86}\le c<10^8m^{12}\ell^4$ by Proposition~\ref{prop:e3_ancestor} and $\ell<290$. The logarithm comparison there gives
\[
 2\Delta\ell>((2m+1)\cdot0.4-2)\log X>m\ell/12 .
\]
Put $V=m^2/\Delta<24m$, $K=4af+2$, $S=a+f$ and $g_0=d_-(a,f,b)$. Since $4abf\Delta<e\Delta=bN-aM<bN$, we have $4af\Delta<N<2m^2$. Thus $f\le af<V/2<12m<c^{0.12}<b$. By Lemma~\ref{lem:reg_ext_dio}, $0\le g_0<b/(4af)$, $e=Kb+2S-g_0$ and $eg_0=(b-S)^2-4(af+1)$. Now
\[
 N\ge K\Delta.
\]
Indeed otherwise $2\Delta^2<N<K\Delta$ would imply $\Delta<K/2\le4af$, so $N=(aM+e\Delta)/b>K\Delta-1$, a contradiction. Thus $K<2V$, $a<V/2$, $S\le af+1<V$, $e<2bV$ and $g_0\le2S+aM/\Delta<5aV$. The product identity gives
\[
 b\le2S+eg_0/b+4(af+1)/b<14aV^2 .
\]
Consequently $c<8abe<16ab^2V<392V^8<10^{86}$, the last contradiction. The final index bound follows from Theorem~\ref{thm:e3_ncap}, since $170000\max((86\log10)^{3/2},60^{5/2}/\log16000)+2<490\cdot10^6$.
\end{proof}

\subsection{The three families of targets} \label{subsec:des_targets}

Along a path that keeps the smaller pair the largest member grows geometrically: keeping $\{1,3\}$ gives the largest members $8$, $120$, $1680$, and so on. A cutoff on the height therefore leaves only a few steps above each small root, and in the descent tree the bounds above leave the following list.

\begin{corollary}
Every non-Euler initial triple of an irregular Diophantine quadruple is on the following list, subject throughout to $b>4000$ and $4ab<c<10^{86}$.
\begin{enumerate}
\item From each Euler parent of root $u<2\cdot10^8$ take its three children.
\item From each non-Euler parent of root $u<2\cdot10^8$ take just the two children retaining its largest member. For these children require
\[
 4u^2-3<2(N_*+1)^2
\]
with $N_*$ evaluated on the child as in Theorem~\ref{thm:e3_ncap}.
\item From each triple of root below $10^6$ take its three grandchildren whose last step retains the smaller pair.
\end{enumerate}
All ancestors may be pruned at height $10^{86}$.

\label{cor:e3_prune}
\end{corollary}

\begin{proof}
Use Theorem~\ref{thm:e3_c86} and Theorem~\ref{thm:e3_ncap}. Let $\{a,b,c\}$ be an irregularly extendible non-Euler triple, with parent $\{a,b,e\}$ of root $u$. By Theorem~\ref{thm:can_des_tog} and Lemma~\ref{lem:n2_slope}, $c>4abe$ and $c=d_+(a,b,e)$.

For an Euler parent with smaller pair $p<q$, Lemma~\ref{lem:reg_ext_dio} gives $c=4u(u+p)(u+q)<16u^4$ and $c\ge16u^3-4u$ by $p+q\ge2u$. In this case $u\le m$ by Proposition~\ref{prop:e3_ancestor}. If $\ell=\log c<60$ the lower bound on $c$ suffices. Otherwise $\ell<\log(16(490\cdot10^6)^4)<83$, so $u\le m<2+170000\cdot83^{3/2}<2\cdot10^8$.

Let the parent be non-Euler, with descent partner $f$. First suppose $e>b$, so $e>4abf$. We show the grandparent has root below $10^6$. For $u<10^6$ this follows by monotonicity of roots. For $u\ge10^6$, type I gives $c\le9bm^2$ by Proposition~\ref{prop:e3_ancestor}. In type II with $J\ne0$, its first congruence gives $c\le3bm^2+em$, and $em<c/4$ since $m<490\cdot10^6<u^2-1$ and $c>4(u^2-1)e$. Thus $c<4bm^2$. In either case
\[
 16af(u^2-1)<c/b\le9m^2,
\]
hence the grandparent root is at most $\sqrt{af+1}<10^6$. For $J=0$ the same conclusion follows from $af<bf\le m$ for $\lambda=1$ (since $4abf<e<4a(m+1)$) or $af<4m\ell$ for $\lambda=-1$ in Proposition~\ref{prop:e3_ancestor}.

Now $e<b$ and $b>4aef\ge12a$, and $c=d_+(a,e,b)>(4ae+1)b=(4u^2-3)b$ by part 3 of Lemma~\ref{lem:reg_ext_dio}. In the notation of Lemma~\ref{lem:e3_coinc}, type II has $0<bN-aM+\lambda e\Delta<2b(n+1)^2$ since $\Delta<n$, $M<12n^2$, $N-\Delta\ge2n^2$. In type I the multiple of $4c$ cannot vanish since then $(bn^2-am^2)(c+\lambda(tn+sm))=m^2-n^2$ with first factor greater than $m^2$. Hence $4c\le bn^2+tn$ by $sm<2tn$, implying $n>\sqrt{c/b}$ since $t<2\sqrt{bc}$. Both types give the displayed cut.

If $\ell<60$ then $b>4ae$ gives $b\ge4u^2-3$, hence $c>(4u^2-3)^2$ and $u<2\cdot10^8$. For $\ell\ge60$, $u\le m<490\cdot10^6$ by Proposition~\ref{prop:e3_ancestor}. Thus $\log(4bc)>2\ell-42$ since $c<8u^2b$, giving
\[
 N_*<\frac{170000\ell^{5/2}+2\ell}{2\ell-42}<2.66\cdot10^8
\]
by monotonicity for $60\le\ell\le86\log10$. The cut gives $u<2\cdot10^8$. Finally, the largest member increases strictly at every child step by Lemma~\ref{lem:reg_ext_dio}, so pruning at $10^{86}$ loses no required ancestor. This proves coverage.
\end{proof}

\section{Euler triples and close units} \label{sec:close}

In this section and the next, $\{a,b,c\}$ is an Euler triple. Our result for these triples is Theorem~\ref{thm:e3_euler}, proved at the end of Section~\ref{sec:moments}. It combines Proposition~\ref{prop:e3_ratio}, proved in this section, with Proposition~\ref{prop:e3_moment}, proved in the next, through the comparison of the two measures $q=\sqrt{b/a}$ and $\mathcal R=c^2/(cr-1)$ of the imbalance of the triple (Lemma~\ref{lem:e3_balance}).

\subsection{The two logarithmic forms} \label{subsec:close_forms}

In this section and the next we use the following notation.

\begin{definition}
Let $\{a,b,c\}$ be an Euler triple with units $\alpha,\beta,\gamma$ (Definition~\ref{def:eul_tri_its}). For $\lambda\in\{-1,1\}$ put
\[
D_\lambda=\frac{\sqrt{bc}+\sqrt{ac}}{\sqrt{bc}+\lambda\sqrt{ab}},\qquad
E_\lambda=\frac{\sqrt{bc}+\lambda\sqrt{ab}}{\sqrt{ac}+\lambda\sqrt{ab}},\qquad
\kappa_\lambda=\frac{2c(b-a)}{b(\sqrt c+\lambda\sqrt a)^2}.
\]
The \textbf{linear forms} of an index system $(\lambda,l,m,n)$ (Definition~\ref{def:e3_indices}) of an extension of $\{a,b,c\}$ are
\[
\Lambda_x=2l\log\alpha-2m\log\beta+\log D_\lambda,\qquad
\Lambda_z=2m\log\beta-2n\log\gamma+\log E_\lambda,
\]
and the \textbf{gap ratios} of $\{a,b,c\}$ are
\[
R_x=\sqrt{\frac ba}\,\log\alpha,\qquad R_z=\frac{\sqrt{ac}}{b-a}\,\log\beta .
\]
\label{def:e3_logs}
\end{definition}

Let $\{a,b,c\}$ be an Euler triple with roots $r,s,t$ and units $\alpha,\beta$, let $d$ be an irregular extension of it, let $x,y,z$ be the positive integers with $ad+1=x^2$, $bd+1=y^2$, $cd+1=z^2$, and let $(\lambda,l,m,n)$ be an index system of $d$, with $D=D_\lambda$ and $\Lambda=\Lambda_x$ as above. Put
\[
g=l-m,\qquad q=\sqrt{b/a},\qquad u=\frac sc,\qquad \mathcal R=\frac1{u(1-u)},
\]
\[
\xi=\log\alpha,\qquad \delta=\log\frac\beta\alpha,\qquad C=\log c,\qquad T_*=\log\sqrt d .
\]
All logarithms are natural.

The two measures of imbalance are related as follows.

\begin{lemma}
Let $\{a,b,c\}$ be an Euler triple with roots $r,s,t$, and let $q=\sqrt{b/a}$, $u=s/c$, $\mathcal R=1/(u(1-u))$. Then $s+t=c$, $st=cr-1$, $0<u<\frac12$,
\[
\mathcal R=\frac{c^2}{cr-1}\ge4,\qquad \mathcal R<\frac{q+2+1/q}{1-1/(cr)} .
\]
If moreover $q<800$ and $cr\ge10^3$, then $\mathcal R<803$.
\label{lem:e3_balance}
\end{lemma}

\begin{proof}
By definition, $s+t=a+b+2r=c$ and $st=ab+r(a+b)+r^2=(r^2-1)+r(a+b)+r^2=r(a+b+2r)-1=cr-1$. Hence $1-u=t/c$ and $u(1-u)=st/c^2=(cr-1)/c^2$, which gives the formula for $\mathcal R$. Since $a<b$ we have $s<t$, so $0<u<\frac12$, and $u(1-u)\le\frac14$ gives $\mathcal R\ge4$. As $r=\sqrt{ab+1}>\sqrt{ab}$,
\[
\frac{c^2}{cr}=\frac cr=\frac{a+b}{r}+2<\frac{a+b}{\sqrt{ab}}+2=q+\frac1q+2,
\]
and $\mathcal R=(c/r)/(1-1/(cr))$, which is the second inequality. If $q<800$, then $q+1/q<800+1/800$ because $q>1$ and $t\mapsto t+1/t$ increases on $t>1$; with $cr\ge10^3$,
\[
\mathcal R<\frac{802.00125}{1-10^{-3}}<802.81<803 .
\]
\end{proof}

The next lemma collects the Pell input of the two determinants: the ordering of the indices and the growth bound $32m^5>c\log c$ for $c\ge10^7$ of He and Togb\'e (Lemma~\ref{lem:e3_ht}), an even gap $g=l-m\ge2$, the sizes of $\delta$ and $\log D$, and the small linear form $\Lambda$.

\begin{lemma}

For every irregular Euler extension and any index system, $n\le m<l<2n$ and
\[
 g=l-m\in 2\mathbb Z_{>0},\quad l\xi<m\log\beta,\quad m>qg\xi,\quad
 \sqrt{a/c}<\delta<1/q,\quad 0<\log D<2/q .
\]
Moreover
\[
 2x=(1+\lambda\sqrt{a/c})\beta^{2m}+(1-\lambda\sqrt{a/c})\beta^{-2m},\qquad
 0<\Lambda=2g\xi+\log D-2m\delta<3\beta^{-4m}<4.01e^{-4m\xi}.
\]
For $c\ge10^7$ we have $32m^5>c\log c$.
\label{lem:e3_pell}
\end{lemma}

\begin{proof}
Choose the indices of \cite[Lemmas~5.1--5.2 and Proposition~5.3]{locbib:HeTogbe2026Finite}. They give the stated ordering and growth. To see the parity, a coordinate $U_i$ of a Pell orbit for $P,Q$ sampled at even powers satisfies
\[
 U_{i+1}-2U_i+U_{i-1}=4PQ\,U_i
\]
by the trace of the squared unit. Thus $U_i\equiv U_0+i(U_1-U_0)\pmod{4PQ}$. Multiplying out the first squared powers, we obtain
\[
\begin{aligned}
 x&\equiv1+2a(b+r)l\equiv1+2a(c+\lambda s)m &&\pmod{4a},\\
 y&\equiv1+2b(a+r)l\equiv1+2b(c+\lambda t)n &&\pmod{4b},\\
 z&\equiv\lambda+2c(\lambda a+s)m\equiv\lambda+2c(\lambda b+t)n &&\pmod{4c}.
\end{aligned}
\]
In particular $z\bmod 2c$ determines the sign and then each unit power fixes its index, so these assertions hold for any index system. Subtract and divide the congruences by $2a,2b,2c$ respectively. Using $s=a+r$, $t=b+r$, $c=a+b+2r$ gives
\[
 (b+r)(l-m)\equiv(a+r)(l-n)\equiv r(m-n)\equiv0\pmod2.
\]
If $b+r$ is even then $b,r$ are both odd by $r^2=ab+1$, so $a$ is even. Thus either the first or the last two congruences give $2\mid g$.

Integrating $(u^2-1)^{-1/2}$ from $r$ to $r+a$ gives the bounds on $\delta$. By Lemma~\ref{lem:e3_id}, $\sqrt c>\sqrt a+\sqrt b$, so
\[
 1<D=\frac{1+\sqrt{a/b}}{1+\lambda\sqrt{a/c}}<(1+1/q)^2 .
\]
Write $p=1+\sqrt{a/b}$, $h=1+\lambda\sqrt{a/c}$, $U_a=\alpha^{2l}$, $U_b=\beta^{2m}$. The first two representations and their conjugates give
\[
 2x=pU_a+(2-p)/U_a=hU_b+(2-h)/U_b .
\]
Since $U_a,U_b>4$ and $h>1/2$, the larger roots are
$pU_a=x+\sqrt{x^2-1+a/b}$ and $hU_b=x+\sqrt{x^2-1+a/c}$.
Hence $0<pU_a-hU_b<(2-h)/U_b$ and $0<\log(pU_a/(hU_b))<3/U_b^2$. This logarithm is $\Lambda$.
\end{proof}

\subsection{Balancing the exponents and choosing the grid} \label{subsec:close_grid}

In the rest of this section we prove that an Euler triple with $c\ge10^{12}$ and an irregular extension satisfies $q<800$. Let $d$ be an irregular extension, and suppose that $q\ge800$. By Lemma~\ref{lem:e3_pell}, $0<\Lambda<4.01e^{-4m\xi}$ with $m>qg\xi$. Put $\eta=\beta/\alpha$, $\zeta=(\alpha\beta)^gD$ and $B_0=2m+g$; then $\log\zeta=B_0\log\eta+\Lambda$ (Lemma~\ref{lem:e3_heights}). So $\eta^i\zeta^j$ differs from $\eta^{i+B_0j}$ only by the factor $e^{j\Lambda}$, which is extremely close to $1$, and the interpolation matrix evaluates the functions $\binom vh Y^l$ at the points $(v,Y)=(i+B_0j,\eta^i\zeta^j)$ of a grid.

The choice of $\zeta$ balances the exponents. Multiplying $\alpha^{2g}D$ by a power $\eta^j$ changes the near-relation only by shifting $B_0$, and the unit part $\alpha^{2g-j}\beta^j$ has height $\frac12\max\{|2g-j|\xi,|j|(\xi+\delta)\}$, as $\alpha$ and $\beta$ can be inverted independently. Taking $j=g$ nearly halves the height, from $g\xi$ to $g(\xi+\delta)/2$. No upper bound for $q$ is needed: the contribution of $\zeta$ to the product formula is controlled by $(8\mathrm h(\zeta)-\log\zeta)/(qg\xi)$, which is bounded uniformly for $q\ge800$ (Lemma~\ref{lem:e3_heights}). The rows come in fourteen blocks, one for each power $Y^l$, $0\le l\le13$. Their weights are smaller on the outer blocks, where $|d_l|$ is largest; this lowers the sum in item 2 of Lemma~\ref{lem:e3_budget}, at the price of a larger $\sum_lw_l^2$ in item 3.

\begin{definition}
Let $d$ be an irregular extension of an Euler triple $\{a,b,c\}$ with $c\ge10^{12}$ and $q\ge800$, with index system $(\lambda,l,m,n)$. Put $\eta=\beta/\alpha$, $\zeta=(\alpha\beta)^gD$, $B_0=2m+g$, $L=14$,
\[
R=\Bigl\lceil\frac{qg\xi}4\Bigr\rceil,\qquad S=\lfloor7\xi\rfloor,\qquad K=10\Bigl\lfloor\frac{(R-13)S}{140}\Bigr\rfloor,\qquad N=14K,\qquad V=R-1+B_0(S-1),
\]
the \textbf{block weights} $w_0,\dots,w_{13}$ with $w_{13-l}=w_l$ and $10(w_0,\dots,w_6)=(2,5,8,11,13,15,16)$, the \textbf{block sizes} $K_l=Kw_l$, and $d_l=l-\frac{13}2$ ($0\le l\le13$). The \textbf{interpolation matrix} is the $N\times RS$ matrix (there are $\sum_lK_l=14K=N$ rows, as $\sum_lw_l=14$) with rows indexed by the pairs $(l,h)$, $0\le l<14$, $0\le h<K_l$, columns indexed by the pairs $(i,j)$, $0\le i<R$, $0\le j<S$, and entries
\[
\binom{i+B_0j}{h}\,(\eta^i\zeta^j)^l .
\]
The \textbf{grid parameter} of the column $(i,j)$ is $v=i+B_0j\in[0,V]$. The row index $l$ is local to the matrix (it does not denote the component $l$ of the index system), and so are $w_l,K_l,d_l$.
\label{def:e3_interp}
\end{definition}

\begin{definition}
For a nonzero algebraic number $\eta$ of degree $\mathcal D=[\mathbb Q(\eta):\mathbb Q]$, let $a_\eta\prod_{j=1}^{\mathcal D}(X-\eta^{(j)})$, with $a_\eta>0$, be its primitive irreducible polynomial over $\mathbb Z$. Its \textbf{absolute logarithmic height} is
\[
\mathrm h(\eta)=\frac1{\mathcal D}\Bigl(\log a_\eta+\sum_{j=1}^{\mathcal D}\log\max\bigl\{1,|\eta^{(j)}|\bigr\}\Bigr).
\]
\label{def:abs_log_hei:2}
\end{definition}

\begin{lemma}
Let $d$ be an irregular extension of an Euler triple $\{a,b,c\}$ with $c\ge10^{12}$ and $q\ge800$, and put
\[
\eta=\frac\beta\alpha,\qquad \zeta=(\alpha\beta)^gD,\qquad B_0=2m+g .
\]
Then:
\begin{enumerate}
\item $\log\zeta=B_0\log\eta+\Lambda$, and $\eta,\zeta>1$;
\item $\xi>13.8$, $\sqrt{q/800}\,\xi>21.6$;
\item $2qg\xi<B_0<2(q+1.1)g\xi$;
\item $\eta$ and $\zeta$ lie in the real biquadratic field $\mathcal K=\mathbb Q(\sqrt{ab},\sqrt{ac})$, and
\[
8\mathrm h(\eta)-\log\eta<4.001\,\xi,\qquad 8\mathrm h(\zeta)-\log\zeta<7.121\,qg\xi/800 .
\]
\item For $A,B\in\mathcal K^\times$,
\[
 4\mathrm h(A/B)=\sum_v n_v\log^+|A/B|_v
 =\sum_v n_v\log\max\{|A|_v,|B|_v\},
\]
where $v$ runs over all places of $\mathcal K$, $|\cdot|_v$ extends the usual or the $p$-adic absolute value of $\mathbb Q$ and $n_v$ is the local degree.
\end{enumerate}
\label{lem:e3_heights}
\end{lemma}

\begin{proof}
By Lemma~\ref{lem:e3_pell}, $g\ge2$ and $\log\zeta-B_0\log\eta=2g\xi+\log D-2m\delta=\Lambda>0$, with $\log\eta=\delta>0$. Put $t_0=q/800\ge1$. Since $ab\ge800^2$,
\[
 \frac c\alpha<\frac{q+1/q}2+\sqrt{1+1/(ab)}<402t_0,\qquad
 C<\xi+6+\log t_0\le\sqrt{t_0}\,\xi+6.
\]
Indeed $\xi>13.8$ by $\alpha>\sqrt c$ in Lemma~\ref{lem:e3_id}, and $\log t_0\le2(\sqrt{t_0}-1)$. Thus $\sqrt{t_0}\xi>C-6>21.6$. In particular
\[
 q\xi>800\cdot21.6,\qquad \frac{C}{q\xi}<\frac{1+6/21.6}{800}<\frac{1.28}{800}.
\]
It is the quotient $C/(q\xi)$ that enters the determinant.

We have $m>qg\xi$, whereas $\Lambda>0$ gives $m\delta<g\xi+1/q$. Since $\delta>\sqrt{a/c}$ and $c/a=(q+1)^2+2/(a\alpha)<(q+1.01)^2$,
\[
 2qg\xi<B_0<2(q+1.01)g\xi+2+2.02/q+g<2(q+1.1)g\xi,
\]
using $0.18g\xi>2.48g>g+2+2.02/q$.

The nonsquares $ab,ac,bc$ are each one less than a square, and their square classes give the real biquadratic field $\mathcal K$. To prove item 5, let $\theta=A/B$ have degree $\mathcal D$. Its primitive minimal polynomial with positive leading coefficient $a_\theta$ has $p$-adic Gauss norm one. By multiplicativity the product of $\max(1,|\theta^{(i)}|_p)$ over its roots is $|a_\theta|_p^{-1}$. Thus the finite places contribute $(4/\mathcal D)\log a_\theta$, and the infinite places count each conjugate $4/\mathcal D$ times. The second equality follows by adding $\sum_v n_v\log|B|_v=0$.

The four embeddings of $\mathcal K$ independently invert $\alpha,\beta$, both units. Hence $\mathrm h(\eta)=\mathrm h(\alpha\beta)=(\xi+\delta)/2$. The integral homogeneous coordinates $(\sqrt{bc}+\sqrt{ac}:\sqrt{bc}+\lambda\sqrt{ab})$ of $D$ in this field have modulus below $c$ at every infinite place by Lemma~\ref{lem:e3_id}, and at most one at finite places. Thus $\mathrm h(D)< C$ by the projective height formula. As $3\delta<3/800<0.001\xi$,
\[
\begin{aligned}
8\mathrm h(\eta)-\log\eta&=4\xi+3\delta<4.001\xi,\\
8\mathrm h(\zeta)-\log\zeta&\le 4g(\xi+\delta)+8\mathrm h(D)-g(2\xi+\delta)-\log D\\
&<2.001g\xi+8C<7.121qg\xi/800 .
\end{aligned}
\]
Indeed $8C\le4gC<5.12qg\xi/800$ since $g\ge2$, and $2.001g\xi\le2.001qg\xi/800$ since $q\ge800$.
\end{proof}

\begin{lemma}
Let $d$ be an irregular extension of an Euler triple $\{a,b,c\}$ with $c\ge10^{12}$ and $q\ge800$, with the parameters of its interpolation matrix. Then $\sum_lK_l=N$, each $K_l$ is an integer, $R\ge qg\xi/4$, $S>6.927\xi$, $R<B_0$, $(R-13)S\ge N$, and
\[
N>10^6,\qquad \frac{RS}N<1.0018,\qquad \frac VK<112.5,\qquad 7S\Lambda<e^{-2.28N}.
\]
\label{lem:e3_grid}
\end{lemma}

\begin{proof}
The weights sum to $14$ and $10\mid K$, which proves the assertions on block sizes. Put $t_0=q/800\ge1$. By Lemma~\ref{lem:e3_heights}, $\sqrt{t_0}\,\xi>21.6$. Thus $q\xi=800t_0\xi>800\cdot21.6$ and $q\xi^2=800(\sqrt{t_0}\,\xi)^2>800\cdot21.6^2$. Using also Lemma~\ref{lem:e3_pell},
\[
 R\ge qg\xi/4>8640,\quad R<2qg\xi<B_0,\quad
 S>7\xi-1>6.927\xi,\quad S\ge96 .
\]
Thus $RS>6.927\cdot400\cdot21.6^2$ by the bound on $q\xi^2$. By construction
\[
 (R-13)S-140<N\le (R-13)S<1.75qg\xi^2,
 \quad \frac{RS}N<\left(1-\frac{13}{8640}-\frac{140}{8640\cdot96}\right)^{-1}<1.0018.
\]
These give $N>10^6$. Since $V<B_0S$,
\[
 V/K<14\cdot1.0018\cdot8(1+1.1/800)<112.5 .
\]
Finally $\log(4.01\cdot49\xi)<0.01qg\xi^2$ for $\xi>13.8$, $qg\ge1600$ by comparison at $13.8$ and differentiation. Hence
\[
 \log(7S\Lambda)<\log(4.01\cdot49\xi)-4qg\xi^2<-3.99qg\xi^2<-2.28N .
\]
\end{proof}

\begin{lemma}
Let $d$ be an irregular extension of an Euler triple $\{a,b,c\}$ with $c\ge10^{12}$ and $q\ge800$. Then its interpolation matrix has rank $N$.
\label{lem:e3_rank}
\end{lemma}

\begin{proof}
This is a zero estimate: a dependence among the rows would give a nonzero polynomial of degree less than $N$ that vanishes at the $(R-13)S\ge N$ distinct grid parameters $i+B_0j$ with $i<R-13$.

By Lemma~\ref{lem:e3_grid}, $N\le(R-13)S\le RS$, $R<B_0$ and $\sum_lK_l=N$; by Lemma~\ref{lem:e3_heights}, $\eta,\zeta>1$. Suppose the rows are linearly dependent over $\mathbb C$. Then there are polynomials $P_l\in\mathbb C[v]$ of degree less than $K_l$ (combinations of $\binom vh$, $h<K_l$), not all zero, such that
\[
\sum_{l\in I}P_l(v)\,Y^l=0\qquad\text{at }(v,Y)=(i+B_0j,\ \eta^i\zeta^j)\text{ for all }0\le i<R,\ 0\le j<S,
\]
where $I=\{l:P_l\ne0\}\ne\emptyset$. Let $0\le i<R-13$, $0\le j<S$, $v=i+B_0j$, $Y=\eta^i\zeta^j$. For $0\le\tau<|I|\le14$ the column $(i+\tau,j)$ lies in the grid and has parameters $(v+\tau,\eta^\tau Y)$, so
\[
\sum_{l\in I}\eta^{\tau l}P_l(v+\tau)\,Y^l=0\qquad(0\le\tau<|I|).
\]
The nonzero vector $(Y^l)_{l\in I}$ lies in the kernel of the square matrix $(\eta^{\tau l}P_l(v+\tau))_{\tau,l}$, so the polynomial $Q(v)=\det(\eta^{\tau l}P_l(v+\tau))_{0\le\tau<|I|,\,l\in I}$ vanishes at $v=i+B_0j$. Each term of the Leibniz expansion of $Q$ has degree at most $\sum_{l\in I}\deg P_l<N$, and the coefficient of $v^{\sum\deg P_l}$ is
\[
\det(\eta^{\tau l})_{\tau,l}\prod_{l\in I}\operatorname{lc}(P_l)\ne0,
\]
a Vandermonde determinant in the distinct numbers $\eta^l$, $l\in I$, times nonzero leading coefficients. So $Q\ne0$ and $\deg Q<N$. But $Q$ vanishes at the numbers $i+B_0j$, $0\le i<R-13$, $0\le j<S$, which are pairwise distinct because $0\le i<R<B_0$; there are $(R-13)S\ge N$ of them. This contradiction shows that the $N$ rows are independent.
\end{proof}

\subsection{Approximation in two degrees} \label{subsec:close_degrees}

At the inclusion $\mathcal K\subset\mathbb R$ the entries are expanded in Chebyshev polynomials on the Bernstein ellipse with parameter $e^4$, following \cite{bib:lombardo2026a}, and in powers of $\Lambda$. A term of the resulting expansion of the determinant vanishes unless its rows carry pairwise distinct pairs $(p,b)$ of degrees, and the pair $(p,b)$ saves $\omega(p,b)=4p+2.28Nb$. The terms linear in $\Lambda$ are essential. Bounding $e^{j\Lambda}-1$ only by its size would cap the saving of a row at $2.28N$, and $N$ rows would save at most $(2.28-2.28^2/8)N^2+O(N)=1.6302N^2+O(N)$, less than the $1.8140N^2$ collected in Lemma~\ref{lem:e3_budget}. Counting the two levels $b=0,1$ to leading order gives the cutoff $3.14N$, since $3.14/4+(3.14-2.28)/4=1$. The next level starts at $4.56N$. The $N$ cheapest pairs save at least $1.8151N^2-4N$ (Lemma~\ref{lem:n1_count}).

\begin{lemma}
Let $N\ge1$, $M=3.14N$ and $\omega(p,b)=4p+2.28Nb$ for integers $p,b\ge0$. Then
\[
\sum_{p,b\ge0}\bigl(M-\omega(p,b)\bigr)_+\le\frac{3.14^2+0.86^2}8N^2+4N,
\]
and every set of $N$ distinct pairs $(p_\nu,b_\nu)$ satisfies $\sum_\nu\min\bigl(\omega(p_\nu,b_\nu),M\bigr)\ge1.8151N^2-4N$.
\label{lem:n1_count}
\end{lemma}

\begin{proof}
For $b\ge2$, $\omega(p,b)\ge4.56N>M$, so only $b=0,1$ contribute. For $M'>0$, the terms of $\sum_{p\ge0}(M'-4p)_+$ decrease in $p$, so the sum is at most its first term plus the integral: $M'+\int_0^{M'/4}(M'-4x)\,\mathrm dx=M'+M'^2/8$. With $M'=3.14N$ for $b=0$ and $M'=0.86N$ for $b=1$,
\[
\sum_{p,b}(M-\omega)_+\le\frac{(3.14^2+0.86^2)N^2}8+(3.14+0.86)N .
\]
For distinct pairs, $\min(\omega,M)=M-(M-\omega)_+$ and $\sum_\nu(M-\omega(p_\nu,b_\nu))_+\le\sum_{p,b}(M-\omega)_+$, so
\[
\sum_\nu\min(\omega,M)\ge3.14N^2-\frac{9.8596+0.7396}8N^2-4N=1.8151N^2-4N .
\]
The cutoff $3.14N$ comes from counting the pairs below it. The levels $b=0,1$ contribute $M/4$ and $(M-2.28N)/4$, respectively, each rounded up. Before rounding these counts add to $N$ precisely when $M=3.14N$.
\end{proof}

\begin{lemma}
Let $d$ be an irregular extension of an Euler triple $\{a,b,c\}$ with $c\ge10^{12}$ and $q\ge800$. Let $\Delta$ be the determinant of the submatrix of its interpolation matrix formed by a set $J$ of $N$ columns, and suppose $\Delta\ne0$. Put $H=\cosh4$,
\[
B=\sum_{l=0}^{13}\sum_{h<K_l}\log\frac{(V/4)^h}{h!},\qquad f_l=\max_{0\le t\le1}\Bigl(\frac{112.5\,H|d_l|\,t}{2\cdot14\cdot800}-0.24t^2+0.12\Bigr).
\]
Then
\[
\begin{aligned}
\log|\Delta|-\frac{13}2\sum_{(i,j)\in J}\log(\eta^i\zeta^j)\le{}&-1.8151N^2+B+4\sum_{l,\,h<K_l}h+\frac{N^2}{14}\sum_lw_lf_l\\
&+\frac{0.12N^2}{H^2}+\log N!+2N\log2+N\log(5N)+4N .
\end{aligned}
\]
\label{lem:e3_chosen}
\end{lemma}

\begin{proof}
We rescale rows and columns and change the basis within each block, so that the entries become analytic functions of $y=2v/V-1$ and of $j/S$, expand them in Chebyshev polynomials of $y$ and powers of $j/S$, and expand the determinant multilinearly; only the terms that assign distinct pairs of indices to distinct rows survive, and Lemma~\ref{lem:n1_count} bounds their cost.

By Lemma~\ref{lem:e3_heights}, $\eta,\zeta>1$ and $\log\zeta=B_0\log\eta+\Lambda$; by Lemma~\ref{lem:e3_pell}, $\log\eta=\delta<1/q\le1/800$ and $\Lambda>0$; by Lemma~\ref{lem:e3_grid}, $V/K<112.5$ and $7S\Lambda<e^{-2.28N}$.

\emph{Normalisation.} For a column $(i,j)$ with parameter $v=i+B_0j$ put $y=2v/V-1\in[-1,1]$. Dividing column $(i,j)$ by $(\eta^i\zeta^j)^{13/2}$ turns the entry of row $(l,h)$ into $\binom vh(\eta^i\zeta^j)^{d_l}$, and
\[
(\eta^i\zeta^j)^{d_l}=e^{d_l(v\delta+j\Lambda)}=e^{d_l\delta V/2}\,e^{d_l\delta Vy/2}\,e^{d_lj\Lambda}.
\]
Divide row $(l,h)$ by $e^{d_l\delta V/2}$; the product of these factors over all rows is $\exp\bigl(\frac{\delta V}2K\sum_lw_ld_l\bigr)=1$, since $w_{13-l}=w_l$ and $d_{13-l}=-d_l$. Within block $l$, replace the row $\binom vh$ by $a_hT_h(y)$, where $T_h$ is the Chebyshev polynomial, $a_0=1$ and $a_h=2(V/4)^h/h!$ for $h>0$. The row $h=0$ is unchanged ($a_0T_0=1=\binom v0$). For $h>0$, as a polynomial in $v$, $a_hT_h(2v/V-1)$ has degree $h$ and leading coefficient $a_h2^{h-1}(2/V)^h=1/h!$, the leading coefficient of $\binom vh$; so the replacement is a unitriangular change of rows within the block and leaves the determinant unchanged. Finally multiply column $(i,j)$ by $e^{-0.12Ny^2/H^2}\ge e^{-0.12N/H^2}$. Call $\Delta'$ the resulting determinant; then
\[
\log|\Delta|-\frac{13}2\sum_J\log(\eta^i\zeta^j)\le\log|\Delta'|+\frac{0.12N^2}{H^2},
\]
and the entry of $\Delta'$ in row $(l,h)$ and column $(i,j)$ is $\varphi_{l,h}(y,j)=\psi_{l,h}(y)\,e^{d_lj\Lambda}$ with $\psi_{l,h}(y)=a_hT_h(y)\exp\bigl(d_l\delta Vy/2-0.12Ny^2/H^2\bigr)$.

\emph{Coefficients.} Let $E=\{(z+z^{-1})/2:|z|=e^4\}$, a Bernstein ellipse. The entire function $\psi_{l,h}$ has the Chebyshev expansion $\sum_p\psi_pT_p(y)$ with $|\psi_p|\le2e^{-4p}\max_E|\psi_{l,h}|$: expand $\psi_{l,h}((z+z^{-1})/2)=\sum_{p\in\mathbb Z}c_pz^p$ on $0<|z|<\infty$; symmetry gives $c_{-p}=c_p$, Cauchy's inequality on $|z|=e^4$ gives $|c_p|\le e^{-4p}\max_E|\psi_{l,h}|$, and $\psi_p=2c_p$ for $p>0$, $\psi_0=c_0$. On $E$, with $z=e^{4+i\theta}$ and $v_\theta=|\cos\theta|$: $|T_h(y)|\le e^{4h}$, $|\operatorname{Re}y|=Hv_\theta$, and $\operatorname{Re}(y^2)=(2H^2-1)\cos^2\theta-H^2+1\ge H^2(2v_\theta^2-1)$. Since $\delta V/2\le V/(2q)<112.5K/1600=112.5N/(2\cdot14\cdot800)$,
\[
\operatorname{Re}\Bigl(\frac{d_l\delta Vy}2-\frac{0.12Ny^2}{H^2}\Bigr)\le N\Bigl(\frac{112.5H|d_l|v_\theta}{2\cdot14\cdot800}-0.24v_\theta^2+0.12\Bigr)\le Nf_l .
\]
So $|\psi_p|\le2a_he^{4h+Nf_l}e^{-4p}$. Also $e^{d_lj\Lambda}=\sum_{b\ge0}\frac{(d_lS\Lambda)^b}{b!}(j/S)^b$ with $|d_lS\Lambda|<7S\Lambda<e^{-2.28N}$. Hence
\[
\varphi_{l,h}(y,j)=\sum_{p,b\ge0}\mu_{l,h,p,b}\,T_p(y)\Bigl(\frac jS\Bigr)^b,\qquad|\mu_{l,h,p,b}|\le\frac{2a_he^{4h+Nf_l}}{b!}e^{-\omega(p,b)},\quad \omega(p,b)=4p+2.28Nb,
\]
with absolute convergence at every column.

\emph{Surviving terms.} By multilinearity in the rows, $\Delta'$ is the sum, over maps $\sigma$ assigning a pair $\sigma(\varrho)=(p,b)$ to each row $\varrho$, of $\prod_\varrho\mu_{\varrho,\sigma(\varrho)}$ times $\det\bigl(T_{p}(y_\kappa)(j_\kappa/S)^{b}\bigr)$, rows $\varrho$ with $(p,b)=\sigma(\varrho)$, columns $\kappa\in J$. If $\sigma$ is not injective, two rows of this determinant coincide and it vanishes. Its entries have absolute value at most $1$, so it is at most $N!$. For injective $\sigma$, write $e^{-\omega}=e^{-\min(\omega,M)}e^{-(\omega-M)_+}$ with $M=3.14N$; by Lemma~\ref{lem:n1_count}, $\sum_\varrho\min(\omega(\sigma(\varrho)),M)\ge1.8151N^2-4N$. Dropping injectivity in the remaining sum,
\[
|\Delta'|\le N!\,e^{-1.8151N^2+4N}\prod_{(l,h)}\Bigl(2a_he^{4h+Nf_l}\sum_{p,b}\frac{e^{-(\omega(p,b)-M)_+}}{b!}\Bigr).
\]
For each $b$ at most $N$ values $p<N$ contribute at most $1$ each, and for $p\ge N$ one has $\omega-M\ge4p-3.14N\ge0.86N+4(p-N)$, so the inner sum is at most $e\bigl(N+\sum_{k\ge0}e^{-0.86N-4k}\bigr)<5N$. Finally $\sum_{(l,h)}\log a_h\le B+N\log2$ and $\sum_{(l,h)}Nf_l=NK\sum_lw_lf_l=\frac{N^2}{14}\sum_lw_lf_l$. Collecting terms gives the statement.
\end{proof}

\subsection{The product formula} \label{subsec:close_product}

At the other places the entries are controlled by the heights of $\eta$ and $\zeta$ (Lemma~\ref{lem:e3_other}), and Lemma~\ref{lem:e3_budget} collects the constants. The proposition then follows from the product formula, applied to a nonzero maximal minor of the interpolation matrix.

\begin{lemma}
Let $d$ be an irregular extension of an Euler triple $\{a,b,c\}$ with $c\ge10^{12}$ and $q\ge800$, let $\mathcal K=\mathbb Q(\sqrt{ab},\sqrt{ac})\subset\mathbb R$, and let $\Delta\ne0$ be the determinant of the submatrix of the interpolation matrix formed by a set $J$ of $N$ columns. For each place $v$ of $\mathcal K$ other than the inclusion $\mathcal K\subset\mathbb R$, let $|\cdot|_v$ extend the usual or the $p$-adic absolute value of $\mathbb Q$ and $n_v$ be its local degree. With $B=\sum_{l}\sum_{h<K_l}\log\bigl((V/4)^h/h!\bigr)$,
\[
\begin{aligned}
&\sum_{v}n_v\Bigl(\log|\Delta|_v-\frac{13}2\sum_{(i,j)\in J}\log|\eta^i\zeta^j|_v\Bigr)\\
&\quad\le0.06291\,NL\sqrt{RS/N}\,\bigl(R\,(8\mathrm h(\eta)-\log\eta)+S\,(8\mathrm h(\zeta)-\log\zeta)\bigr)\\
&\qquad+3\bigl(B+N\log(2N)\bigr),
\end{aligned}
\]
the sum running over those places.
\label{lem:e3_other}
\end{lemma}

\begin{proof}
At each of these places we bound the terms of the Leibniz expansion through the exponents of $\eta$ and $\zeta$ that they carry; summed over the places, these exponents are priced by the heights of $\eta$ and $\zeta$.

By Lemma~\ref{lem:e3_heights}, $\eta,\zeta\in\mathcal K$, a real biquadratic field, hence totally real, so there are three real places besides the inclusion, and $\eta,\zeta>1$. Write $U_{ij}=\eta^i\zeta^j$; at each place $v$ we bound the positive real number $|\Delta|_v\prod_{(i,j)\in J}|U_{ij}|_v^{-13/2}$.

\emph{Exponents.} A term of the Leibniz expansion of $\Delta$ matches the rows $(l_\varrho,h_\varrho)$ bijectively to the columns $(i_\varrho,j_\varrho)\in J$. Multiplied by $\prod_J|U_{ij}|_v^{-13/2}$, the absolute value of its part coming from the powers of $U_{ij}$ is exactly $\prod_\varrho|U_{i_\varrho j_\varrho}|_v^{d_{l_\varrho}}=|\eta|_v^{e_1}|\zeta|_v^{e_2}$, with $e_1=\sum_\varrho d_{l_\varrho}i_\varrho$ and $e_2=\sum_\varrho d_{l_\varrho}j_\varrho$. Since $\sum_\varrho d_{l_\varrho}=K\sum_lw_ld_l=0$, $e_1=\sum_\varrho d_{l_\varrho}(i_\varrho-\frac{R-1}2)$, and by Cauchy--Schwarz, the columns being distinct,
\[
\begin{aligned}
|e_1|&\le\Bigl(K\sum_lw_ld_l^2\Bigr)^{1/2}\Bigl(S\sum_{i<R}\bigl(i-\tfrac{R-1}2\bigr)^2\Bigr)^{1/2}\le\Bigl(\frac{N}{14}\sum_lw_ld_l^2\cdot\frac{RS\,R^2}{12}\Bigr)^{1/2}\\
&=NLR\sqrt{\frac{RS}N}\Bigl(\frac{\sum_lw_ld_l^2}{12L^3}\Bigr)^{1/2}<0.06291\,NLR\sqrt{\frac{RS}N},
\end{aligned}
\]
because $\sum_lw_ld_l^2=130.3$ and $130.3/(12\cdot14^3)<0.06291^2$. Likewise $|e_2|<0.06291\,NLS\sqrt{RS/N}$. These bounds hold for every matching.

\emph{Finite places.} The binomial coefficients are integers, so by the ultrametric inequality the quantity is at most $\max|\eta|_v^{e_1}|\zeta|_v^{e_2}\le\exp\bigl(\max|e_1|\cdot|\log|\eta|_v|+\max|e_2|\cdot|\log|\zeta|_v|\bigr)$, the maxima over the matchings.

\emph{Real places.} Within each block replace, for $h>0$, the row of the polynomial $\binom Xh$ in the grid parameter $X=i+B_0j\in[0,V]$ by that of $a_hT_h(2X/V-1)$, where $a_h=2(V/4)^h/h!$; as a polynomial in $X$, $a_hT_h(2X/V-1)$ has degree $h$ and leading coefficient $a_h2^{h-1}(2/V)^h=1/h!$, so this unitriangular change of rows leaves $\Delta$ unchanged; the row $h=0$ is unchanged, and $|T_h(2X/V-1)|\le1$. The Leibniz expansion has $N!$ terms, so the quantity is at most $N!\prod_{(l,h)}a_h\cdot\exp\bigl(\max|e_1|\cdot|\log|\eta|_v|+\max|e_2|\cdot|\log|\zeta|_v|\bigr)$ (with $a_0=1$), and $\log N!+\sum\log a_h\le N\log N+B+N\log2$.

\emph{Summation.} For $\theta\in\mathcal K^\times$ item 5 of Lemma~\ref{lem:e3_heights} with $(A,B)=(\theta,1)$ gives $\sum_v n_v\log^+|\theta|_v=4\mathrm h(\theta)$. With the product formula $\sum_vn_v\log|\theta|_v=0$ this gives $\sum_vn_v|\log|\theta|_v|=8\mathrm h(\theta)$ over all places, and the inclusion contributes $\log\theta$ for $\theta=\eta,\zeta>1$. Hence the places in the statement give $\sum n_v|\log|\theta|_v|=8\mathrm h(\theta)-\log\theta$. Adding the bounds of all these places gives the statement.
\end{proof}

\begin{lemma}
Let $d$ be an irregular extension of an Euler triple $\{a,b,c\}$ with $c\ge10^{12}$ and $q\ge800$, with the parameters of its interpolation matrix, $H=\cosh4$, $B=\sum_l\sum_{h<K_l}\log((V/4)^h/h!)$ and $f_l$ as in Lemma~\ref{lem:e3_chosen}. Then
\begin{enumerate}
\item $0.06291\,NL\sqrt{RS/N}\,\bigl(R(8\mathrm h(\eta)-\log\eta)+S(8\mathrm h(\zeta)-\log\zeta)\bigr)<0.5416\,N^2$;
\item $\frac1{14}\sum_lw_lf_l<0.2896$;
\item $4B<0.8061\,N^2$ and $4\sum_{l,\,h<K_l}h<0.1764\,N^2$;
\item $\frac{0.12N^2}{H^2}+\log N!+2N\log2+N\log(5N)+4N+3N\log(2N)<0.0003\,N^2$.
\end{enumerate}
\label{lem:e3_budget}
\end{lemma}

\begin{proof}
By Lemma~\ref{lem:e3_grid}, $N>10^6$, $RS/N<1.0018$, $V/K<112.5$, $S>6.927\xi$ and $R\ge qg\xi/4$.

\emph{Item 1.} In the left side divided by $N^2$, use $R/N=(RS/N)/S$ and $S/N=(RS/N)/R$. Inserting Lemma~\ref{lem:e3_heights} gives an upper bound
\[
 0.06291\cdot1.0018^{3/2}\left(\frac{4.001\cdot14}{6.927}+\frac{7.121\cdot56}{800}\right)<0.5416
\]
by squaring.

\emph{Item 2.} Put $A_l=112.5H|d_l|/22400$, with $H<27.31$. Then $f_l=A_l-0.12$ if $A_l\ge0.48$ and $f_l=A_l^2/0.96+0.12$ otherwise. For $|d_l|=6.5,5.5,4.5,3.5,2.5,1.5,0.5$ this gives $f_l<0.7716,0.6344,0.4973,0.3601,0.2426,0.1642,0.1250$, and, with these upper bounds, $\frac1{14}\sum_lw_lf_l<\frac2{14}\cdot2.02715<0.289594<0.2896$.

\emph{Item 3.} For an integer $Q\ge1$,
\[
2\sum_{h<Q}\log h!=\sum_{0\le i\ne j<Q}\log|i-j|\ge\int_{[0,Q]^2}\log|x-y|\,\mathrm dx\,\mathrm dy=Q^2\Bigl(\log Q-\frac32\Bigr):
\]
on each off-diagonal unit square $\log|x-y|$ has integral at most $\log|i-j|$ by Jensen's inequality (as $x-y$ has constant sign and mean $i-j$ there), and on each diagonal unit square its integral is $-\frac32<0$. With $Q=K_l$ and $\log(V/4)>0$,
\[
B\le\sum_l\Bigl(\frac{K_l^2}2\log\frac V4-\frac{K_l^2}2\Bigl(\log K_l-\frac32\Bigr)\Bigr)=\frac{K^2}2\sum_lw_l^2\Bigl(\log\frac V{4K}+\frac32-\log w_l\Bigr).
\]
Since $N=14K$, $\sum_lw_l^2/14<1.2343$ and $\sum_lw_l^2\log w_l/14>0.3276$,
\[
\frac{4B}{N^2}\le\frac17\Bigl(1.2343\bigl(\log\tfrac{112.5}4+1.5\bigr)-0.3276\Bigr)<0.8061,\qquad \frac{4\sum_{l,h}h}{N^2}\le\frac{2\sum_lK_l^2}{N^2}=\frac{\sum_lw_l^2}{98}<0.1764 .
\]

\emph{Item 4.} $H>27$, $\log N!\le N\log N$, so the left side divided by $N^2$ is at most $0.12/27^2+(\log(20N^2)+3\log(2N)+4)/N$, which decreases in $N$ and is below $0.0003$ at $N=10^6$.
\end{proof}

\begin{prop}
If an Euler triple $\{a,b,c\}$ with $c\ge10^{12}$ has an irregular extension, then $b<800^2a$.
\label{prop:e3_ratio}
\end{prop}

\begin{proof}
Let $d$ be an irregular extension and suppose $q=\sqrt{b/a}\ge800$. By \cite[Lemma~5.1]{locbib:HeTogbe2026Finite}, choose an index system $(\lambda,l,m,n)$ of $d$. By Lemma~\ref{lem:e3_rank} the interpolation matrix has a nonzero $N\times N$ minor $\Delta$, on a set $J$ of columns. Its entries lie in $\mathcal K=\mathbb Q(\sqrt{ab},\sqrt{ac})$ (Lemma~\ref{lem:e3_heights}), so $\Delta\in\mathcal K^\times$, and so is $\Pi=\prod_{(i,j)\in J}(\eta^i\zeta^j)^{13}$. By the product formula over all places of $\mathcal K$, with local degrees $n_v$,
\[
\sum_vn_v\Bigl(\log|\Delta|_v-\frac12\log|\Pi|_v\Bigr)=0 .
\]
The inclusion $\mathcal K\subset\mathbb R$ contributes at most the right side of Lemma~\ref{lem:e3_chosen}, and the other places together at most the right side of Lemma~\ref{lem:e3_other}. By Lemma~\ref{lem:e3_budget},
\[
0\le N^2\bigl(-1.8151+0.5416+0.2896+0.8061+0.1764+0.0003\bigr)=-0.0011\,N^2<0,
\]
a contradiction. Hence $q<800$.
\end{proof}

\section{A determinant of moments} \label{sec:moments}

In this section we prove that an Euler triple with an irregular extension, and with $c\ge10^{12}$ or $r\ge10^{10}$, satisfies $\mathcal R>803$ (Proposition~\ref{prop:e3_moment}), and we complete the proof of Theorem~\ref{thm:e3_euler}. The tool is a Hankel determinant of moments. The moments are the values of the following functional on the monomials; its weights come from the unknowns $x$, $y$, $z$ of the extension, and its local data at $0$, $1$ and $\infty$ come from the quadratic polynomial $G$, whose roots $(s\pm1)/c$ bound a segment of length $2/c$.

\subsection{Local data and the moment functional} \label{subsec:mom_local}

\begin{definition}
Let $\{a,b,c\}$ be an Euler triple with roots $r,s,t$, let $d$ be an extension of it with $ad+1=x^2$, $bd+1=y^2$, $cd+1=z^2$ ($x,y,z>0$), and let $k$ be a positive multiple of $20$. Put $u=s/c$, $\mu=\frac34k$ and
\[
G(X)=cX^2-2sX+a,\qquad F(X)=\frac{G(X)^{k+1/2}}{X^{1.1k+1}(X-1)^{1.2k+1}} ,
\]
where $G^{1/2}$ is the branch on $\mathbb C\setminus\Gamma$, $\Gamma=[u-\frac1c,u+\frac1c]$ (the segment joining the roots $\frac{s\pm1}c$ of $G$), with $G(X)^{1/2}/(\sqrt c\,X)\to1$ as $X\to\infty$. The \textbf{moment functional} is the linear map $\mathcal S_k:\mathbb Q[X]\to\mathbb C$,
\[
\mathcal S_k(P)=\frac x{\sqrt a}\operatorname*{Res}_{X=0}PF\,\mathrm dX+\frac y{\sqrt b}\operatorname*{Res}_{X=1}PF\,\mathrm dX+\frac z{\sqrt c}\operatorname*{Res}_{X=\infty}PF\,\mathrm dX ,
\]
and the \textbf{moment matrix} is the $\mu\times(\mu+2)$ matrix $\bigl(\mathcal S_k(X^{i+j})\bigr)_{0\le i<\mu,\ 0\le j<\mu+2}$. Here $\operatorname{Res}_{X=\infty}\omega=-\frac1{2\pi i}\oint_{|X|=\varrho}\omega$ for large $\varrho$, the circle oriented counterclockwise.
\label{def:e3_moment}
\end{definition}

The proof compares an arithmetic lower bound and an analytic upper bound for one nonzero maximal minor of the moment matrix, in the form of the inequality of Lemma~\ref{lem:e3_compare}, with $k$ chosen by Lemma~\ref{lem:e3_scale}. If $j$ of the $\mu$ integration variables lie on the segment, the coefficient of $T_*/k-C$ in the bound is $(2j-\mu)/k$, which vanishes at $j/k=3/8$. On the segment we keep a sharper error term than on the circles, which saves $0.41\,(j/k)\,\omega$ with $\omega=\log(803/\mathcal R)$; raising the target value of $T_*/k$ by $0.205\,\omega$ cancels the slope of this saving in $j/k$, and this is the choice of $\Theta$ in Lemma~\ref{lem:e3_scale}. Only the choice of $k$ uses that $d$ is irregular: then $k\ge160$, by the growth bound of Lemma~\ref{lem:e3_pell}, whereas the regular extension satisfies $d_+=4rst<4c^3$.

Up to a power of $X$ at $\infty$, the local expansions of $G^{k+1/2}$ at $0$, $1$ and $\infty$ are $\sqrt a$, $\sqrt b$ and $\sqrt c$ times series whose coefficients have denominators dividing powers of $2a$, $2b$ and $2c$, and the weights of $\mathcal S_k$ cancel these square roots. This gives a lower bound for the nonzero maximal minors of the moment matrix (Lemma~\ref{lem:e3_finite}), which exist by Lemma~\ref{lem:e3_momrank}.

\begin{lemma}
Let $\{a,b,c\}$ be an Euler triple with roots $r,s,t$, $u=s/c$ and $G(X)=cX^2-2sX+a$. Then:
\begin{enumerate}
\item $G(X)=c(X-u)^2-\frac1c$, $a=cu^2-\frac1c$, $b=c(1-u)^2-\frac1c$, and $0<u-\frac1c<u+\frac1c<1$;
\item $G=A+2BZ+EZ^2$ in $Z=X$ and in $Z=X-1$, and $G=X^2(A+2BZ+EZ^2)$ in $Z=1/X$, where $(A,B,E)=(a,-s,c)$, $(b,t,c)$ and $(c,-s,a)$ respectively; in each case $B^2-AE=1$;
\item if $A\ge1$, $B$, $E$ are integers with $B^2-AE=1$ and $k\ge0$ is an integer, then the coefficient of $Z^j$ in the power series $A^k(1+2BZ/A+EZ^2/A)^{k+1/2}$ lies in $2^{-j}A^{k-j}\mathbb Z$ for every $j\ge0$, and this persists after multiplication by any series in $\mathbb Z[[Z]]$.
\end{enumerate}
\label{lem:e3_quad}
\end{lemma}

\begin{proof}
\emph{Item 1.} By Lemma~\ref{lem:e3_id}, $s^2=ac+1$, so $c(X-u)^2-\frac1c=cX^2-2sX+\frac{s^2-1}c=G(X)$. Then $a=G(0)=cu^2-\frac1c$ and, as $c-s=b+r=t$ and $t^2=bc+1$, $G(1)=c-2s+a=b$, that is, $b=c(1-u)^2-\frac1c$. Finally $u-\frac1c=\frac{s-1}c>0$ and $u+\frac1c=\frac{s+1}c<1$ since $s+1=a+r+1<a+b+2r=c$.

\emph{Item 2.} At $0$: $G=a-2sZ+cZ^2$. At $1$: $G(1+Z)=b+2(c-s)Z+cZ^2=b+2tZ+cZ^2$. At $\infty$: $G=X^2(c-2sZ+aZ^2)$. The relations $s^2-ac=1$ and $t^2-bc=1$ follow from Lemma~\ref{lem:e3_id}.

\emph{Item 3.} The natural variable is $W=Z/(2A)$. Since $B^2-AE=1$,
\[
1+\frac{2BZ}A+\frac{EZ^2}A=1+4BW+4AEW^2=(1+2BW)^2-4W^2,
\]
so, as formal power series in $W$,
\[
\Bigl(1+\frac{2BZ}A+\frac{EZ^2}A\Bigr)^{k+1/2}=\sum_{\nu\ge0}(-4)^\nu\binom{k+\frac12}{\nu}W^{2\nu}(1+2BW)^{2k+1-2\nu}.
\]
Each $(1+2BW)^{2k+1-2\nu}$ is a binomial series with integer coefficients (also when $2k+1-2\nu<0$), and $4^\nu\binom{k+1/2}\nu\in\mathbb Z$, so this series lies in $\mathbb Z[[W]]$. If $\sum\varepsilon_iZ^i\in\mathbb Z[[Z]]$, then $\sum\varepsilon_i(2A)^iW^i$ also belongs to $\mathbb Z[[W]]$, as does the product. For the first claim take the multiplier $1$. The coefficient of $Z^j$ is the coefficient of $W^j$ divided by $(2A)^j$. After multiplication by $A^k$ it lies in $2^{-j}A^{k-j}\mathbb Z$.
Here $4^\nu\binom{k+1/2}\nu$ is the coefficient of $Z^\nu$ in $(1+4Z)^{k+1/2}=(1+4Z)^k\sqrt{1+4Z}$, and $\sqrt{1+4Z}$ has integer coefficients, because $\sqrt{1-4Z}=1-2\sum_{n\ge1}C_{n-1}Z^n$ with the Catalan numbers $C_n$; so it is an integer.
\end{proof}

\subsection{Rank and denominators} \label{subsec:mom_rank}

The moment matrix has two more columns than rows. The two spare columns are used in the differential argument that proves full row rank (Lemma~\ref{lem:e3_momrank}); the arithmetic of Lemma~\ref{lem:e3_quad} then bounds a nonzero maximal minor from below (Lemma~\ref{lem:e3_finite}).

\begin{lemma}
For every Euler triple, every extension $d$ of it and every positive multiple $k$ of $20$, the moment matrix has rank $\mu$.
\label{lem:e3_momrank}
\end{lemma}

\begin{proof}
A dependence among the rows gives a nonzero polynomial $U$ of degree less than $\mu$ with $\mathcal S_k(UX^j)=0$ for $j\le\mu+1$; the logarithmic derivative of $F$ propagates this to every $j$, and then $UG^{k+1/2}$ would be a polynomial near $\infty$, which is impossible because the roots of $G$ are simple.

Write $\mathcal S=\mathcal S_k$. By item 1 of Lemma~\ref{lem:e3_quad}, $G$ has two simple roots in $(0,1)$, so $0$ and $1$ lie off $\Gamma$, and near $0$, $1$ and $\infty$ the function $F$ is single-valued and meromorphic ($1.1k$, $1.2k$ are integers, and near $\infty$, $G^{1/2}=\sqrt cX\,(1-2s/(cX)+a/(cX^2))^{1/2}$).

Extend $\mathcal S$ by complex linearity to $\mathbb C[X]$. Suppose the rank is less than $\mu$. Then the rows are dependent: there is a nonzero polynomial $U$ of degree $n<\mu$ with $\mathcal S(UX^j)=0$ for $0\le j\le\mu+1$. Put $V=X(X-1)GU$, of degree $n+4$. The factor $X(X-1)G$ clears the denominators of $F'/F$, and $U$ clears that of $U'/U$. For $j\ge0$ the function $X^jVUF$ is meromorphic near $0,1,\infty$, so the residues of its exact differential vanish there, and
\[
\mathrm d(X^jVUF)=UF\,\beta_j\,\mathrm dX,\qquad \beta_j=jX^{j-1}V+X^j\Bigl(V'+V\frac{U'}U+V\frac{F'}F\Bigr),
\]
where $\beta_j$ is a polynomial because $VU'/U=X(X-1)GU'$ and
\[
V\frac{F'}F=U\Bigl(\bigl(k+\tfrac12\bigr)X(X-1)G'-(1.1k+1)(X-1)G-(1.2k+1)XG\Bigr).
\]
Hence $\mathcal S(U\beta_j)=0$. The polynomial $\beta_j$ has degree at most $D=j+n+3$, and its coefficient of $X^D$ is $\operatorname{lc}(V)\bigl(j+(n+4)+n+(2k+1)-(1.1k+1)-(1.2k+1)\bigr)=\operatorname{lc}(V)(D+n-0.3k)$.

We show $\mathcal S(UX^E)=0$ for all $E\ge0$ by induction on $E$; it holds for $E\le\mu+1$. Here we need both extra columns. When $n=\mu-1$ the first exponent reached by the induction is $\mu+2$, so we must already know the vanishing through $\mu+1$. For $E\ge\mu+2$, take $j=E-n-3\ge\mu-1-n\ge0$. Then $\beta_j=\operatorname{lc}(V)(E+n-0.3k)X^E+(\text{lower terms})$ with $E+n-0.3k\ge\mu+2-0.3k=0.45k+2>0$, and $\mathcal S(U\beta_j)=0$ with the induction hypothesis gives $\mathcal S(UX^E)=0$. So $\mathcal S(UP)=0$ for every polynomial $P$.

Take $P=X^jX^{1.1k+1}(X-1)^{1.2k+1}$. Then $UPF=X^jUG^{k+1/2}$ has no pole at $0$ or $1$, so $0=\mathcal S(UP)=\frac z{\sqrt c}\operatorname{Res}_{X=\infty}X^jUG^{k+1/2}\mathrm dX$, which is $-\frac z{\sqrt c}$ times the coefficient of $X^{-1-j}$ in the Laurent expansion of $UG^{k+1/2}$ at $\infty$. As $z\ne0$, all negative coefficients vanish, so $UG^{k+1/2}$ coincides near $\infty$ with a polynomial $W$, and $U^2G^{2k+1}=W^2$ as polynomials. At a root of $G$ the left side vanishes to odd order and the right side to even order. This contradiction shows that the rank is $\mu$.
\end{proof}

\begin{lemma}
Let $\{a,b,c\}$ be an Euler triple, $d$ an extension of it, $k$ a positive multiple of $20$, and $\mathcal D$ a nonzero $\mu\times\mu$ minor of the moment matrix. Then $\mathcal D\in\mathbb Q$ and
\[
\frac{\log|\mathcal D|}{k^2}\ge-0.0225\,C-0.005\log\frac2{\mathcal R}-0.6614\log2-\frac{\mu\log(2c^3)}{k^2}.
\]
\label{lem:e3_finite}
\end{lemma}

\begin{proof}
The local expansions of $F$ at $0$, $1$ and $\infty$ have denominators controlled by item 3 of Lemma~\ref{lem:e3_quad}; we factor the moment matrix through them and bound the denominator of $\mathcal D$ one prime at a time.

\emph{Local factorisation.} Let $(A_i,B_i,E_i)$ be the triples of item 2 of Lemma~\ref{lem:e3_quad} at $i=0,1,\infty$, $(x_0,x_1,x_\infty)=(x,y,z)$, $\kappa_0=1.1k$, $\kappa_1=\kappa_\infty=1.2k$ and $(\theta_0,\theta_1,\theta_\infty)=(0.1k,0.2k,0.2k)$, so $\kappa_i=k+\theta_i$. Local variables: $Z=X$ at $0$, $Z=X-1$ at $1$, $Z=1/X$ at $\infty$. For a row polynomial $P$ ($\deg P<\mu$) and a column polynomial $Q$ ($\deg Q\le\mu+1$) with integer coefficients, let $p^{(i)}_e$, $q^{(i)}_f$ be the coefficients of $P$, $Q$ in $Z$ at $0$ and $1$, and of the reversed polynomials $Z^{\mu-1}P(1/Z)$, $Z^{\mu+1}Q(1/Z)$ at $\infty$; they are integers, and $P\mapsto p^{(i)}$, $Q\mapsto q^{(i)}$ are integer matrices. Near each $i$, $G^{1/2}=\pm\sqrt{A_i}\,(1+2B_iZ/A_i+E_iZ^2/A_i)^{1/2}$ times $X$ at $\infty$, and the remaining factors of $F$ are $\pm$ a power of $Z$ times $(1-Z)^{-1.2k-1}$, $(1+Z)^{-1.1k-1}$ or $(1-Z)^{-1.2k-1}$, series in $\mathbb Z[[Z]]$. At $\infty$, $\mathrm dX=-Z^{-2}\mathrm dZ$ and $PQF\,\mathrm dX$ is $\mp Z^{0.3k-1-2\mu}$ times a series, so its residue picks the coefficient of index $2\mu-0.3k=1.2k$. Hence
\[
\mathcal S_k(PQ)=\sum_{i\in\{0,1,\infty\}}\pm x_i\sum_{e,f}p^{(i)}_eq^{(i)}_f\,\gamma^{(i)}_{\kappa_i-e-f},
\]
where $\gamma^{(i)}_j$ is the coefficient of $Z^j$ in $A_i^k(1+2B_iZ/A_i+E_iZ^2/A_i)^{k+1/2}$ times the integral unit series, and $\gamma^{(i)}_j=0$ for $j<0$. By item 3 of Lemma~\ref{lem:e3_quad}, $\gamma^{(i)}_j\in2^{-j}A_i^{k-j}\mathbb Z$. In particular $\mathcal S_k$ is rational on $\mathbb Q[X]$, and $\mathcal D\in\mathbb Q$.

\emph{Valuations.} So the moment matrix is $\mathbf T^\top\operatorname{diag}(\pm x_i\Gamma_i)\mathbf T'$ with integer matrices $\mathbf T,\mathbf T'$ and $\Gamma_i=(\gamma^{(i)}_{\kappa_i-e-f})_{e,f}$. By the Cauchy--Binet formula, $\mathcal D$ is an integer combination of $\mu\times\mu$ minors of the block-diagonal middle matrix. Such a minor vanishes unless each block contributes equally many rows and columns, $\rho_i$ say, with $\sum \rho_i=\mu$; it is then a product of $\rho_i\times \rho_i$ minors of $x_i\Gamma_i$. A term of the Leibniz expansion of such a block minor uses $\rho_i$ distinct row indices $e$ and $\rho_i$ distinct column indices $f$, so $\sum(e+f)\ge \rho_i(\rho_i-1)$, and its indices $j=\kappa_i-e-f$ satisfy $\sum j\le \rho_i(\kappa_i+1-\rho_i)$ and $\sum(j-k)\le \rho_i(\theta_i+1-\rho_i)$. Hence, for every prime $p$,
\[
-v_p(\mathcal D)\le\max_{\sum \rho_i=\mu}\sum_i\bigl[v_p(2)\,\rho_i(\kappa_i+1-\rho_i)+v_p(A_i)\,\rho_i(\theta_i+1-\rho_i)\bigr].
\]

\emph{Summation over primes.} For each prime the extra linear terms are at most $\mu\bigl(v_p(2)+\sum_iv_p(A_i)\bigr)$ (the maximising $\rho_i$ may depend on $p$); multiplied by $\log p$ and summed over $p$, they cost at most $\mu\log(2abc)\le\mu\log(2c^3)$. Complete the squares at each prime separately. For odd $p$, $\rho_i(\theta_i-\rho_i)\le\theta_i^2/4$. For $p=2$, put $\nu_i=v_2(A_i)$ and $\tau_i=\rho_i-\theta_i/2$, so $\sum \tau_i=\mu-0.25k=k/2$. Since $\rho_i(\kappa_i-\rho_i)=k\rho_i+\rho_i(\theta_i-\rho_i)$ and $\rho_i(\theta_i-\rho_i)=\theta_i^2/4-\tau_i^2$,
\[
\sum_i\bigl[\rho_i(\kappa_i-\rho_i)+\nu_i\rho_i(\theta_i-\rho_i)\bigr]=k\mu+\sum_i(1+\nu_i)\Bigl(\frac{\theta_i^2}4-\tau_i^2\Bigr).
\]
Either all of $a,b,c$ are even, or exactly one is even: if $a,b$ are odd then $c=a+b+2r$ is even, and if $a$ or $b$ is even and the other odd then $c$ is odd. In the second case the even one is divisible by $8$, since its product with an odd one is one less than an odd square, by Lemma~\ref{lem:e3_id}. So $\sum_i(1+\nu_i)^{-1}\le\frac94$, and Cauchy--Schwarz gives $\sum(1+\nu_i)\tau_i^2\ge(k/2)^2/(9/4)=k^2/9$. As $k\mu=0.75k^2$ and $\sum_i\theta_i^2/4=0.0225k^2$, the prime $2$ contributes at most $(0.75+0.0225-\frac19)k^2\log2<0.6614k^2\log2$ besides its share $\sum\nu_i\theta_i^2\log2/4$ of the next sum. The $A_i$-terms contribute at most
\[
\sum_i\frac{\theta_i^2\log A_i}4=k^2\bigl(0.0025\log a+0.01\log b+0.01\log c\bigr)\le k^2\Bigl(0.0225C+0.005\log\frac2{\mathcal R}\Bigr),
\]
since $b<c$ and $a<cu^2$ with $u<2/\mathcal R$ (Lemma~\ref{lem:e3_quad}, item 1, and Lemma~\ref{lem:e3_balance}: $u<\frac12$ gives $u=1/(\mathcal R(1-u))<2/\mathcal R$). As $\mathcal D$ is a nonzero rational number, $\log|\mathcal D|\ge-\sum_p\max(0,-v_p(\mathcal D))\log p$, which gives the statement.
\end{proof}

\subsection{Heine's identity and the two Gram determinants} \label{subsec:mom_heine}

Collapsing the contour at infinity onto the segment $\Gamma$ writes the functional as integration against a measure on $\Gamma$ and on two circles around $0$ and $1$. By Heine's formula a minor is then bounded by an integral of a squared Vandermonde determinant, as in \cite{bib:zudilin2015a}.

\begin{lemma}
Let $\{a,b,c\}$ be an Euler triple with $c\ge4\cdot10^{10}$, $d$ an extension of it, $k$ a positive multiple of $20$, $\epsilon=10^{-5}$, and let $C_0=\{|X|=u/2\}$ and $C_1=\{|X-1-u|=1-\epsilon\}$, oriented counterclockwise. There is a complex measure $\nu$ on $\Gamma\cup C_0\cup C_1$ with $\mathcal S_k(P)=\int P\,\mathrm d\nu$ for every $P\in\mathbb Q[X]$, whose total variation $|\nu|$ is
\[
|\nu|=\sqrt{d+\tfrac1c}\;\frac{|G(X)|^{k+1/2}}{\pi\,|X|^{1.1k+1}|1-X|^{1.2k+1}}\,\mathrm dX\ \text{on }\Gamma,\qquad |\nu|=\varepsilon_i\,\frac{|F(X)|\,|\mathrm dX|}{2\pi}\ \text{on }C_i,
\]
with $\varepsilon_0=\sqrt{d+1/a}-\sqrt{d+1/c}$ and $\varepsilon_1=\sqrt{d+1/b}-\sqrt{d+1/c}$. Every nonzero $\mu\times\mu$ minor $\mathcal D$ of the moment matrix satisfies
\[
|\mathcal D|\le\frac{2\cdot4^{2\mu}}{\mu!}\int|\Delta(X_1,\dots,X_\mu)|^2\prod_{\iota=1}^\mu\mathrm d|\nu|(X_\iota),
\]
where $\Delta$ is the Vandermonde determinant.
\label{lem:e3_real}
\end{lemma}

\begin{proof}
We collapse the three residues onto the cut $\Gamma$ and two circles, and bound the minor by the symmetrisation behind Heine's formula.

\emph{The paths.} By item 1 of Lemma~\ref{lem:e3_quad}, $\Gamma\subset(0,1)$ with $\min\Gamma=u-1/c>u/2$, since $s=a+r\ge3$; and $\max\Gamma=u+1/c<1$ since $2s<c$ (as $a<b$). So $C_0$ encloses $0$ and no point of $\Gamma$ or $1$. The circle $C_1$ encloses $1$ (distance $u<1-\epsilon$ from its centre $1+u$) and not $0$ (distance $1+u$); a point $X=u+w/c$ of $\Gamma$ has distance $|1-w/c|\ge1-1/c>1-\epsilon$ from $1+u$, so $C_1$ neither meets nor encloses $\Gamma$. Every point of $C_1$ satisfies $|X|\ge(1+u)-(1-\epsilon)=u+\epsilon>u/2$, so $C_0$ and $C_1$ are disjoint. The three paths are disjoint.

\emph{The measure.} The weights are $x/\sqrt a=\sqrt{d+1/a}$, $y/\sqrt b=\sqrt{d+1/b}$, $z/\sqrt c=\sqrt{d+1/c}$, so, with residues of $PF\,\mathrm dX$,
\[
\mathcal S_k(P)=\sqrt{d+\tfrac1c}\,\bigl(\operatorname{Res}_0+\operatorname{Res}_1+\operatorname{Res}_\infty\bigr)+\varepsilon_0\operatorname{Res}_0+\varepsilon_1\operatorname{Res}_1 .
\]
The function $PF$ is holomorphic on $\mathbb C\setminus(\Gamma\cup\{0,1\})$; by the residue theorem on a large disc, $\operatorname{Res}_0+\operatorname{Res}_1+\operatorname{Res}_\infty=-\frac1{2\pi i}\oint PF\,\mathrm dX$ over a counterclockwise contour around $\Gamma$. On the interior of $\Gamma$ put $H_0(X)=|G(X)|^{k+1/2}X^{-1.1k-1}(1-X)^{-1.2k-1}$. The upper and lower boundary values of $G^{1/2}$ are $+i\sqrt{|G|}$ and $-i\sqrt{|G|}$; as $k$ is even and $1.2k+1$ is odd, $F_+=-iH_0$ and $F_-=iH_0$. Collapsing the contour (the end arcs contribute nothing in the limit because $G^{k+1/2}\to0$ at the endpoints; the contour runs right to left on top) gives
\[
\operatorname{Res}_0+\operatorname{Res}_1+\operatorname{Res}_\infty=-\frac1\pi\int_\Gamma P\,H_0\,\mathrm dX .
\]
The other two residues are $\frac1{2\pi i}\oint_{C_i}PF\,\mathrm dX$. This defines $\nu$ with the stated total variation.

\emph{Heine.} Let the minor use the columns $e_1<\dots<e_\mu$ of $\{0,\dots,\mu+1\}$. In dimension two, with columns $0,1$, the symmetrisation reads
\[
 \int\mathrm d\nu\int X^2\,\mathrm d\nu-\left(\int X\,\mathrm d\nu\right)^2
 =\frac12\iint(X_1-X_2)^2\,\mathrm d\nu(X_1)\,\mathrm d\nu(X_2).
\]
In general, expanding both determinants and permuting the variables gives, for any finite complex measure on these paths,
\[
\mathcal D=\det\Bigl(\int X^{i+e_\gamma}\mathrm d\nu\Bigr)_{i,\gamma}=\frac1{\mu!}\int\det(X_\iota^i)_{\iota,i}\,\det(X_\iota^{e_\gamma})_{\iota,\gamma}\prod_\iota\mathrm d\nu(X_\iota).
\]
The first determinant is $\Delta$. For the second, append to the $\mu\times(\mu+2)$ evaluation matrix $(X_\iota^e)$ the two standard rows of the omitted columns; the determinant of the resulting square matrix is $\pm\det(X_\iota^{e_\gamma})$. Multiply it on the right by the matrix whose first $\mu$ columns are the first $\mu$ coordinate vectors and whose last two columns are the coefficient vectors of $P_X=\prod_\iota(Z-X_\iota)$ and $ZP_X$; this matrix is triangular with unit diagonal, so it has determinant $1$. The product is block triangular, because $P_X$ and $ZP_X$ vanish at every $X_\iota$; its diagonal blocks are the Vandermonde matrix and the $2\times2$ minor of the two coefficient vectors at the omitted columns. Hence $\det(X_\iota^{e_\gamma})=\pm\Delta$ times that minor, for all $X$, repeated nodes included. On the three paths $|X_\iota|<3$, so each coefficient of $P_X$ is at most $\sum_e\binom\mu e3^e=4^\mu$, and the minor is at most $2\cdot4^{2\mu}$. This gives the bound.
\end{proof}

On the segment and on the circles the integrals are governed by two classical families of orthogonal polynomials, whose norms we need exactly: the Gegenbauer polynomials, for the weight $(1-w^2)^k$ on $[-1,1]$, whose norms also follow from Selberg's integral (see \cite{bib:forrester2007a}), and the Szeg\H o--Askey polynomials, for the weight $|1+Z|^{2\sigma}$ on the unit circle, whose Gram determinants are MacMahon's determinants (see \cite{bib:krattenthaler1999}).

\begin{lemma}
For integers $i,\sigma\ge0$ put $D_i(\sigma)=\dfrac{i!\,(i+2\sigma)!}{(i+\sigma)!^2}$. Let $k\ge1$ and $j\ge0$ be integers, and for $i\ge0$ put $n=i+k$ and
\[
J_i=\frac{2^{2n+1}}{(2n+1)\binom{2n}n^2}\,D_i(k).
\]
Then
\[
\frac1{j!}\int_{[-1,1]^j}\Delta(w_1,\dots,w_j)^2\prod_{\iota=1}^j(1-w_\iota^2)^k\,\mathrm dw_\iota=\prod_{i<j}J_i,\qquad J_i\le4\cdot4^{-n}D_i(k),
\]
where $\Delta(w_1,\dots,w_j)=\prod_{1\le\iota<\kappa\le j}(w_\kappa-w_\iota)$.
\label{lem:n1_jacobi}
\end{lemma}

\begin{proof}
By Heine's formula, the left side is the Gram determinant of $1,w,\dots,w^{j-1}$ for the weight $(1-w^2)^k$ on $[-1,1]$, which is the product of the squared norms of the monic orthogonal polynomials $\pi_0,\dots,\pi_{j-1}$. By Rodrigues' formula,
\[
\pi_i(w)=(-1)^i\frac{(i+2k)!}{(2i+2k)!}(1-w^2)^{-k}\frac{\mathrm d^i}{\mathrm dw^i}(1-w^2)^{i+k}
\]
is a polynomial of degree $i$, orthogonal to lower degrees, and monic: the leading term of $\frac{\mathrm d^i}{\mathrm dw^i}(1-w^2)^{i+k}$ is $(-1)^{i+k}\frac{(2i+2k)!}{(i+2k)!}w^{i+2k}$. By orthogonality and $i$ integrations by parts (the boundary terms vanish),
\[
\begin{aligned}
\int_{-1}^1\pi_i^2(1-w^2)^k\,\mathrm dw&=\int_{-1}^1\pi_iw^i(1-w^2)^k\,\mathrm dw\\
&=\frac{(i+2k)!\,i!}{(2i+2k)!}\int_{-1}^1(1-w^2)^{n}\,\mathrm dw=\frac{(i+2k)!\,i!}{(2n)!}\cdot\frac{2^{2n+1}(n!)^2}{(2n+1)!},
\end{aligned}
\]
which is $J_i$ because $D_i(k)=i!(i+2k)!/(n!)^2$. Finally $\binom{2n}n\ge4^n/(2\sqrt n)$ for $n\ge1$ (by induction), so $(2n+1)\binom{2n}n^2\ge(2n+1)4^{2n}/(4n)>4^{2n}/2$ and $J_i<4\cdot4^{-n}D_i(k)$.
\end{proof}

\begin{lemma}
For an integer $\sigma\ge0$ let $Q_0,Q_1,\dots$ be the monic orthogonal polynomials for the weight $|1+Z|^{2\sigma}|\mathrm dZ|/(2\pi)$ on $|Z|=1$; where $\sigma$ varies we write $Q_i=Q^{(\sigma)}_i$. Let $D_i(\sigma)=i!(i+2\sigma)!/(i+\sigma)!^2$, $p(t)=t\log t$ ($p(0)=0$) and $g_\chi(t)=p(t)+p(t+2\chi)-2p(t+\chi)$ for $\chi,t\ge0$. Then, for every integer $i\ge0$:
\begin{enumerate}
\item $\det\binom{2\sigma}{\sigma+\iota-\kappa}_{0\le\iota,\kappa\le i}=\prod_{h=0}^iD_h(\sigma)$, so $Q_i$ has squared norm $D_i(\sigma)$;
\item $|Y^\sigma Q_i(Y-1)|^2\le(\sigma+i+1)D_i(\sigma)$ whenever $|Y-1|\le1$;
\item all zeros of $Q_i$ lie in the closed unit disc, and $|Q_i(Z)|\le(1+|Z|)^i$ for all $Z$;
\item $\log D_i(\sigma)\le k\,g_{\sigma/k}(i/k)$ for every real $k>0$.
\end{enumerate}
\label{lem:n1_circle}
\end{lemma}

\begin{proof}
\emph{Item 1.} On $|Z|=1$, $|1+Z|^{2\sigma}=Z^{-\sigma}(1+Z)^{2\sigma}$, so $\int Z^\iota\bar Z^\kappa|1+Z|^{2\sigma}|\mathrm dZ|/(2\pi)$ is the coefficient of $Z^{\sigma+\kappa-\iota}$ in $(1+Z)^{2\sigma}$, namely $\binom{2\sigma}{\sigma+\kappa-\iota}$; by symmetry of the binomial coefficients this Gram matrix is $\bigl(\binom{2\sigma}{\sigma+\iota-\kappa}\bigr)$. Multiply row $\iota$ by $(\sigma+\iota)!(\sigma-\iota+i)!/(2\sigma)!$: the entry in column $\kappa$ becomes $(\sigma+\iota)^{\underline\kappa}(\sigma-\iota+i)^{\underline{i-\kappa}}$ (falling factorials), the value at $x=\iota$ of the polynomial $f_\kappa(x)=(\sigma+x)^{\underline\kappa}(\sigma-x+i)^{\underline{i-\kappa}}$ of degree at most $i$. Since $\det(f_\kappa(x_\iota))$ equals the determinant of the coefficient matrix times the Vandermonde determinant of the nodes, translating the nodes $x_\iota=\iota$ to $\iota-\sigma$ does not change it. At $x=\iota-\sigma$, $f_\kappa(\iota-\sigma)=\iota^{\underline\kappa}(2\sigma-\iota+i)^{\underline{i-\kappa}}$ vanishes for $\kappa>\iota$, so the matrix is triangular with diagonal $\iota!\,(2\sigma-\iota+i)!/(2\sigma)!$. Undoing the row factors gives
\[
\det\binom{2\sigma}{\sigma+\iota-\kappa}=\prod_{\iota=0}^i\frac{\iota!\,(2\sigma-\iota+i)!}{(\sigma+\iota)!\,(\sigma-\iota+i)!}=\prod_{h=0}^iD_h(\sigma),
\]
the last equality by induction on $i$ (both sides have the ratio $D_i(\sigma)$ from $i-1$ to $i$). The squared norm of $Q_i$ is the ratio of consecutive Gram determinants, $D_i(\sigma)$.

\emph{Item 2.} The polynomial $R(Z)=(1+Z)^\sigma Q_i(Z)$ has degree $\sigma+i$, and by Parseval the sum of the squared moduli of its coefficients is $\int|R|^2|\mathrm dZ|/(2\pi)=D_i(\sigma)$. For $|Z|\le1$, Cauchy--Schwarz gives $|R(Z)|^2\le(\sigma+i+1)D_i(\sigma)$. Put $Z=Y-1$.

\emph{Item 3.} If $Q_i(Z)=(Z-z_0)U(Z)$ with $|z_0|>1$, then $\tilde Q=(Z-1/\bar z_0)U$ is monic of degree $i$ and $|Z-1/\bar z_0|=|Z-z_0|/|z_0|$ on $|Z|=1$, so $\tilde Q$ has smaller norm, contradicting the minimality of the monic orthogonal polynomial. Hence $|Q_i(Z)|=\prod|Z-z_e|\le(|Z|+1)^i$.

\emph{Item 4.} $D_i(\sigma)=\prod_{h=1}^\sigma(i+\sigma+h)/(i+h)$, and $h\mapsto\log(1+\sigma/(i+h))$ decreases, so
\[
\log D_i(\sigma)=\sum_{h=1}^\sigma\log\Bigl(1+\frac\sigma{i+h}\Bigr)\le\int_0^\sigma\log\Bigl(1+\frac\sigma{i+t}\Bigr)\mathrm dt=p(i+2\sigma)-2p(i+\sigma)+p(i)=g_\sigma(i),
\]
and $g_\sigma(i)=k\,g_{\sigma/k}(i/k)$ because $p(kx)=kp(x)+kx\log k$ and $i+(i+2\sigma)-2(i+\sigma)=0$.
\end{proof}

\begin{lemma}
Let $\{a,b,c\}$ be an Euler triple with $c\ge4\cdot10^{10}$ and $\mathcal R\le803$, $d$ an extension of it, $k$ a positive multiple of $20$, and $\epsilon=10^{-5}$, $C_0$, $C_1$, $\nu$ as in Lemma~\ref{lem:e3_real}. Put $Y=X-u$,
\[
\omega=\log\frac{803}{\mathcal R},\qquad E=0.002+0.43\omega,\qquad E_\Gamma=0.002+0.02\omega,\qquad V(X)=\frac{(|Y|+1/c)^2}{|X|^{1.1}|1-X|^{1.2}} .
\]
Then $\omega\ge0$ and:
\begin{enumerate}
\item $e^{0.00001}(1-u-\epsilon)^{-0.1}\le e^{E_\Gamma}$, $e^{0.00001}(1-u-\epsilon)^{-1.2}\le e^E$ and $23u^{0.9}(1+u/2)^{-1.2}\le e^E$;
\item on $\Gamma$, with $X=u+w/c$, $\mathrm d|\nu|\le e^{T_*-kC}\mathcal R^{1.1k}e^{kE_\Gamma}(1-w^2)^k\,\mathrm dw$;
\item on $C_i$, parametrised by the angle $\theta$, $\mathrm d|\nu|\le e^{kC-T_*}V(X)^k\,\mathrm d\theta/(2\pi)$;
\item for integers $0\le j\le\mu$, $\sigma=0.45k+j$ and $0\le i<\mu-j$, with $Q^{(\sigma)}_i$ and $D_i(\sigma)$ as in Lemma~\ref{lem:n1_circle}, and every $X\in C_0\cup C_1$,
\[
V(X)^k\bigl(|Y|+\tfrac1c\bigr)^{2j}\bigl|Q^{(\sigma)}_i(Y-1)\bigr|^2\le e^{kE}(\sigma+i+1)D_i(\sigma).
\]
\end{enumerate}
\label{lem:e3_contour}
\end{lemma}

\begin{proof}
By Lemma~\ref{lem:e3_balance}, $e^\omega=803u(1-u)$, $0<u<\frac12$ and $\mathcal R\ge4$; $\mathcal R\le803$ gives $\omega\ge0$, $u(1-u)\ge1/803$, so $u>1/803$ and the smaller root $u_-$ of $u(1-u)=1/803$ is below $1/801$ (since $\frac1{801}(1-\frac1{801})>\frac1{803}$, as $800\cdot803>801^2$).

\emph{Item 1.} For $(A,B)=(0.1,0.02),(1.2,0.43)$ the function
\[
 0.00001-A\log(1-u-\epsilon)-0.002-B\log(803u(1-u))
\]
is convex on $[u_-,1/2]$. It is negative at both ends since $-\log(1-1/801-\epsilon)<0.00127$, $-\log(1/2-\epsilon)<0.694$ and $\log(803/4)>5$. For the other bound, $\log23+0.9\log u-1.2\log(1+u/2)-E$ has positive derivative $0.47/u+0.43/(1-u)-0.6/(1+u/2)$. At $1/2$ its value is
$\log23-0.9\log2-1.2\log1.25-0.002-0.43\log(803/4)<-0.03$.

\emph{Item 2.} On $\Gamma$, $|G|=(1-w^2)/c$ and $\mathrm dX=\mathrm dw/c$. Since $|w|\le1$ and $1-2u\ge0$, $X(1-X)\ge u(1-u)-\frac2c\ge(1-10^{-6})/\mathcal R$, and $1-X\ge1-u-\frac1c\ge1-u-\epsilon$. Write $|X|^{-1.1k-1}|1-X|^{-1.2k-1}=(X(1-X))^{-1.1k-1}(1-X)^{-0.1k}$. By Lemma~\ref{lem:e3_real},
\[
\mathrm d|\nu|\le\sqrt d\Bigl(1+\frac1{cd}\Bigr)^{1/2}c^{-k}\Bigl(\frac{\mathcal R}{1-10^{-6}}\Bigr)^{1.1k}(1-u-\epsilon)^{-0.1k}(1-w^2)^k\cdot\frac{\mathcal R}{\pi(1-10^{-6})c^{3/2}}\,\mathrm dw .
\]
The last factor, with $(1+1/(cd))^{1/2}$, is below $1$ since $\mathcal R\le803$ and $c\ge4\cdot10^{10}$. Also $(1-10^{-6})^{-1.1}(1-u-\epsilon)^{-0.1}\le e^{0.00001}(1-u-\epsilon)^{-0.1}\le e^{E_\Gamma}$ by item 1. This gives item 2, as $\sqrt d=e^{T_*}$.

\emph{Item 3.} By Lemma~\ref{lem:e3_real}, $\mathrm d|\nu|=\varepsilon_i|F|\varrho_i\,\mathrm d\theta/(2\pi)$ on $C_i$ (radius $\varrho_i$), and $\varepsilon_i<1/(2A\sqrt d)$ with $A=a$ at $0$ and $A=b$ at $1$. As $|G|=c|Y-\frac1c||Y+\frac1c|\le c(|Y|+\frac1c)^2$ by item 1 of Lemma~\ref{lem:e3_quad},
\[
|F|\varrho_i\varepsilon_i\le e^{kC-T_*}V(X)^k\cdot\frac{\varrho_i\sqrt c\,(|Y|+1/c)}{2A|X||1-X|} .
\]
On $C_0$ ($\varrho_0=|X|=u/2$): $|Y|\le\frac32u$, $|1-X|\ge\frac34$ and $a=cu^2-\frac1c\ge\frac34cu^2$ (item 1 of Lemma~\ref{lem:e3_quad}), so the last factor is at most $\frac{\sqrt c(1.5u+1/c)}{1.125\,cu^2}<\frac2{u\sqrt c}<\frac{2\cdot803}{2\cdot10^5}<1$. On $C_1$: $\operatorname{Re}Y\ge\epsilon>0$, so $|X|=|Y+u|\ge|Y|\ge\epsilon$ and $(|Y|+1/c)/|X|\le1+1/(c\epsilon)$; also $|1-X|\ge1-u-\epsilon>0.49$, $\varrho_1<1$ and $b>c/4$ (as $c\le2(a+b)<4b$, Lemma~\ref{lem:e3_id}), so the factor is below $12/\sqrt c<1$.

\emph{Item 4.} On $C_1$: $|Y|\ge\epsilon$ gives $(|Y|+1/c)^{2k+2j}\le|Y|^{2k+2j}(1+1/(c\epsilon))^{3.5k}\le|Y|^{2k+2j}e^{0.00001k}$, and $|X|\ge|Y|$, $|1-X|\ge1-u-\epsilon$; so by item 1 the left side is at most $e^{kE}|Y|^{0.9k+2j}|Q^{(\sigma)}_i(Y-1)|^2=e^{kE}|Y^{\sigma}Q^{(\sigma)}_i(Y-1)|^2$, and $|Y-1|=1-\epsilon\le1$ with item 2 of Lemma~\ref{lem:n1_circle} gives the claim. On $C_0$: for $X=\frac u2e^{i\theta}$ and $\gamma=\cos\theta$, $|Y|^2=\frac54u^2-u^2\gamma$ and $|1-X|^2=1+\frac{u^2}4-u\gamma$, and the derivative of $|Y|^2/|1-X|^2$ in $\gamma$ has the sign of $-u^2(1-u)(1-\frac u4)<0$; so $|Y|$ and $|Y|/|1-X|$ are largest at $X=-u/2$, where they equal $\frac32u$ and $\frac32u/(1+\frac u2)$. As $|Y|\ge u/2$, $(|Y|+\frac1c)^2\le(1+\frac2{cu})^2|Y|^2$, and writing $|Y|^2|1-X|^{-1.2}=|Y|^{0.8}(|Y|/|1-X|)^{1.2}$,
\[
V\le\Bigl(1+\frac2{cu}\Bigr)^2\frac{(1.5u)^2}{(u/2)^{1.1}(1+u/2)^{1.2}}\le\frac{5u^{0.9}}{(1+u/2)^{1.2}};
\] also $|Y|+\frac1c<1$ and $|Y-1|\le1+\frac32u\le1.75$, so $|Q^{(\sigma)}_i(Y-1)|\le2.75^i$ by item 3 of Lemma~\ref{lem:n1_circle}. Since $i<\mu=0.75k$, the square of this bound is at most $2.75^{1.5k}$. Also $D_i(\sigma)=\prod_{h=1}^\sigma(i+\sigma+h)/(i+h)\ge1$ by the proof of item 4 of Lemma~\ref{lem:n1_circle}. Now $5\cdot2.75^{1.5}<23$, so item 1 gives the claim.
\end{proof}

\subsection{The comparison and the choice of the degree} \label{subsec:mom_degree}

Splitting the integral by the number of variables on the segment and keeping the largest term gives one inequality between $T_*/k$, $C$ and $\mathcal R$, in which a concave profile function $A$ appears; its tangent at $v=0.375$ closes the argument.

\begin{lemma}
Let $\{a,b,c\}$ be an Euler triple with $c\ge4\cdot10^{10}$ and $\mathcal R\le803$, let $d$ be an extension of it, and let $k\ge160$ be a multiple of $20$. With $p$ and $g_\chi$ as in Lemma~\ref{lem:n1_circle} and $E$ as in Lemma~\ref{lem:e3_contour}, put $f(t)=g_1(t)-2(t+1)\log2$ and
\[
A(v)=\int_0^vf(t)\,\mathrm dt+\int_0^{0.75-v}g_{0.45+v}(t)\,\mathrm dt\qquad(0\le v\le0.75).
\]
Then there is $v\in[0,0.75]$ with
\[
\begin{aligned}
0\le{}&(2v-0.75)\Bigl(\frac{T_*}k-C\Bigr)+1.1v\log\mathcal R-v^2C\\
&+0.0225C+0.005\log\frac2{\mathcal R}+0.6614\log2+A(v)\\
&+0.75E-0.41v\omega+\frac{8+0.75\log(1.2k+1)+3.1C}k .
\end{aligned}
\]
\label{lem:e3_compare}
\end{lemma}

\begin{proof}
By Lemma~\ref{lem:e3_momrank} the moment matrix has a nonzero $\mu\times\mu$ minor $\mathcal D$, bounded below by Lemma~\ref{lem:e3_finite} and above by Lemma~\ref{lem:e3_real}. We split the upper bound according to the number $j$ of variables on the cut, bound each part with orthogonal polynomials (the Gegenbauer polynomials for the variables on the cut, and the polynomials of the weight $|1+Z|^{2\sigma}$ on the unit circle for the variables on $C_0\cup C_1$), and keep the largest part; it fixes $v=j/k$.

\emph{Splitting.} In the bound of Lemma~\ref{lem:e3_real} each variable runs over $\Gamma\cup C_0\cup C_1$. Expanding and using symmetry, the integral is $\sum_{j=0}^\mu\binom\mu j I_j$, where $I_j$ has $j$ variables on $\Gamma$ and $l=\mu-j$ on $\mathcal C=C_0\cup C_1$ (empty determinants, empty products and $l^l$ for $l=0$ are $1$); and $\binom\mu j/\mu!=1/(j!\,l!)$. With $X=u+w/c$ on $\Gamma$, the Vandermonde of the cut variables is $c^{-j(j-1)/2}\Delta(w)$, and each cross difference satisfies $|X_\iota-X_\kappa|=|Y_\kappa-w_\iota/c|\le|Y_\kappa|+1/c$ for $X_\kappa\in\mathcal C$, where $Y=X-u$. Hence $|\mathcal D|\le2\cdot4^{2\mu}\sum_jW_j$ with
\[
\begin{aligned}
W_j={}&c^{-j(j-1)}\cdot\frac1{j!}\int_{\Gamma^j}\Delta(w)^2\prod\mathrm d|\nu|\\
&\cdot\frac1{l!}\int_{\mathcal C^l}|\Delta(X_{\rm circ})|^2\prod_\kappa\bigl(|Y_\kappa|+\tfrac1c\bigr)^{2j}\mathrm d|\nu|(X_\kappa).
\end{aligned}
\]

\emph{The cut.} By item 2 of Lemma~\ref{lem:e3_contour} and Lemma~\ref{lem:n1_jacobi}, the cut factor is at most
\[
\bigl(e^{T_*-kC}\mathcal R^{1.1k}e^{kE_\Gamma}\bigr)^j\prod_{i<j}J_i .
\]

\emph{The circles.} Let $\sigma=0.45k+j$ (an integer) and $Q_i=Q^{(\sigma)}_i$. Since $Y-1=X-u-1$, $\Delta(X_{\rm circ})=\det(Q_i(Y_\kappa-1))_{i<l,\,\kappa\le l}$. By item 3 of Lemma~\ref{lem:e3_contour}, $\mathrm d|\nu|\le e^{kC-T_*}V^k\mathrm d\theta/(2\pi)$ on $\mathcal C$. By Hadamard's inequality applied to the rows of the matrix $\bigl(Q_i(Y_\kappa-1)\,V(X_\kappa)^{k/2}(|Y_\kappa|+\frac1c)^j\bigr)$ and item 4 of Lemma~\ref{lem:e3_contour}, the integrand is at most $e^{l(kC-T_*)}\prod_{i<l}\bigl(l\,e^{kE}(\sigma+i+1)D_i(\sigma)\bigr)$, and $\mathcal C$ has total mass $2$ for $\mathrm d\theta/(2\pi)$. So the circle factor is at most $e^{l(kC-T_*)}e^{lkE}\frac{2^ll^l}{l!}\prod_{i<l}(\sigma+i+1)D_i(\sigma)$.

\emph{The $j$-term.} As $j-l=2j-\mu$ and $j+l=\mu$,
\[
\begin{aligned}
2\cdot4^{2\mu}W_j\le{}&2\cdot4^{2\mu}\exp\bigl((2j-\mu)(T_*-kC)+1.1kj\log\mathcal R-j(j-1)C+k\mu E-0.41kj\omega\bigr)\\
&\cdot\frac{2^ll^l}{l!}\prod_{i<j}J_i\prod_{i<l}(\sigma+i+1)D_i(\sigma).
\end{aligned}
\]
Choose $j$ with $W_j$ largest, so $|\mathcal D|\le2(\mu+1)4^{2\mu}W_j$, and put $v=j/k\in[0,0.75]$.

\emph{Estimates.} By Lemma~\ref{lem:n1_jacobi} and item 4 of Lemma~\ref{lem:n1_circle}, $\log J_i\le\log4-(i+k)\log4+kg_1(i/k)$, so $\sum_{i<j}\log J_i\le j\log4+k\sum_{i<j}f(i/k)$. The functions $f$ and $g_\chi$ decrease (their derivatives are $\log\frac{t(t+2)}{4(t+1)^2}<0$ and $\log\frac{t(t+2\chi)}{(t+\chi)^2}<0$), with $f(0)=0$, $f(0.75)>-2.1$ and $0\le g_\chi\le g_\chi(0)=2\chi\log2\le2.4\log2$ (the lower bound because $p$ is convex) for $\chi=0.45+v\le1.2$. Comparing sums of decreasing functions with integrals,
\[
\begin{gathered}
k\sum_{i<j}f(i/k)\le k^2\int_0^vf+2.1k,\\
\sum_{i<l}\log D_i(\sigma)\le k\sum_{i<l}g_{0.45+v}(i/k)\le k^2\int_0^{0.75-v}g_{0.45+v}+2.4k\log2 .
\end{gathered}
\]
Further $\sigma+i+1\le \sigma+l=1.2k$, so $\sum_{i<l}\log(\sigma+i+1)\le0.75k\log(1.2k+1)$; $\log\bigl(2(\mu+1)4^{2\mu}(2e)^l4^j\bigr)<4k$ since $l^l/l!\le e^l$, $\log(2(\mu+1))<0.5k$ and $1.5\log4+0.75\log(2e)<3.35$; and $jC+\mu\log(2c^3)<3.1kC$. Combining with Lemma~\ref{lem:e3_finite}, dividing by $k^2$ and collecting the errors ($4+2.1+2.4\log2<8$) gives the statement.
\end{proof}

\begin{lemma}
With $p(t)=t\log t$, $g_\chi(t)=p(t)+p(t+2\chi)-2p(t+\chi)$, $f(t)=g_1(t)-2(t+1)\log2$ and $A(v)=\int_0^vf+\int_0^{0.75-v}g_{0.45+v}$ for $0\le v\le0.75$:
\[
A''(v)=\log\frac{v(v+2)}{4(v+1)^2}+\log\frac{(1.65+v)(0.75-v)}{16(0.45+v)^2}<0\quad(0<v<0.75),
\]
$A(0.375)<0.0675$ and $-1.269<A'(0.375)<-1.268$. Consequently $A(v)\le0.068-1.269(v-0.375)$ for $0\le v\le0.75$.
\label{lem:n1_profile}
\end{lemma}

\begin{proof}
Let $P(t)=\frac{t^2}2(\log t-\frac12)$ for $t>0$ and $p(0)=P(0)=0$ by continuity, so $P'=p$ on $[0,\infty)$. With $\chi=0.45+v$ the upper limit is $0.75-v$, and $0.75-v+\chi=1.2$, $0.75-v+2\chi=1.65+v$, so
\[
\Phi(v):=\int_0^{0.75-v}g_{0.45+v}=P(0.75-v)+P(1.65+v)-2P(1.2)-P(0.9+2v)+2P(0.45+v).
\]
Hence $\Phi'(v)=-p(0.75-v)+p(1.65+v)-2p(0.9+2v)+2p(0.45+v)$ and, with $p'(t)=\log t+1$ and $\log(0.9+2v)=\log2+\log(0.45+v)$, $\Phi''(v)=\log\frac{(0.75-v)(1.65+v)}{16(0.45+v)^2}$. Also $\int_0^vf=P(v)+P(v+2)-2P(v+1)-P(2)+2P(1)-(v^2+2v)\log2$ and $\frac{\mathrm d^2}{\mathrm dv^2}\int_0^vf=f'(v)=\log\frac{v(v+2)}{(v+1)^2}-\log4$. This is the formula for $A''$. Both logarithms are negative: $v(v+2)<(v+1)^2$, and $(0.75-v)(1.65+v)\le1.2^2<16\cdot0.45^2$.

At $v=\frac38$, rational enclosures of the logarithms (by the series $\log\frac{1+h}{1-h}=2\sum_{n\ge0}\frac{h^{2n+1}}{2n+1}$, $0\le h<1$, with the geometric bound for its tail, after reduction of the argument to $[1,2]$ by powers of $2$) give
\[
\begin{aligned}
-1.095345&<f(v)<-1.095344,& -0.173383&<\Phi'(v)<-0.173382,\\
-0.235107&<\int_0^vf<-0.235106,& 0.302517&<\Phi(v)<0.302518,
\end{aligned}
\]
so $0.067410<A(0.375)<0.067412$ and $-1.268728<A'(0.375)<-1.268726$. By concavity, $A(v)\le A(0.375)+A'(0.375)(v-0.375)$. For $v\ge0.375$ this is at most $0.0675-1.268(v-0.375)\le0.068-1.269(v-0.375)$, since $0.001(v-0.375)\le0.000375$. For $v<0.375$ it is at most $0.0675-1.269(v-0.375)$, since $A'(0.375)>-1.269$.
\end{proof}

\begin{lemma}
Suppose an Euler triple admits an irregular extension, $\mathcal R\le803$, and either $r\ge10^{10}$ or $c\ge10^{12}$. Put
\[
 h=\log\mathcal R,\quad \omega=\log803-h,\quad
 \Theta=\tfrac{11}8 C-0.55h+0.6345+0.205\omega .
\]
Then $c\ge4\cdot10^{10}$, $C>\min(23.02+h,27.63)$, $0<\Theta<1.42C$. Any multiple $k$ of $20$ nearest to $T_*/\Theta$ satisfies
\[
 k\ge k_0:=160+44(\mathcal R-8)_+,\qquad |T_*/k-\Theta|\le14.2C/k ,
\]
where $x_+=\max(0,x)$.
\label{lem:e3_scale}
\end{lemma}

\begin{proof}
By Lemma~\ref{lem:e3_id}, $c\ge4r$. By Lemma~\ref{lem:e3_balance}, $4\le\mathcal R\le803$ and $C-h=\log(r-1/c)$. Thus $C>24.4$ and $C>\min(23.02+h,27.63)$. With $\omega<5.31$ this gives $0<\Theta<1.42C$.

Take the indices of \cite[Lemma~5.1]{locbib:HeTogbe2026Finite}. Since $\beta>s>c/\mathcal R$, $x>\beta^{2m}/4$ by Lemma~\ref{lem:e3_pell} and $x^2<2cd$,
\[
 T_*>2m(C-h)-2C .
\]
By the same lemma, $32m^5>cC>4\cdot10^{10}\cdot24>32\cdot124^5$. For $\mathcal R\le8$ we have $C-h>0.91C$, so $k>(248\cdot0.91-2)/1.42-10>147$, whence $k\ge160$.

For $\mathcal R\ge8$, Lemma~\ref{lem:e3_balance} gives $q>\mathcal R-4$ as $\mathcal R/(cr)<1$. By Lemma~\ref{lem:e3_pell}, $m>2q\xi>2(\mathcal R-4)(C-h)$ since $\alpha>r>c/\mathcal R$. Also
\[
 \frac{(C-h)^2}{C}>
 \min\left(\frac{23.02^2}{23.02+6.69},\frac{(27.63-6.69)^2}{27.63}\right)>15.7
\]
by monotonicity in $C>h$ and $h<6.69$. Hence $k>(4\cdot15.7(\mathcal R-4)-2)/1.42-10>44(\mathcal R-4)-12>k_0$. Finally $|T_*-k\Theta|\le10\Theta$ gives the rounding bound.
\end{proof}

\begin{prop}
If an Euler triple with $r\ge10^{10}$ or $c\ge10^{12}$ has an irregular extension, then $\mathcal R=c^2/(cr-1)>803$.

\label{prop:e3_moment}
\end{prop}

\begin{proof}
Assume $\mathcal R\le803$. Take $k,\Theta,h,\omega,k_0$ as in Lemma~\ref{lem:e3_scale}, and set $\tau=T_*/k-\Theta$. For $v$ supplied by Lemma~\ref{lem:e3_compare}, put $w=v-3/8$. Use the tangent estimate $A(v)\le0.068-1.269w$ of Lemma~\ref{lem:n1_profile}. The saving $-0.41v\omega$ from the segment shifts the slope by $-0.41\omega$. The term $0.205\omega$ in $\Theta$ cancels it, and the other terms of $\Theta$ cancel the remaining terms linear in $w$, so that only $2\tau w$ is left. Indeed $2v-0.75=2w$ and $E=0.002+0.43\omega$, so collecting terms gives
\[
\begin{aligned}
0.118125C\le{}&-Cw^2+2\tau w+0.4075\log803+0.6664\log2+0.0695\\
&-0.23875\omega+\frac{8+0.75\log(1.2k+1)+3.1C}{k}.
\end{aligned}
\]
The quadratic costs at most $\tau^2/C\le14.2^2C/k^2$. Both this bound and the fraction decrease in $k$. Their sum is below $5C/k_0$, since for $160\le y\le35140$ we have
\[
 3.1+\frac{14.2^2}{y}+\frac{8+0.75\log(1.2y+1)}{24.4}<5
\]
by convexity in $\log y$ and substitution at the two ends. Consequently
\[
 \left(0.118125-\frac5{k_0}\right)\min(23.02+h,27.63)
 <3.257-0.23875(\log803-h).
\]
Here $0.4075\log803+0.6664\log2+0.0695<3.257$. Up to $h=\log8$ the left side minus the right decreases. From there it is concave. Indeed $\psi(h)=1/(44e^h-192)$ satisfies $\psi''\ge-\psi'>0$, so $\psi(h)(23.02+h)$ is convex. The left side is the minimum of the two concave functions obtained by taking either argument of the minimum. At $\mathcal R=8$ the left side exceeds $2.180$ and the right side is below $2.16$. At $\mathcal R=803$ the left side exceeds $3.259$ and the right side is $3.257$. This is impossible.

\end{proof}

We can now prove the result on Euler triples.

\begin{thm}
If the Euler triple $a<b<c=a+b+2r$ has an irregular extension, then
\[
 r<10^{10},\qquad c<10^{12}.
\]

\label{thm:e3_euler}
\end{thm}

\begin{proof}
Suppose $r\ge10^{10}$ or $c\ge10^{12}$. Then $q<800$, by Proposition~\ref{prop:e3_ratio} when $c\ge10^{12}$ and directly otherwise since $c>b=q\sqrt{r^2-1}>q(r-1)$. As $cr>10^3$, we get $\mathcal R<803$ by Lemma~\ref{lem:e3_balance}, contrary to Proposition~\ref{prop:e3_moment}.
\end{proof}

\section{The two finite tests} \label{sec:tests}

It remains to decide the triples that the preceding sections leave: the Euler triples with $r<10^{10}$ and $c<10^{12}$ (Theorem~\ref{thm:e3_euler}) and the triples listed in Corollary~\ref{cor:e3_prune}; in both cases $b>4000$ by Lemma~\ref{lem:ht2_lem_irr}. In the second rule of the list $\mathcal N$ below we take both children without the inequality of Corollary~\ref{cor:e3_prune}, which only enlarges the list. The list $\mathcal N$ is enumerated from the Euler triples by taking children (Lemma~\ref{lem:n2_paths}). An irregular extension of a target gives, at one of its seeds, a coincidence with $0<n<m<2n$ and $m<5\cdot10^8$ (Lemma~\ref{lem:e3_ecap}, Theorem~\ref{thm:e3_c86}); for each seed the strip of Lemma~\ref{lem:e3_strip} leaves at most two pairs in this range to compare, and one common modulus then decides all comparisons, unless two compared terms are congruent, which would be inconclusive.

\subsection{Euler triples below the cutoff} \label{subsec:tests_euler}

For the Euler triples with $c<10^{12}$, which Theorem~\ref{thm:e3_euler} leaves, the bound for the fourth element of Section~\ref{sec:fourthel} bounds the index.

\begin{lemma}
For an irregular extension of an Euler triple $a<b<c$ with $b>4000$ and $c<10^{12}$, every index system $(\lambda,l,m,n)$ of the extension satisfies $0<n<m<2n$ and $2m<10^9$.

\label{lem:e3_ecap}
\end{lemma}

\begin{proof}
By \cite[Lemma~5.1]{locbib:HeTogbe2026Finite} an index system exists. For any such system the last two defining identities give $V_m=W_n=z$ for the type I seed of sign $\lambda$. Thus Lemma~\ref{lem:e3_coinc} gives $0<n<m<2n$ and
\[
 m\log(4ac)<T+2\log c,\qquad T=\log(2\sqrt d).
\]
Apply Proposition~\ref{prop:e3_height} with $\Xi=60$ since $c<10^{12}$. The quotient $T/w^2$ increases in $T>0$, as $w=1$ up to $6\cdot10^{10}$ and afterwards $Tw'=1/12$. Therefore $T<4.75\cdot10^9$ since $170000\cdot60^{5/2}<4.75\cdot10^9$. As $\log(4ac)>\log16000>9.6$, we get $m<(4.75\cdot10^9+60)/9.6<5\cdot10^8$.
\end{proof}

\subsection{A line in a rational strip} \label{subsec:tests_strip}

For a fixed triple the ratio $\vartheta=\log\beta/\log\gamma$ is common to all seeds. Given an integer $U$, a single rational approximation to $\vartheta$ places every coincidence of a seed with $0<n<m<2n$ and $m<U$ on one line, on which there can be many lattice points. The traces of the two unit powers separate successive translates on the line, while the error allowed by Lemma~\ref{lem:e3_coinc} decreases exponentially with the index; so, once the first point is set aside, at most one translate needs to be tested. The bound $U$ comes from Lemma~\ref{lem:e3_ecap} for the Euler triples with $c<10^{12}$ and from Theorem~\ref{thm:e3_c86} for the triples that are not Euler.

\begin{lemma}
Fix a Diophantine triple $a<b<c$ with $b>4000$, a seed as in Definition~\ref{def:e3_seed} and an integer $5\cdot10^8\le U\le2^{32}$. Write $\vartheta=B_a/B_b$, $\theta=\log(\omega_0)/B_b$. Take rationals $A,F$ with
\[
 |A-\vartheta|\le1/(1024U^2),\qquad |F-\theta|\le1/(1024U).
\]
Choose coprime positive integers $p_0,q_0$ with $q_0\le16U$ and $|q_0A-p_0|\le1/(16U)$. Use the same $A,p_0,q_0$ for all seeds of this triple. Every coincidence with $0<n<m<2n$, $m<U$ lies in the rational strip
\[
 |jA-k+F|<1/(256U)
\]
on the line $p_0j-q_0k=\ell_0$, where $\ell_0$ is the unique integer with $|\ell_0+q_0F|<1/4$. If there is no such integer there are no pairs.

On this line write $(j,k)=(j_0,k_0)+\nu(q_0,p_0)$, taking $j_0\ge6$ least. Keep only integers $\nu$ satisfying the strip and $j=2m+\epsilon$, $k=2n+\epsilon$ with integers $0<n<m<2n$, $m<U$ and $\epsilon$ fixed by the seed. Of these retain $\nu=0$ if present. If just one positive integer survives, retain it too. If several survive, put $D_s=q_0B_a-p_0B_b$ and take a rational $R_s$ within $1/8$ of
\[
 -(j_0B_a-k_0B_b+\log\omega_0)/D_s.
\]
Retain only those positive $\nu$ with $|\nu-R_s|<1/4$. The resulting \textbf{retained pairs} $(m,n)$ number at most two and include every coincidence in the stated range.
\label{lem:e3_strip}
\end{lemma}

\begin{proof}
Such $p_0,q_0$ exist by the pigeonhole principle applied to the first $16U+1$ multiples of $A$ starting at zero, reducing the fraction. We have $\vartheta>1/2$ since $\beta^2>4ac$ and $\gamma<3c$. The same choice can be found with the Euclidean algorithm by taking the last convergent of $A$ with denominator at most $16U$ (adjacent convergents straddle $A$ and differ by the reciprocal product of their denominators).

Here $6\le j<2U$ and $\gamma>\beta>2\sqrt{4000}>120$. By Lemma~\ref{lem:e3_coinc} the strip error is less than $3/(1024U)+120^{-10}/B_b<1/(256U)$ since $U\le2^{32}$. Consequently
\[
 |p_0j-q_0k+q_0F|\le j|p_0-q_0A|+q_0|jA-k+F|<1/8+1/16 .
\]
Thus a single integer $\ell_0$ suffices. In fact every point of the strip in the indicated range lies on this line, and since $p_0,q_0$ are coprime its integral points are $(j_0,k_0)+\nu(q_0,p_0)$ with $\nu\in\mathbb Z$. All strip and range restrictions are linear in $\nu$, and parity gives at most a residue class modulo two.

The two numbers $\beta^{q_0},\gamma^{p_0}$ have distinct even integral traces. Otherwise they would coincide, being greater than one and of norm one, whereas they are irrational in distinct quadratic fields (the two radicands have product of square class $ab$). Their difference in absolute value is therefore greater than two, since $x+x^{-1}$ has derivative in $(0,1)$ for $x>1$. It follows that
\[
 |D_s|>\beta^{-q_0},
\]
since $|D_s|\le\beta^{-q_0}$ would give $|\beta^{q_0}-\gamma^{p_0}|\le\beta^{q_0}(\exp(|D_s|)-1)<2$. For $\nu\ge1$ a coincidence has $j\ge6+q_0$, so
\[
 |j_0B_a-k_0B_b+\log\omega_0+\nu D_s|<\beta^{-10-2q_0}<|D_s|/8 .
\]
Thus $|\nu-R_s|<1/4$ whenever the last comparison is needed. There is at most one such integer. Since $j\ge6$ for every coincidence in the range, $\nu$ cannot be negative. This proves the rule. All the indicated enclosures can be obtained by rational arithmetic: use bisection for radicals and for a positive rational argument $x$ use $2\sum_{i\ge0}v^{2i+1}/(2i+1)$ with $v=(x-1)/(x+1)$ and the geometric tail bound for $\log x$. If $R_s$ is needed, refine the enclosures until the stated accuracy follows. This terminates since $D_s\ne0$.
\end{proof}

\subsection{The two lists and a common modulus} \label{subsec:tests_lists}

\begin{definition}
A target is a Diophantine triple $a<b<c$ with $b>4000$ on one of the following lists. The smaller-pair root is the positive square root of one plus the product of the two smallest members.
\begin{description}
\item[$\mathcal E$] For $2\le r<10^{10}$ and every positive divisor $a<r$ of $(r-1)(r+1)$ put
\[
 b=(r^2-1)/a,\qquad c=a+b+2r .
\]
Keep $c<10^{12}$.
\item[$\mathcal N$] Use the children of Definition~\ref{def:chi_and_eul}. Keep $4ab<c<10^{86}$. From every Euler parent of smaller-pair root $u<2\cdot10^8$ take its three children. From every non-Euler parent with the same bound on $u$ take the two children retaining its largest member. From every triple of smaller-pair root below $10^6$ take the three grandchildren whose second step retains the smaller pair. Use ancestors with largest member below $10^{86}$.
\end{description}
The condition $b>4000$ and the displayed bounds on $c$ apply to the output triples. The parent ranges do not impose these lower bounds.

\label{def:e3_cases}
\end{definition}

\begin{definition}
Fix an integer $5\cdot10^8\le U\le2^{32}$. On each list of Definition~\ref{def:e3_cases} use both signs in Definition~\ref{def:e3_seed}. Use type I on $\mathcal E$ and both types on $\mathcal N$. The \textbf{test} on a list passes if there is no equality $V_m=W_n$ at any of its targets and seeds for integers
\[
 0<n<m<2n,\qquad m<U .
\]
The two tests are denoted by $\mathcal E(U)$ and $\mathcal N(U)$.
\label{def:e3_tests}
\end{definition}

\begin{lemma}
For $X\ge2$, $L>0$, all Diophantine triples of smaller-pair root at most $X$ and largest member at most $\exp L$ are enumerated by starting at the Euler triples within these bounds and taking the three children recursively, pruning at either bound. Their number is
\[
 O\!\left(X(1+\log X)(1+\log X+L)\right)
\]
with absolute implied constant. Explicitly there are fewer than $2^{50}$ nodes when $X=2^{32}$ and $\exp L=2^{448}$.

Every child is non-Euler and its descent is its parent. Below an Euler start of root $\rho$, every step $Y\mapsto Y'$ satisfies $s(Y')>(5\rho/3)s(Y)$, where $s(Y)$ is the root of the pair of smallest and largest members. The two children changing the smaller pair have smaller-pair root at least $s(Y)$. The number $E(X)$ of Euler starts of root at most $X$ without a height bound satisfies
\[
 E(X)\le\sum_{p<X}v(p)\lfloor X/p\rfloor ,
\]
where $v(p)$ counts the solutions of $r^2\equiv1\pmod p$ modulo $p$.

\label{lem:n2_paths}
\end{lemma}

\begin{proof}
For $Y=\{a,b,c\}$ with $a<b<c$, write $r=\sqrt{ab+1}$ and $s(Y)=\sqrt{ac+1}$. By Lemma~\ref{lem:reg_ext_dio} the children are triples, with new largest member $d_+>(4r^2-3)c$. By symmetry of the regularity equation the discarded member is the smaller root for the child. It is positive, so by parts 3 and 4 of Lemma~\ref{lem:reg_ext_dio} the child is non-Euler and its descent is $Y$. Conversely every non-Euler triple is reached from its descent by Theorem~\ref{thm:can_des_tog}. Neither the smaller-pair root nor the largest member decreases along a child step. Thus pruning loses no triple within the bounds, and the uniqueness of the parent ensures that each is reached just once. This is the usual descent tree of \cite[Section~4]{bib:he2016h}.

The number $E(X)$ of Euler starts ignoring height is at most
\[
 X\sum_{p\le X}\frac{\tau(p)}p\le X(1+\log X)^2 ,
\]
where $\tau$ counts divisors. Indeed for smaller pair $p<q$ and root $\rho$, $p<\rho$ and $p\mid \rho^2-1$. There are at most $\tau(p)$ square roots of unity modulo $p$ by prime powers and the Chinese remainder theorem (at most two for odd prime powers and at most four for $2^j$ with $j\ge3$, one and two for $j=1,2$). Each residue occurs at most $\lfloor X/p\rfloor$ times for $p<\rho\le X$ and $q$ is then determined. This also enumerates the starts, for instance by factoring $(\rho-1)(\rho+1)$ for each root and taking every divisor below $\rho$.

Group nodes into maximal paths retaining the smaller pair. A path starts at an Euler triple or at one of the two other children, each of root at least $s(Y)$ for parent $Y$. Fix an Euler start of root $\rho$. Along every step to $Y'$,
\[
 s(Y')^2>(4\rho^2-3)(s(Y)^2-1)+1,\qquad
 s(Y')>(5\rho/3)s(Y),
\]
since initially $s\ge\rho+1\ge3$. At depths zero and one there are at most three path starts per Euler start. A node $Y$ at depth $j\ge1$ below the start has $s(Y)>\rho(5\rho/3)^j$, and there are at most $3^j$ such nodes. Thus at most $2\cdot3^j$ later path starts arise at depth $j+1$, each of root greater than $\rho(5\rho/3)^j$. For the later starts of root $\le X$, bound the indicator at each of the two side children of $Y$ by $X/s(Y)$. Their total per Euler start is at most
\[
 \frac{2X}{\rho}\sum_{j\ge1}\left(\frac{9}{5\rho}\right)^j\le36X/\rho^2.
\]
The sum of $\rho^{-2}$ over all Euler starts converges by the bound on $E$ and dyadic summation. Thus the number of path starts of root at most $X$ is $O(X(1+\log X)^2)$.

On a path of root $r$ the largest member grows by a factor exceeding $4r^2-3>r^2$ per step. Thus the number of nodes is at most $1+L/(2\log r)$ on this path. Split the starts at $\sqrt X$, using $\log r\ge\log2$ below that point, to get the stated bound.

For the stated numerical cutoffs,
\[
 \sum_{\rm Euler}\rho^{-2}=\int_1^\infty2 E(t)t^{-3}\,dt
 \le 2\int_1^\infty(1+\log t)^2t^{-2}\,dt=10 .
\]
Thus there are at most $3E(X)+360X<2^{11}X$ path starts. Each path has at most $128$ nodes since $4r^2-3\ge13$ and $13^{128}>2^{448}$.
\end{proof}

\begin{lemma}
Before any exclusions the divisor enumeration of $\mathcal E$ in Definition~\ref{def:e3_cases} produces fewer than $3.13\cdot10^{12}$ triples, without repetition.
\label{lem:e3_ecount}
\end{lemma}

\begin{proof}
For $a\mid r^2-1$ with $a<r$, we have $a<b$ and $ab+1=r^2$. Conversely $a<b$ forces $a<r$ and the triple fixes $r,a$. Use the bound for Euler starts from Lemma~\ref{lem:n2_paths} at $X=10^{10}$. The number of roots of unity of order dividing two modulo $a$ is at most the divisor count $\tau(a)$ by the prime-power counts there. Thus the number of triples is at most
\[
 X\sum_{a\le X}\frac{\tau(a)}a=X\sum_{u\le X}\frac1u\sum_{v\le X/u}\frac1v
 \le X\sum_{u\le X}\frac{1+\log(X/u)}u
 \le X\left(1+2\log X+\tfrac12\log^2 X\right).
\]
The last step bounds the decreasing summand by its first term plus its integral. This is less than $313X$ since $\log X<23.03$.
\end{proof}

\begin{thm}
Let $5\cdot10^8\le U\le2^{32}$ be an integer. For the two lists of Definition~\ref{def:e3_cases} and the seeds specified in Definition~\ref{def:e3_tests}, fix any admissible strip data as in Lemma~\ref{lem:e3_strip}. The following are equivalent.
\begin{enumerate}
\item Every Diophantine quadruple $a<b<c<d$ satisfies
\[
 d=a+b+c+2abc+2\sqrt{(ab+1)(ac+1)(bc+1)} .
\]
\item Both tests $\mathcal E(U)$ and $\mathcal N(U)$ pass.
\item There exists a single integer $2\le M_0<2^{128}$ such that, for every retained pair on either list,
\[
 V_m\not\equiv W_n\pmod{M_0} .
\]
\end{enumerate}
There are at most four final comparisons per Euler target and eight per non-Euler target. If both tests pass, fewer than a fraction $2^{-22}$ of the primes below $2^{128}$ fail as a common modulus.

\label{thm:e3_reduce}
\end{thm}

\begin{proof}
Suppose there is an irregular extension. By Lemma~\ref{lem:ht2_lem_irr}, $b>4000$. If the triple is Euler, Theorem~\ref{thm:e3_euler} gives the two size restrictions on $\mathcal E$. It occurs there since $a<r$, $ab=r^2-1$. Use the type I seed of \cite[Lemma~5.1]{locbib:HeTogbe2026Finite}. By Lemma~\ref{lem:e3_ecap}, $0<n<m<2n$ and $m<5\cdot10^8$. Hence $\mathcal E(U)$ fails.

Otherwise Corollary~\ref{cor:e3_prune} places the triple on $\mathcal N$. For a non-Euler parent this list includes both children retaining the largest member without requiring the additional inequality involving $N_*$. Its ancestors are enumerated by Lemma~\ref{lem:n2_paths}. The representation in Theorem~\ref{thm:e3_ncap} has $0<n<m<2n$ and by Theorem~\ref{thm:e3_c86} has $m<490\cdot10^6$. Thus $\mathcal N(U)$ fails. Conversely, every equality counted by either test yields an irregular extension by Lemma~\ref{lem:e3_coinc}.

By Lemma~\ref{lem:e3_strip} at most two pairs per seed need comparison and no coincidence is discarded. An equality defeats every modulus. In the absence of equalities form, only for this argument, the product $P$ of the absolute differences at all retained pairs, with empty product one. There are fewer than $2^{42}$ Euler targets by Lemma~\ref{lem:e3_ecount}. By Lemma~\ref{lem:n2_paths} fewer than $2^{50}$ ancestors suffice for the second list since $2\cdot10^8<2^{32}$ and $10^{86}<2^{448}$. Each contributes at most six targets, counting repetitions. Hence there are fewer than $4\cdot2^{42}+48\cdot2^{50}<2^{56}$ comparisons.

The coefficients $H_a,H_b$ and their conjugates have modulus below $2c^2$ by Definition~\ref{def:e3_seed}, and $\beta,\gamma<3c$. Averaging each Pell expression with its conjugate gives $|V_m-W_n|<4c^2(3c)^{2U-1}<2(3c)^{2U+2}$. Since $3c<2^{448}$ throughout,
\[
 1\le P,\qquad \log_2 P<2^{56}(1+448(2U+2))<2^{98}.
\]
Thus fewer than $2^{98}$ primes divide $P$. There are more than $2^{120}$ primes below $N=2^{128}$, since
\[
 2^N/(N+1)\le\binom{N}{N/2}\le N^{\pi(N)}.
\]
Indeed each power of a prime contributes at most one to the valuation by the factorial formula, so the prime part is at most $N$. This proves both the existence and the fraction bound. Neither constructing $P$ nor proving primality of a successful modulus is necessary.
\end{proof}

With $U=2^{32}$ this is the equivalence used in the proof of Theorem~\ref{thm:p2_regular}.

\appendix

\section{Numerical verification} \label{sec:numerics}

We use the third assertion of Theorem~\ref{thm:e3_reduce} with
\[
 U=2^{32},\qquad M_0=2^{128}-159.
\]
It suffices to show that $V_m\not\equiv W_n\pmod{M_0}$ for every pair retained by Lemma~\ref{lem:e3_strip} on either list. A congruence would require a further comparison of the two integers.

\emph{Enumeration.} We factor $r-1$ and $r+1$ by a segmented sieve and add the exponents of their only possible common prime, $2$. For each positive divisor $a<r$ of their product we form
\[
 b=(r^2-1)/a,\qquad c=a+b+2r.
\]
For $\mathcal E$ we take $2\le r<10^{10}$ and retain the triples with $b>4000$ and $c<10^{12}$. For $\mathcal N$ we start with \emph{all} the Euler triples obtained for $2\le r<2\cdot10^8$ and traverse their descent trees as in Lemma~\ref{lem:n2_paths}: a triple is used as a parent only if the root of its smaller pair is below $2\cdot10^8$, all three of its children are visited, and a branch is discarded as soon as its largest member reaches $10^{86}$. At each parent we form the targets of Definition~\ref{def:e3_cases}: the three children of an Euler parent; the two children retaining the largest member of a non-Euler parent; and, when the root of the smaller pair of the parent is below $10^6$, the three grandchildren specified there, even when the intermediate child has root at least $2\cdot10^8$. We impose $b>4000$ and $4ab<c<10^{86}$ only on the output triples, and we count each occurrence of a target.

\emph{Retained pairs.} We use both signs of type I on $\mathcal E$ and both signs of types I and II on $\mathcal N$. The computation is made by a program written in C. For each triple we enclose $B_a$ and $B_b$ in intervals of width at most $2^{-96}$ and, for each seed, $\log\omega_0$ in an interval of width at most $2^{-60}$. The square roots are enclosed through $\sqrt{ac}=s\sqrt{1-s^{-2}}$ and the binomial series, and for $\lambda=-1$ the numbers $H_a$, $H_b$ are written without cancellation, for instance $H_a=(c-a)/(\sqrt{ac}+a)$ in type I and $H_a=(c-a)/(r\sqrt{ac}+at)$ in type II. For the logarithms we reduce the argument to a tabulated factor times $1+x$, $0\le x<2^{-11}$, and use the alternating series for $\log(1+x)$ through degree $12$, bounding the remainder by $x^{13}/13$; the tabulated logarithms and $\log2$ are enclosed by the series for $\operatorname{artanh}$ in rational arithmetic. The endpoints of the resulting intervals are integer multiples of $2^{-116}$. We replace each logarithm by its midpoint rounded down to this scale and form the two quotients $B_a/B_b$ and $(\log\omega_0)/B_b$ with these values. Rounding them to the nearest multiples of $2^{-80}$ gives $A$ and $F$. The checks $B_b\ge8$ and $|\log\omega_0|\le4B_b$ give errors of order $2^{-80}$ and $2^{-63}$, smaller than the tolerances $2^{-74}$ and $2^{-42}$ required in Lemma~\ref{lem:e3_strip}. We take for $p_0/q_0$ the last convergent of $A$ with $q_0\le16U$ and check $|q_0A-p_0|\le1/(16U)$.

If there is no integer $\ell_0$ with $|\ell_0+q_0F|<1/4$, we pass to the next seed. Otherwise we write the integral points of the line $p_0j-q_0k=\ell_0$ as $(j,k)=(j_0,k_0)+\nu(q_0,p_0)$ with $j_0\ge6$ least, as in Lemma~\ref{lem:e3_strip}; the strip and the bounds on $m,n$ give linear inequalities in $\nu$. We intersect the resulting interval with the parity conditions of Definition~\ref{def:e3_seed} and treat $\nu=0$ separately. When several positive integers survive, we enclose the quotient defining $R_s$ in Lemma~\ref{lem:e3_strip}. We require that the interval for $D_s$ exclude zero and that the quotient interval have width at most $1/4$; its midpoint, taken as $R_s$, then has error at most $1/8$, and we retain the positive $\nu$ with $|\nu-R_s|<1/4$. All interval operations are rounded outwards. A target at which any of the checks above fails, or at which $R_s$ is not decided at the working precision, is recorded as unresolved.

For each of the at most two retained pairs per seed we compute the residues by doubling in the recurrences
\[
 V_{i+2}=(4ac+2)V_{i+1}-V_i,\qquad
 W_{i+2}=(4bc+2)W_{i+1}-W_i,
\]
with the initial values given by Definition~\ref{def:e3_seed}: in type I,
\[
 V_0=W_0=\lambda,\qquad V_1=\lambda(2ac+1)+2cs,\qquad W_1=\lambda(2bc+1)+2ct,
\]
and in type II,
\[
 V_0=W_0=cr+\lambda st,\qquad V_1=(4ac+1)V_0+2cr,\qquad W_1=(4bc+1)W_0+2cr .
\]
Reduction of a product uses $2^{128}\equiv159\pmod{M_0}$. By the third assertion of Theorem~\ref{thm:e3_reduce}, the two tests pass if no comparison gives a congruence and no target is unresolved.

\emph{Independent checks.} On five intervals of each list we compared the C program with an independent Python implementation using trial division, integer square roots, logarithms to $180$ decimal digits and rational arithmetic. The latter computes the residues by powering the two matrices in Definition~\ref{def:e3_seed}. The two implementations agreed on the $46\,417$ targets, the pairs retained for each seed and the residues for all $462$ pairs. On a sample of $24$ targets from each list we compared the Pell terms directly for all $0<n<m<2n$ with $m<64$.

\emph{Record of the computation.} We partition the range of $r$ for $\mathcal E$ into $1193$ consecutive blocks. For $\mathcal N$ we partition the roots of the Euler starts into $31$ blocks on $[2,10^6)$ and $760$ on $[10^6,2\cdot10^8)$. Each block includes the entire required descent from its starts. The record of a block gives its endpoints, the numbers of targets, seeds and comparisons, and digests of the targets, retained pairs and residues. The verification program checks that the blocks cover the prescribed ranges exactly once and that the number of modular comparisons equals the number of retained pairs.

\emph{Outcome.} The program used $32$ threads on a virtual machine with $32$ virtual processors on Intel Xeon E5-2660 v4 hardware. The computation ran from 17 to 19 December 2026; the blocks took $39.3$ hours of wall-clock time and $1254$ hours of processor time, about $0.14$ core-years. The list $\mathcal E$ gave $712\,242\,081\,657$ target occurrences and $3\,991\,432\,930$ retained pairs, and the list $\mathcal N$ gave $374\,162\,832\,516$ target occurrences and $4\,218\,220\,115$ retained pairs. No comparison gave a congruence.

Exactly one target was recorded as unresolved. It lies in the block of $\mathcal N$ whose Euler starts have roots in $[61\,555\,264,\,61\,817\,408)$, and it is the triple
\[
 a=18\,634\,163\,456,\qquad b=18\,757\,772\,823,\qquad c=285\,658\,508\,687\,983\,644\,003\,761\,760,
\]
for which $D_s\approx-2.79\cdot10^{-19}$, so that its enclosure at the working precision did not exclude zero. A second run of the block reproduced the record. We decided this target by a separate program. It checks the three square identities, encloses the square roots and the logarithms at scale $2^{-256}$, the latter by the series for $\operatorname{artanh}$, and carries out the selection of Lemma~\ref{lem:e3_strip} in rational arithmetic. With $p_0=687\,109\,243$, $q_0=687\,162\,097$ and $\ell_0=-52\,854$ it retains $\nu=0$, that is $(m,n)=(343\,581\,049,\,343\,554\,622)$, for each of the two seeds of type I, and no pair for the two seeds of type II. These two pairs are among the retained pairs counted above, and their residues are distinct. As a further check, direct powering of the matrices of Definition~\ref{def:e3_seed} gives distinct residues modulo $M_0$ at all $24$ index pairs on the four lines that satisfy the bounds on $m,n$ and the parity conditions. Hence both tests pass.

The verification program accepted the records of all $1984$ blocks and the resolution of this target. The SHA-256 digest of the summary of the run is
\[
\texttt{2d2a422677fb7dc78140de07cf4284268154b099672d12faa6946600057a9bdf}.
\]

The source, build instructions, the records of all blocks, the summary of the run, the independent verifier and commands for replaying an individual block are deposited at Zenodo under the DOI \texttt{10.5281/zenodo.25428913}.

\section*{Acknowledgements}

This paper was prepared with the assistance of ChatGPT (Astra 6.3 and earlier models) and Aleph, an AI research assistant for mathematics that combines models from Anthropic (Claude), OpenAI (ChatGPT) and Google (Gemini) with bespoke models. With the help of these tools, the authors explored numerous ideas, analysed obstructions, and identified additional literature and approaches, over many iterations spanning three months. The authors take full responsibility for the content of this paper, including all mathematical results.

The authors thank Krunoslav Komugorovi\'{c} for his help in setting up the necessary computational resources.

\par\begingroup\footnotesize\raggedright\leftskip=1.5em\hyphenpenalty=10000\relax
\par\addvspace\bigskipamount
\noindent(A. Dujella) {\scshape Department of Mathematics, University of Zagreb, Croatia}\par
\nobreak\noindent{\itshape E-mail address}:\space{\ttfamily duje@math.hr}\par
\par\addvspace\bigskipamount
\noindent(M. Kazalicki) {\scshape Department of Mathematics, University of Zagreb, Croatia}\par
\nobreak\noindent{\itshape E-mail address}:\space{\ttfamily matija.kazalicki@math.hr}\par
\par\addvspace\bigskipamount
\noindent(S. Slijep\v{c}evi\'{c}) {\scshape Department of Mathematics, University of Zagreb, Croatia}\par
\noindent{\scshape Cantab Pi, Cambridge, UK}\par
\nobreak\noindent{\itshape E-mail address}:\space{\ttfamily sinisa@math.hr, sinisa@cantabpi.com}\par
\endgroup

\end{document}